\documentclass[12pt,a4paper,reqno,oneside]{amsart}
\usepackage[utf8]{inputenc}
\usepackage[english]{babel}

\usepackage{mathtools}
\usepackage{amssymb}
\usepackage{stmaryrd,wasysym}
\usepackage{float}
\usepackage[shortlabels]{enumitem}
\usepackage{tikz}
\usepackage{mathrsfs}
\usepackage[hypertexnames=false]{hyperref}
\hypersetup{hidelinks}
\usepackage{array}
\usepackage{cleveref}
\usepackage{graphicx}
\usepackage{subcaption}
\usepackage{autonum}
\usepackage{booktabs}

\makeatletter
\AddToHook{begindocument/end}{
  \autonum@generatePatchedReferenceCSL{Cref}
}
\makeatother
\usetikzlibrary{arrows.meta}

\definecolor{figguide}{RGB}{95,95,95}
\definecolor{figpow}{RGB}{208,216,240}
\definecolor{figcrit}{RGB}{160,60,20}
\definecolor{figfav}{RGB}{226,236,222}

\usepackage[left=2cm,right=2cm,top=2.25cm,bottom=2.25cm]{geometry}

\newcommand{\eps}{\varepsilon}

\newcommand{\dd}{\, \mathrm{d}}
\newcommand{\R}{\mathbb R}
\newcommand{\g}{{\bf g}}
\newcommand{\s}{\mathfrak{s}}
\newcommand{\m}{\mathfrak{m}}
\renewcommand{\a}{\mathfrak{a}}
\renewcommand{\b}{\mathfrak{b}}
\renewcommand{\r}{\mathfrak{r}}

\definecolor{figslow}{RGB}{20,40,165}    
\definecolor{figfast}{RGB}{160,60,20}    
\definecolor{figtube}{RGB}{222,222,222}   
\definecolor{figguide}{RGB}{95,95,95}     
\definecolor{figpow}{RGB}{208,216,240}    
\definecolor{figcrit}{RGB}{160,60,20}     
\definecolor{figfav}{RGB}{226,236,222}    
\definecolor{red}{RGB}{200,40,40}
\definecolor{blue}{RGB}{40,80,200}
\definecolor{redbar}{RGB}{160,15,35}
\definecolor{bluebar}{RGB}{20,40,165}

\newtheorem{theorem}{Theorem}[section]
\newtheorem{lemma}[theorem]{Lemma}

\newtheorem{remark}[theorem]{Remark}
\newtheorem{corollary}[theorem]{Corollary}
\newtheorem{proposition}[theorem]{Proposition}
\theoremstyle{definition}
\newtheorem{definition}[theorem]{Definition}

\numberwithin{equation}{section}

\AddToHook{env/lemma/begin}{\crefalias{theorem}{lemma}}
\AddToHook{env/proposition/begin}{\crefalias{theorem}{proposition}}
\AddToHook{env/definition/begin}{\crefalias{theorem}{definition}}
\AddToHook{env/remark/begin}{\crefalias{theorem}{remark}}
\AddToHook{env/corollary/begin}{\crefalias{theorem}{corollary}}
\AddToHook{env/claim/begin}{\crefalias{theorem}{claim}}

\title[Enhanced front corrections in shifting environments with heavy tails]{Enhanced front corrections in shifting environments \\ with heavy tails}

 \author{\'Emeric Bouin}
 \address[E. Bouin]{CEREMADE - Université Paris-Dauphine, PSL Research University, UMR CNRS 7534, Place du Mar\'echal de Lattre de Tassigny, 75775 Paris Cedex 16, France.} 
 \address{DMA - \'Ecole normale supérieure, PSL Research University, UMR CNRS 8553, 45 rue d’Ulm, 75230 Paris Cedex 05, France.} \email{bouin@ceremade.dauphine.fr}

\author{King-Yeung Lam}
\address[K.-Y. Lam]{Department of Mathematics, The Ohio State University, Columbus, OH, 43210, USA.}
\email{lam.184@osu.edu}
\author{Chang-Hong Wu}
\address[C.-H. Wu]{Department of Applied Mathematics, National Yang Ming Chiao Tung University, Hsinchu, 300, Taiwan.}
\email{changhong@math.nctu.edu.tw}

\begin{document}
\begin{abstract}
We investigate the large-time asymptotics of the position of the invasion front of a Fisher--KPP equation in a shifting environment, when the intrinsic growth rate approaches its favourable limiting value slowly, typically at an algebraic rate $\a y^{-\alpha}$. Beyond the leading spreading speed, the environmental tail can enlarge the front correction. When the front interacts with the shift and $\alpha<2$, the logarithmic Bramson correction can be replaced by a correction of order $t^{\frac{2-\alpha}{2+\alpha}}$, with an explicit constant given by a variational problem. For inverse-square tails, the correction remains logarithmic, but the Bramson coefficient $\frac32$ is replaced by $\rho(\a)=1+\frac12\sqrt{1+4\a}$. We also determine how a delay of the shift on the same scale competes with the environmental tail, and treat all remaining speeds. In a critical case, we further prove convergence to a forced wave. These results extend the analysis of logarithmic corrections in shifting environments to slowly decaying profiles outside the weighted integrability assumptions in previous studies. 
\end{abstract}

\maketitle
\tableofcontents

\section{Introduction and main results}\label{s.intro}
\addtocontents{toc}{\protect\setcounter{tocdepth}{1}}

\subsection{Setting and main result in brief}\label{sec:intro-problem}

Reaction--diffusion models in shifting environments describe how spatial populations respond to a moving climatic niche \cite{PotapovLewis2004,BerestyckiDiekmannNagelkerkeZegeling2009,li2014persistence,BerestyckiFang2018}. We consider the heterogeneous  Fisher--KPP equation:
\begin{equation}\label{eq:mainshift}
 \begin{cases}
      n_t - n_{xx} = n( \g(x- s(t)) - n) \quad \text{ for }t>0,~x \in \mathbb{R},\\
      n(0,\cdot) = n_0,
 \end{cases}  
\end{equation}
where the growth rate $\g$ is higher for larger values of $x-s(t)$, and $s(t)$ is a given shift that models climate change. After rescaling, the growth rate varies between $1-a$ and $1$. Throughout the paper, we assume the following.
\begin{enumerate}[label=\textup{(H\arabic*)},leftmargin=3.2em]
\item\label{H1} $n_0\in\mathsf L^\infty(\R)$, $0\le n_0\le1$, $\liminf\limits_{x\to-\infty}n_0(x)>0$, and $n_0(x)=0$ for all $x\gg 1$.
\item\label{H2} $\g\in\mathsf L^\infty(\R)$ is nondecreasing, $\g(-\infty)=1-a$ and $\g(+\infty)=1$ for some $a\in(0,1)$.
\item\label{H3} $|\g(y)-(1-a)|\in\mathsf L^1((-\infty,0))$.
\item\label{H4} The environment shift 
is given by
\[s(t)=\s t-h(t),\] where $\s>0$ is the dominant speed of the shift and the delay $h\in\mathscr C^{1,1}_{\rm loc}(\R^+)$ satisfies $h(0)=0$ and $h(t)=o(t)$.
\end{enumerate}
Condition \ref{H3} is used only for $\s>2$: for $\s=2$ the conclusions of \Cref{thm:BLW1,thm:BLW2,thm:BLW3} do not need it. This paper does not investigate possible compensating effects of the tails of $\g$ at $\pm\infty$ on the refined spreading rate.

Our goal is to determine the rightmost $\kappa$-level position $(0<\kappa<1-a)$
\begin{equation}\label{location-u}
\xi_{\kappa}(t)=\sup\left\{x\in\mathbb{R}:n(t,x)\ge \kappa\right\}
\end{equation}
up to a lower-order error. To leading order, it depends on $\s$ and $a$, but neither on the shape of $\g$ nor on $h$ \cite{LamYu2022,lam2022introduction,lam2026survey}: set $\s_{\mathrm{c}} := 2 ( \sqrt{1-a} + \sqrt{a})$, then for every $\kappa \in (0,1-a)$, \[\xi_\kappa(t) = c_\star t + o(t),\] 
where the spreading speed $c_\star$ and its characteristic exponent $\lambda_\star$ are given by
\begin{equation}\label{eq:cstar}
c_\star := 
\begin{cases}
2 \sqrt{1-a}, &\text{if } \s\geq \s_{\mathrm c},\\[5pt]
\displaystyle\lambda_\star + \frac{1-a}{\lambda_\star} &\text{if } 2<\s<\s_{\mathrm c},\\[5pt]
2&\text{if } \s \leq 2.
\end{cases}
\qquad \text{ where } \quad  
\lambda_\star := 
\begin{cases}
\sqrt{1-a}, &\text{when } \s > \s_{\mathrm c},\\
\displaystyle\frac{\s}{2} - \sqrt{a} &\text{when } 2<\s \leq \s_{\mathrm c},\\
1, &\text{ when } \s<2.
\end{cases}
\end{equation}
At the critical speed $\s=2$, we do not define $\lambda_\star$, but the number $1-\sqrt a$ plays its role.

The sublinear correction depends on the position of the front relative to the shift \cite{LamWu2026,BouinLamWu2026}. 
For $0<\s<2$ the front lies ahead of the shift, at a distance $(2-\s)t+o(t)$. For $2<\s<\s_{\mathrm c}$ one has $2\sqrt{1-a}<c_\star<\s$: the front is behind the shift, but it is faster than the front of the homogeneous equation with growth rate~$1-a$, because it is pulled by the small population living ahead of the shift (\textit{nonlocal pulling}). The pulling is marginal at $\s=\s_{\mathrm c}$ (\textit{critical pulling}) and absent for $\s>\s_{\mathrm c}$ (\textit{no pulling}). At $\s=2$ the front and the shift travel together to leading order.

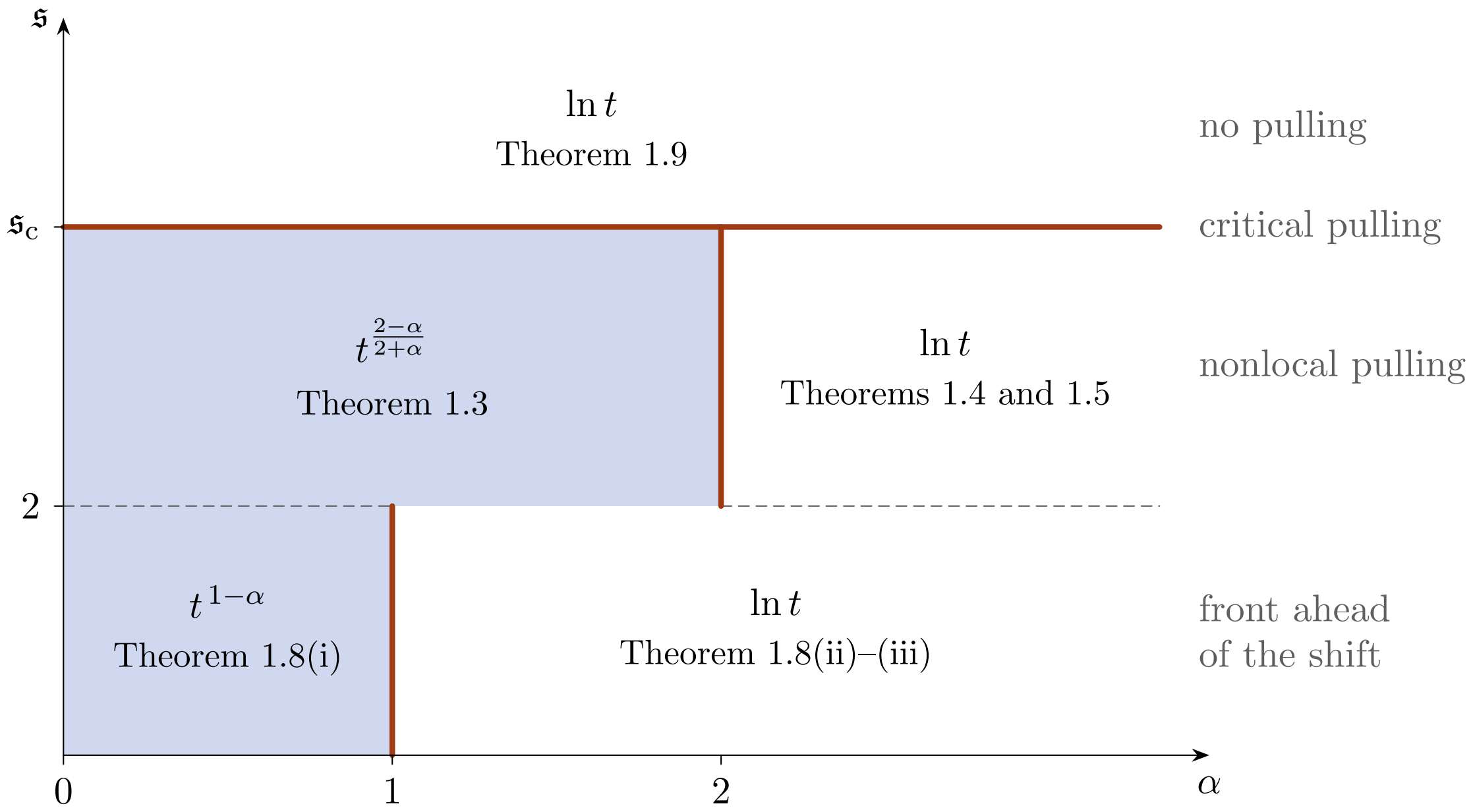
\begin{figure}[t]
\centering
\begin{tikzpicture}[line cap=round, line join=round, font=\small]
 
  \fill[figpow] (0,0) rectangle (3.3,2.5);
  \fill[figpow] (0,2.5) rectangle (6.6,5.3);

  \draw[figguide, densely dashed, line width=0.4pt] (6.6,2.5) -- (11.0,2.5);
  \draw[figguide, densely dashed, line width=0.4pt] (0,2.5) -- (3.3,2.5);

  \draw[figcrit, line width=1.6pt] (3.3,0) -- (3.3,2.5);
  \draw[figcrit, line width=1.6pt] (6.6,2.5) -- (6.6,5.3);
  \draw[figcrit, line width=1.6pt] (0,5.3) -- (11.0,5.3);

  \draw[-{Stealth[length=5pt]}] (0,0) -- (11.5,0) node[below=2pt] {$\alpha$};
  \draw[-{Stealth[length=5pt]}] (0,0) -- (0,7.4) node[left] {$\s$};
  \foreach \xx/\lab in {0/0, 3.3/1, 6.6/2} \draw (\xx,0) -- (\xx,-0.09) node[below] {$\lab$};
  \foreach \yy/\lab in {2.5/2, 5.3/{\s_{\mathrm c}}} \draw (0,\yy) -- (-0.09,\yy) node[left] {$\lab$};

  \node[align=center] at (1.65,1.25) {$t^{\,1-\alpha}$\\[1pt] \footnotesize\Cref{thm:cauchy-subcritical}(i)};
  \node[align=center] at (7.15,1.25) {$\ln t$\\[1pt] \footnotesize\Cref{thm:cauchy-subcritical}(ii)--(iii)};
  \node[align=center] at (3.3,3.9) {$t^{\frac{2-\alpha}{2+\alpha}}$\\[2pt] \footnotesize\Cref{thm:BLW1}};
  \node[align=center] at (8.85,3.9) {$\ln t$\\[1pt] \footnotesize\Cref{thm:BLW2,thm:BLW3}};
  \node[align=center] at (5.3,6.3) {$\ln t$\\[1pt] \footnotesize\Cref{thm:cauchy-no-pulling}};

  \node[figguide, anchor=west] at (11.25,6.3) {no pulling};
  \node[figguide, anchor=west] at (11.25,5.3) {critical pulling};
  \node[figguide, anchor=west] at (11.25,3.9) {nonlocal pulling};
  \node[figguide, anchor=west, align=left] at (11.25,1.25) {front ahead\\ of the shift};
\end{tikzpicture}
\caption{Scale of the correction $\xi_\kappa(t)-c_\star t$ in the plane $(\alpha,\s)$, for an exactly linear shift, $h\equiv0$, and tails $1-\g(y)\sim\a\,y^{-\alpha}$ with $\a>0$ and $\alpha>0$. Shaded: the correction is of power type, of the order of $\int_0^t(1-\g)(s) \dd s \asymp t^{1-\alpha}$ for $\s<2$ and of $\frac{\r(t)^2}{1+t}\asymp t^{\frac{2-\alpha}{2+\alpha}}$ for $2\le\s<\s_{\mathrm c}$. White: the correction is logarithmic. The thick lines are the critical cases, where the correction is still logarithmic; on $\alpha=1$ and $\alpha=2$ its coefficient depends on $\a$. The segment $\s=2$, $1\le\alpha<2$ belongs to the shaded region. The constants are collected in \Cref{tab:summary}. The axes are not to scale.}
\label{fig:regimes}
\end{figure}

\medskip
\noindent\textbf{The main result in brief.} 
For a homogeneous equation, the front lags behind its linear position by the Bramson correction $\frac{3}{2\lambda_\star}\ln t$. For an environment with algebraic tail
\begin{equation}\label{e.261125.1}
    1-\g(y)\sim \a\,y^{-\alpha}
    \qquad\text{as }y\to+\infty,
\end{equation}
and an exactly linear shift, $h\equiv0$, our results give, for $2\le\s<\s_{\mathrm c}$,
\begin{equation}\label{eq:brief}
\xi_\kappa(t)-c_\star t\sim
\begin{cases}
-K_{\alpha,\s}\,\a^{\frac{2}{2+\alpha}}\,t^{\frac{2-\alpha}{2+\alpha}}, & 0<\alpha<2,\\[3pt]
-\dfrac{\rho(\a)}{\lambda_\star}\,\ln t,\qquad \rho(\a)=1+\dfrac12\sqrt{1+4\a}, & \alpha=2,
\end{cases}
\end{equation}
with $K_{\alpha,2}=\frac{\Theta_\alpha}{1-\sqrt a}$ and $K_{\alpha,\s}=\frac{1}{\lambda_\star}\vartheta_\s^{\frac{2-\alpha}{2+\alpha}}\Theta_\alpha$ for $2<\s<\s_{\mathrm c}$; for $\alpha=2$ and $\s=2$, read $1-\sqrt a$ for $\lambda_\star$. The constant $\Theta_\alpha$ is the value of an explicit variational problem, \eqref{eq:globaltheta}, and $\vartheta_\s\in(0,1)$ is defined in \Cref{def:constants}. Thus tails heavier than inverse-square produce a correction of power type, much larger than the logarithmic one, and inverse-square tails change the Bramson coefficient $\frac32$ into $\rho(\a)$. A delay of the shift on the same scale competes with this correction (\Cref{thm:BLW1,thm:BLW2}). \Cref{fig:regimes} shows the scale of the correction in all regimes, and \Cref{tab:summary} collects the constants.

\subsection{Refined asymptotics: the logarithmic scale and its limits}\label{sec:intro-background}

The determination of front positions beyond their leading spreading speed originates in the homogeneous  Fisher--KPP  equation. For sufficiently steep initial data, Bramson \cite{Bramson1983} established the logarithmic displacement of the invasion front, whose position in the standard normalisation is
\begin{equation}
    \xi_\kappa(t) = 2t-\frac{3}{2}\ln t+O(1).
\end{equation}
Hamel, Nolen, Roquejoffre and Ryzhik \cite{HamelNolenRoquejoffreRyzhik2013} gave a PDE proof by comparison with linearised equations with moving Dirichlet boundaries; see also \cite{Graham2019precise} for finer asymptotics. This approach relates the logarithmic correction to the decay of solutions in the leading edge, and it is the framework of the present paper.

In shifting environments, 
Holzer and Scheel \cite{holzer2014accelerated} studied
speed selection in a related two-stage invasion process. The theory of forced waves was developed by Berestycki and Fang \cite{BerestyckiFang2018}. Lam and Yu \cite{LamYu2022} later characterised spreading speeds in environments with several shifting speeds through Hamilton--Jacobi methods. Lam, Nadin and Yu \cite{LamNadinYu2025} extended this analysis beyond a weak monotonicity assumption, using a junction condition involving an environmental principal eigenvalue. Refined propagation in shifting environments was first studied by the last two authors: in \cite{LamWu2026}, for piecewise constant growth rates with a moving discontinuity, they derived logarithmic corrections to the front position and established convergence to travelling waves.
In \cite{BouinLamWu2026}, we extended this to general profiles satisfying, for $\s\ge2$,
\begin{equation}
    \int_0^\infty y\,|1-\g(y)|\,\mathrm{d}y<\infty,
\end{equation}
and studied the interplay between a logarithmic displacement of the environment, $h(t)\sim A\ln t$, and that of the front. Under this condition, which includes \eqref{e.261125.1} with $\alpha>2$, the front satisfies \[\xi_\kappa(t)=c_\star t+C_\star\ln(1+t)+O(1),\] as for a piecewise constant environment. The present paper removes this condition: for \eqref{e.261125.1} with $\alpha\le2$, the environmental tail enters the front correction.

We also mention several related works. Ducrot \cite{Ducrot2015} showed that a sufficiently slow spatial homogenisation of the environment can produce an additional logarithmic delay in a stationary medium. Bouin, Henderson and Ryzhik \cite{BouinHendersonRyzhik2020} showed that slowly decaying competition kernels can change the logarithmic delay into an algebraic one, and Bouin and Henderson \cite{BouinHenderson2021} obtained precise asymptotics for a log-singular nonlinearity, with a critical regime governed by an effective inverse-square potential. The potential in \cite{BouinHenderson2021} arises from the population density, whereas ours is prescribed, but the phase and corrector constructions below are modelled on that work. Finally, the environmental tail must be distinguished from the tail of the initial datum, which also modifies logarithmic delays \cite{AlfaroGilettiXiao2025,Zhang2025}. Power-type delays of order $t^{\frac13}$ can also be induced by time inhomogeneity; see \cite{MR2981635,MR3531703} for branching Brownian motion with time-varying variance and see \cite{nolen2015power} for its PDE counterpart. Here the inhomogeneity is spatial, and the exponent $\frac{2-\alpha}{2+\alpha}$ depends on the tail; it equals $\frac13$ at $\alpha=1$.

\subsection{The corrector \texorpdfstring{$\m$}{m} and the scale \texorpdfstring{$\r$}{r}}\label{sec:intro-corrector}
Recall that an eventually positive, measurable function $f : [0, \infty) \to \R$ is  \textit{of regular variation} at infinity with index $\rho \in \mathbb{R}$ if, for all $x>0$,
\begin{align}
\lim _{t\rightarrow \infty }\frac{f(tx)}{f(t)}=x^{\rho }. 
\end{align}
The class of functions of regular variation with index $\rho$ is denoted $\mathsf{RV}_\rho$. 

We write $f\lesssim g$ if $f\le Cg$ for a positive constant independent of the variables under consideration. Subscripts indicate the parameters on which the constant may depend. We write $f\asymp g$ if both $f\lesssim g$ and $g\lesssim f$ hold.

We now define precisely the two objects to be explained in \Cref{sec:heuristics}: the corrector $\m$ and the spatial scale $\r(t)$ used in the Dirichlet estimates. They enter the statements for $2\le\s\le\s_{\mathrm c}$, where the front interacts with the moving boundary.

For any bounded, measurable, nonnegative potential $Q$ tending to zero at infinity, let $\m_{\mathrm{Q}}$ be the solution of
\begin{equation}\label{eq:mP}
    \m_{\mathrm{Q}}''=Q\,\m_{\mathrm{Q}}
    \quad\text{a.e. on }\R_+,\qquad
    \m_{\mathrm{Q}}(0)=0,\quad \m_{\mathrm{Q}}'(0)=1.
\end{equation}
The associated Volterra integral equation
\(
    \m_{\mathrm{Q}}(y)
    =y+\int_0^y(y-z)Q(z)\m_{\mathrm{Q}}(z)\dd z
\)
readily yields $\m_{\mathrm{Q}}>0$ and $\m_{\mathrm{Q}}'\geq 1$ on $(0,\infty)$, as well as $\m_{\mathrm{Q}}''\geq 0$ a.e.
on $\R_+$. In particular, by convexity, $\m_{\mathrm{Q}}(y)\leq y\m_{\mathrm{Q}}'(y)$ for all $y\geq 0$. A variant of $\m_Q$ was used as a corrector in \cite{girardin2024spreading,LamNadinYu2025}.

\begin{lemma}\label{lem:riccati}
If $Q$ is nonincreasing and tends to zero, then $\frac{\m _{\mathrm{Q}}'(y)}{\m _{\mathrm{Q}}(y)}$ is strictly decreasing to zero, and for any $\eps>0$, $\m _{\mathrm{Q}}(y)\lesssim_\eps e^{\eps y}$ for $y\ge 0$.
Moreover, if $Q$ is of regular variation with index $-\alpha$, $0\le\alpha<2$, then
\begin{equation}\label{eq:etasqrt}
\frac{\m _{\mathrm{Q}}'(y)}{\m _{\mathrm{Q}}(y)}\sim\sqrt{Q(y)}\quad \text{ as } y\to\infty.
\end{equation}
\end{lemma}
Let $\m$ denote the corrector associated with $Q=1-\g$:
\begin{equation}\label{eq:m}
\m ''=(1-\g)\m ,\qquad \m (0)=0,\qquad \m '(0)=1.
\end{equation}
For example, if $1-\g(y)\sim \a y^{-\alpha}$, $\a >0$,  $0<\alpha<2$, this yields
\begin{equation}\label{eq:masympower}
\ln \m(y)\sim\frac{\sqrt \a }{1-\frac{\alpha}{2}}y^{1-\frac{\alpha}{2}}.
\end{equation}
For any $\alpha \geq 0$, define the diffusive or superdiffusive scale by 
\begin{equation}\label{eq:Rmain}
\left(1+\frac{\alpha}{2}\right)\int_0^{\r(t)}\frac{\m(y)}{\m'(y)}\dd y=1+t.
\end{equation}
The integral is finite at zero since $\frac{\m(y)}{\m'(y)}\sim y$, strictly increasing and unbounded, so \eqref{eq:Rmain} determines $\r$ uniquely; $\r\in \mathscr{C}^{1,1}_{{\rm loc}}([0,\infty))$ (\Cref{lem:scale}). If $1-\g\in\mathsf{RV}_{-\alpha}$ with $0\le\alpha<2$, then $\r\in\mathsf{RV}_{\frac{2}{2+\alpha}}$,
\begin{equation}\label{eq:balance-intro}
\frac{\r(t)^2}{(1+t)^2}\sim(1-\g)(\r(t)),
\end{equation}
and $\frac{\r(t)^2}{1+t}$ tends to infinity while remaining $o(t)$. Under \eqref{hyp:inverse-square-equiv} below, if $\alpha=2$, $\r(t)\sim\sqrt{p\,(1+t)}$ 
with $p=\frac12(1+\sqrt{1+4\a})$, so that $\frac{\r(t)^2}{1+t}$ is bounded; this includes every tail with $\alpha>2$, with $\a=0$ and $p=1$. The examples in \Cref{tab:mon_id} are obtained by inserting $\frac{\m'}{\m}\sim\sqrt{1-\g}$ in \eqref{eq:Rmain} and inverting.

\medskip
\noindent\textbf{Where the scale comes from.}
The relation \eqref{eq:balance-intro} has a simple meaning, explained in \Cref{sec:heuristics}. Ahead of the shift, the population is fed by Brownian paths that stay ahead of the moving boundary and return to it, weighted by $\exp(-\int_0^t Q(X_\tau)\dd\tau)$ with $Q=1-\g$. A path that spends a time of order $t$ at height $L$ pays of the order of $\frac{L^2}{t}$ to get there and back, and $t\,Q(L)$ to survive there. The best height balances the two, $\frac{L^2}{t^2}\approx Q(L)$, which is \eqref{eq:balance-intro} with $L=\r(t)$, and the cost is of order $\frac{\r(t)^2}{1+t}$. For $\alpha<2$ this cost is much larger than the $\frac32\ln t$ paid by a Brownian path in the absence of potential, which explains the power-type correction in \eqref{eq:brief}. The definition \eqref{eq:Rmain} through the corrector retains the slowly varying factors of $Q$.

\begin{table}[H]
\begin{center}\small
\renewcommand{\arraystretch}{1.55}
\begin{tabular}{@{}|>{\centering\arraybackslash}m{.3\textwidth} |>{\centering\arraybackslash}m{.4\textwidth}@{}|}
\toprule
Tail of $1-\g$ & Equivalent of $\frac{\r(t)^2}{1+t}$\\
\midrule
$\a y^{-\alpha}$ 
& $\a^{\frac{2}{2+\alpha}} (1+t)^{\frac{2-\alpha}{2+\alpha}}$\\
$\a y^{-\alpha}(\ln y)^\nu$, $\nu\in\R$
& $\left[\a\left(\frac2{2+\alpha}\right)^\nu\right]^{\frac{2}{2+\alpha}}(1+t)^{\frac{2-\alpha}{2+\alpha}}(\ln(1+t))^{\frac{2\nu}{2+\alpha}}$\\
$\a(\ln y)^{-\nu}$, $\nu>0$
& $\a(1+t)(\ln(1+t))^{-\nu}$\\
$\displaystyle\frac \a{(\ln y)^\nu(\ln\ln y)^\eta}$,
$\nu>0$, $\eta\in\R$
& $\displaystyle\frac{\a(1+t)}{(\ln(1+t))^\nu(\ln\ln(1+t))^\eta}$\\
$\a e^{-c_0\sqrt{\ln y}}$, $c_0>0$
& $\a e^{\frac{c_0^2}{4}}(1+t)e^{-c_0\sqrt{\ln(1+t)}}$\\
\bottomrule
\end{tabular}
\end{center}
\caption{Examples of leading sublinear scales, with $\a>0$. The first two rows assume $0<\alpha<2$ and the last three correspond to $\alpha=0$.}
\label{tab:mon_id}
\end{table}

\subsection{Main results for \texorpdfstring{$2\le\s\le\s_{\mathrm c}$}{2 le s le sc}}\label{sec:intro-main}

In each case we first identify the dominant sublinear scale for an exactly linear shift, $s(t)=\s t$, and then let the shift deviate from linear motion on that same scale.

\medskip
\noindent\textbf{\# Tails heavier than inverse-square: $0\le\alpha<2$.}

\begin{definition}\label{def:constants}
For $\alpha\in[0,2)$, define
\begin{equation}\label{eq:globaltheta}
\Theta_\alpha=
\begin{cases}
\displaystyle\frac{2+\alpha}{2-\alpha}\left(\int_0^1\frac{\dd z}{\sqrt{z^{-\alpha}-1}}\right)^{\frac{2\alpha}{2+\alpha}},& 0<\alpha<2,\\[3mm]
1, & \alpha=0.
\end{cases}
\end{equation}
For each $A\geq 0$, set
\begin{equation}
\mathcal C_\alpha(A)=\frac{\Theta_\alpha-\sqrt a\,\min(A,\Theta_\alpha)}{1-\sqrt a}.
\end{equation}
For $2<\s<\s_{\mathrm c}$, set
\begin{equation}
\vartheta_{\s}
=\frac{c_{\star}-2\lambda_{\star}}{2\sqrt a}\in(0,1).
\end{equation}
Finally, for each $D>0$, define
\begin{equation}
S_D(t):=\sup_{\tau\geq 1}\left\{D\frac{\r(\tau)^2}{1+\tau}-\frac{a\tau^2}{t}\right\},\qquad t>0.
\end{equation}
\end{definition}
Observe that, for each $D>0$, the function $S_D$ satisfies
\begin{equation}
S_D\in\mathsf{RV}_{\frac{2-\alpha}{2+3\alpha}},\qquad S_D(t)=o\left(\frac{\r(t)^2}{1+t}\right)\quad\text{as }t\to+\infty.
\end{equation}
Thus, $S_D$ is a finer sublinear scale than $\frac{\r(t)^2}{1+t}$. It arises at the critical environmental speed $\s=\s_{\mathrm c}$.

\begin{theorem}\label{thm:BLW1}
Suppose that $1-\g\in\mathsf{RV}_{-\alpha}$ for some
    $\alpha\in[0,2)$ and that
    \begin{equation}
    \lim_{t\to\infty}\frac{(1+t)h(t)}{\r(t)^2}=A
    \qquad\text{for some }A\ge0,
    \end{equation}
and that $h$ is bounded from below in case $A=0$. 
Then, for every $\kappa\in(0,1-a)$, the following asymptotics hold
as $t\to+\infty$:
\begin{equation}\label{eq:xi-asymptotics}
\xi_\kappa(t)-c_\star t=
\left\{
\begin{aligned}
&-\mathcal C_\alpha(A)\frac{\r(t)^2}{1+t}
  +o\!\left(\frac{\r(t)^2}{1+t}\right)
  &&\text{if }\s=2,\\[1ex]
&-\frac{\vartheta_\s^{\frac{2-\alpha}{2+\alpha}}}{\lambda_\star}
  \left(\Theta_\alpha-\sqrt a\,A\right)
  \frac{\r(t)^2}{1+t}
  +o\!\left(\frac{\r(t)^2}{1+t}\right)
  &&\text{if }\s\in(2,\s_{\mathrm c}),\\[1ex]
&-\frac{3}{2\lambda_\star}\ln(1+t)+O(1)
  &&\text{if }\s=\s_{\mathrm c},\ 
  A\in\left[0,\frac{\Theta_\alpha}{\sqrt a}\right),\\[1ex]
&o(S_1(t))
  &&\text{if }\s=\s_{\mathrm c},\ 
  A=\frac{\Theta_\alpha}{\sqrt a},\\[1ex]
&\frac{1}{\lambda_\star}S_{\sqrt a\,A-\Theta_\alpha}(t)
  +o(S_1(t))
  &&\text{if }\s=\s_{\mathrm c},\ 
  A>\frac{\Theta_\alpha}{\sqrt a}.
\end{aligned}
\right.
\end{equation}
\end{theorem}

When $A=0$, in particular for an exactly linear shift, \Cref{thm:BLW1} says that the front lags behind $c_\star t$ by $\frac{\Theta_\alpha}{1-\sqrt a}\frac{\r(t)^2}{1+t}$ if $\s=2$, and by $\frac{1}{\lambda_\star}\vartheta_\s^{\frac{2-\alpha}{2+\alpha}} \Theta_\alpha\frac{\r(t)^2}{1+t}$ if $2<\s<\s_{\mathrm c}$. This delay is of power type, and much larger than the logarithmic delay of Bramson. A delay of the shift on the same scale reduces the lag linearly in $A$, as predicted in \Cref{sec:heuristics}. For $\s=2$, the reduction stops at $A=\Theta_\alpha$, where the front and the shift have the same leading delay relative to $2t$. For $2<\s<\s_{\mathrm c}$ it continues, and the correction becomes an advance when $A>\frac{\Theta_\alpha}{\sqrt a}$. At $\s=\s_{\mathrm c}$ the factor $\vartheta_\s$ would vanish. The Bramson delay is recovered below this same threshold, and above it the advance takes place on the intermediate scale $S_D \in \mathsf{RV}_{\frac{2-\alpha}{2+3\alpha}}$.

The explicit formula of $\Theta_\alpha$ in \Cref{prop:theta} gives
$\lim_{\alpha\downarrow0} \; \Theta_\alpha=1$ and $\lim_{\alpha\uparrow2} \; (2-\alpha)\Theta_\alpha=4.$ It specifies the endpoint behaviour of the constant
characterised implicitly in
\cite[Introduction, equation~(1.12), and Remark~4.2]{BouinHenderson2021}, and explains the transition between polynomial and critical shifts at $\alpha = 2$.

Under the assumptions of \Cref{thm:BLW1}, the conclusions extend beyond the asymptotic location of individual level sets to the behaviour of the solution on either side of the front. In each case of \eqref{eq:xi-asymptotics} with remainder $o(\eta(t))$, let $\xi(t)$ denote the stated centering. The comparisons in the proof give, for every $\varepsilon>0$,
\begin{align}
    \lim_{t\to\infty}\inf_{x\le\xi(t)-\eps\eta(t)}n(t,x)&=1-a,\\
    \lim_{t\to\infty}\sup_{x\ge\xi(t)+\eps\eta(t)}n(t,x)&=0.
    \end{align}
When $\s = \s_c$ and $A < \Theta_\alpha/\sqrt a$, then 
\begin{equation}
    \xi_\kappa(t)=\xi(t)+O(1),
\end{equation}
and the same comparisons give
\begin{equation}
    \lim_{L\to+\infty}\liminf_{t\to+\infty}
    \inf_{x\leq\xi(t)-L} n(t,x) = 1-a,
    \qquad
    \lim_{L\to+\infty}\limsup_{t\to+\infty}
    \sup_{x\geq\xi(t)+L}n(t,x)=0.
\end{equation}

\medskip
\noindent\textbf{\# Inverse-square tails: $\alpha=2$.}
We impose the following hypotheses on  $1-\g$ at $+\infty$.

\begin{itemize}
    \item[$\star$] There exists $\a \geq 0$ such that 
\begin{equation}\label{hyp:inverse-square-equiv}\tag{G1}
    \lim_{y \to + \infty} y^2(1-\g(y)) = \a \qquad \textrm{and we define} \qquad \rho(\a) :=1+\frac12\sqrt{1+4\a}.
\end{equation}
    \item[$\star$] 
    There exist $Y>0$ and a function $\g_0$ such that
\begin{equation}\label{hyp:inverse-square-BV}\tag{G2}
\operatorname{Var}_{[Y,\infty)}\g_0<\infty,
\qquad
\int_Y^\infty
\left|y^2(1-\g(y))-\g_0(y)\right|
\frac{\dd y}{y}<\infty.
\end{equation}
\end{itemize}
We write $\rho$ for $\rho(\a)$. Note that Condition \eqref{hyp:inverse-square-BV} implies \eqref{hyp:inverse-square-equiv} with $\a=\lim_{y\to\infty}\g_0(y)$ (\Cref{sec:22}). 
The prototype is $1-\g(y)=\frac{\a}{y^2}$ for large $y$. Note that \eqref{hyp:inverse-square-equiv} also holds, with $\a=0$ and $\rho=\frac32$, for every tail with $\alpha>2$: the following theorem then covers the Bramson regime of \cite{Bramson1983,BouinLamWu2026}.

\begin{theorem}\label{thm:BLW2}
 Suppose that \eqref{hyp:inverse-square-equiv} holds and that, for some $\ell\in\R$,
 \begin{equation}
    \lim_{t\to\infty}\frac{h(t)}{\ln(1+t)}=\ell .
\end{equation}
Then, 
\begin{equation}
\xi_\kappa(t) = \xi(t) + o(\ln(1+t)) \qquad \text{ for each }\kappa \in (0,1-a),
\end{equation}
and, for every $\varepsilon>0$,
\begin{equation}
\lim_{t\to\infty}
\inf_{x\le
\xi(t)-\varepsilon\ln(1+t)}
n(t,x)
=1-a,
 \qquad \text{and } \qquad 
\lim_{t\to\infty}
\sup_{x\ge
\xi(t)+\varepsilon\ln(1+t)}
n(t,x)
=0,
\end{equation}
where
\begin{equation}
    \xi(t)- c_\star t = \left\{
\begin{aligned}
&-\mathcal{C}_2(\ell) \ln(1+t) && \text{ if }\s = 2, \\[1ex]
&
-\frac{\rho-\sqrt a\,\ell}{\lambda_{\star}}\ln(1+t), && \text{ if }\s \in (2,\s_{\mathrm c}), \\[1ex]
&-
\frac{\min\{3,\rho+1-\sqrt a\,\ell\}}{2\lambda_\star}
\ln(1+t), && \text{ if }\s = \s_{\mathrm c},
    \end{aligned}\right.
\end{equation}
with
\(\displaystyle 
\mathcal C_2(\ell)
= \frac{\rho-\sqrt a \min(\ell,\rho)}{1-\sqrt a}.
\)
\end{theorem}

Under the additional hypothesis \eqref{hyp:inverse-square-BV}, and for the critical delay identified in \Cref{sec:heuristics}, the level sets are determined up to a bounded error. (Note that $h(t)\asymp\ln(1+t)$ in the following.)

\begin{theorem}\label{thm:BLW3}
Assume that \eqref{hyp:inverse-square-equiv} and
\eqref{hyp:inverse-square-BV} hold, and that
\begin{equation}\label{e.a.1124.1}
    h(t)=\frac{1}{2}\ln(1+t)
    +2\ln\m(\sqrt{1+t})+O(1).
\end{equation}

Define the centering function $\xi(t)$ by
\begin{equation}
\xi(t)=
\begin{cases}
    s(t)=2t-h(t),
    & \text{if }\s=2,\\[2mm]
    \displaystyle
    c_\star t-\frac{1-\sqrt a}{\lambda_\star}h(t),
    & \text{if }\s\in(2,\s_{\mathrm c}),
\end{cases}
\end{equation}
and, when $\s=\s_{\mathrm c}$, by
\begin{equation}\label{e.261125.3}
\xi(t)=c_\star t-\frac{1}{\lambda_\star}
\begin{cases}
\displaystyle
\frac{3}{2}\ln(1+t),
& \sqrt a\,\rho<\rho-2,\\[4mm]
\displaystyle
\frac{3}{2}\ln(1+t)
-\ln\left(\int_1^{\sqrt{1+t}}
y\,e^{-(1-\sqrt a)h(y)}\dd y\right),
& \sqrt a\,\rho=\rho-2,\\[4mm]
\displaystyle
\begin{aligned}
&\frac{1+(1-\sqrt a)\rho}{2}\ln(1+t)\\
&\quad+2(1-\sqrt a)\ln\left(
\frac{\m((1+t)^{1/4})}
{(1+t)^{(2\rho-1)/8}}
\right),
\end{aligned}
& \sqrt a\,\rho>\rho-2.
\end{cases}
\end{equation}
Then, for every $\kappa\in(0,1-a)$,
\begin{equation}
    \xi_\kappa(t)=\xi(t)+O(1)
    \qquad\text{as }t\to+\infty.
\end{equation}
Moreover, the solution satisfies
\begin{align}
\lim_{L\to+\infty}\liminf_{t\to+\infty} \inf_{x\leq\xi(t)-L}n(t,x)=1-a, \qquad  \lim_{L\to+\infty}\limsup_{t\to+\infty} \sup_{x\geq\xi(t)+L}n(t,x)=0.
\end{align}
\end{theorem}
\begin{remark}
The trichotomy \eqref{e.261125.3} arising at $\s=\s_{\mathrm c}$ is reminiscent of that identified by Bramson \cite{Bramson1983} for the homogeneous Fisher--KPP equation with algebraically modulated critical exponential initial data, and revisited more recently by PDE methods in \cite{AlfaroGilettiXiao2025,Zhang2025}. While the transition in those works is governed by the algebraic decay of the initial datum, here it is governed by the interplay between the tail of the environmental profile and the logarithmic displacement of the environment. At $\sqrt a\,\rho=\rho-2$, if $h(t)=\rho\ln(1+t)+O(1)$, the additional advance is $\lambda_\star^{-1}\ln\ln(1+t)+O(1)$.
\end{remark}

The accuracy of the statements reflects the available tail information: for $2\le\s<\s_{\mathrm c}$, \Cref{thm:BLW1} determines the correction up to $o(\frac{\r(t)^2}{1+t})$, \Cref{thm:BLW2} up to $o(\ln t)$, and \Cref{thm:BLW3} up to a bounded error. In the last case, at $\s=2$, we also obtain convergence to a selected forced wave. A bounded oscillatory remainder in $h$ may prevent convergence in the moving frame, so we take it to be zero for large times; a constant remainder can be accommodated by translation. By adapting the proof of \cite{BouinLamWu2026} and incorporating ideas from \cite{BouinHenderson2021}, we establish the following result.
\begin{theorem}\label{thm:forcedwave2}
Assume that $\s=2$ and that \eqref{hyp:inverse-square-equiv}
and \eqref{hyp:inverse-square-BV} hold.
Let $h\in\mathscr{C}^{1,1}_{\rm loc}(\R^+)$ satisfy
\begin{equation}
    h(t)=\frac12\ln(1+t)+2\ln\m(\sqrt{1+t})
\end{equation}
for all sufficiently large $t$. Then there exists a positive,
bounded solution $U$ of
\begin{equation}
    U''+2U'+U(\mathbf g-U)=0
    \quad\text{in }\mathbb R,
    \qquad
    U(-\infty)=1-a,\qquad U(+\infty)=0,
\end{equation}
such that, for every $K>0$,
\begin{equation}
    \lim_{t\to+\infty}
    \sup_{|y|\leq K}|n(t,s(t)+y)-U(y)|=0.
\end{equation}
\end{theorem}

\begin{figure}[b]
    \centering
        \begin{subfigure}[b]{0.3\textwidth}
        \centering
        \includegraphics[width=\textwidth]{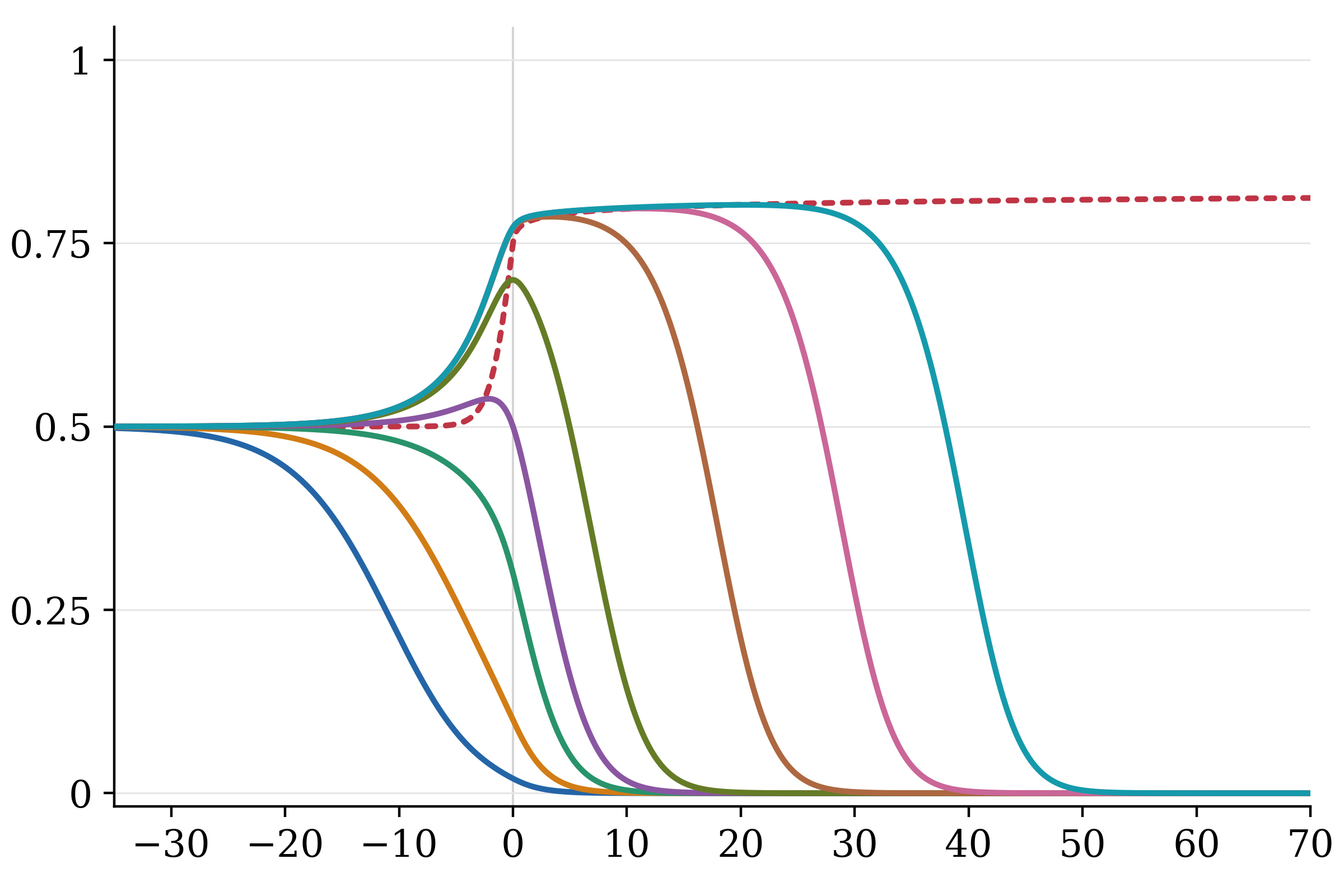}
        \caption{$\alpha = 0$}
   
    \end{subfigure}
    \hfill
    \begin{subfigure}[b]{0.3\textwidth}
        \centering
        \includegraphics[width=\textwidth]{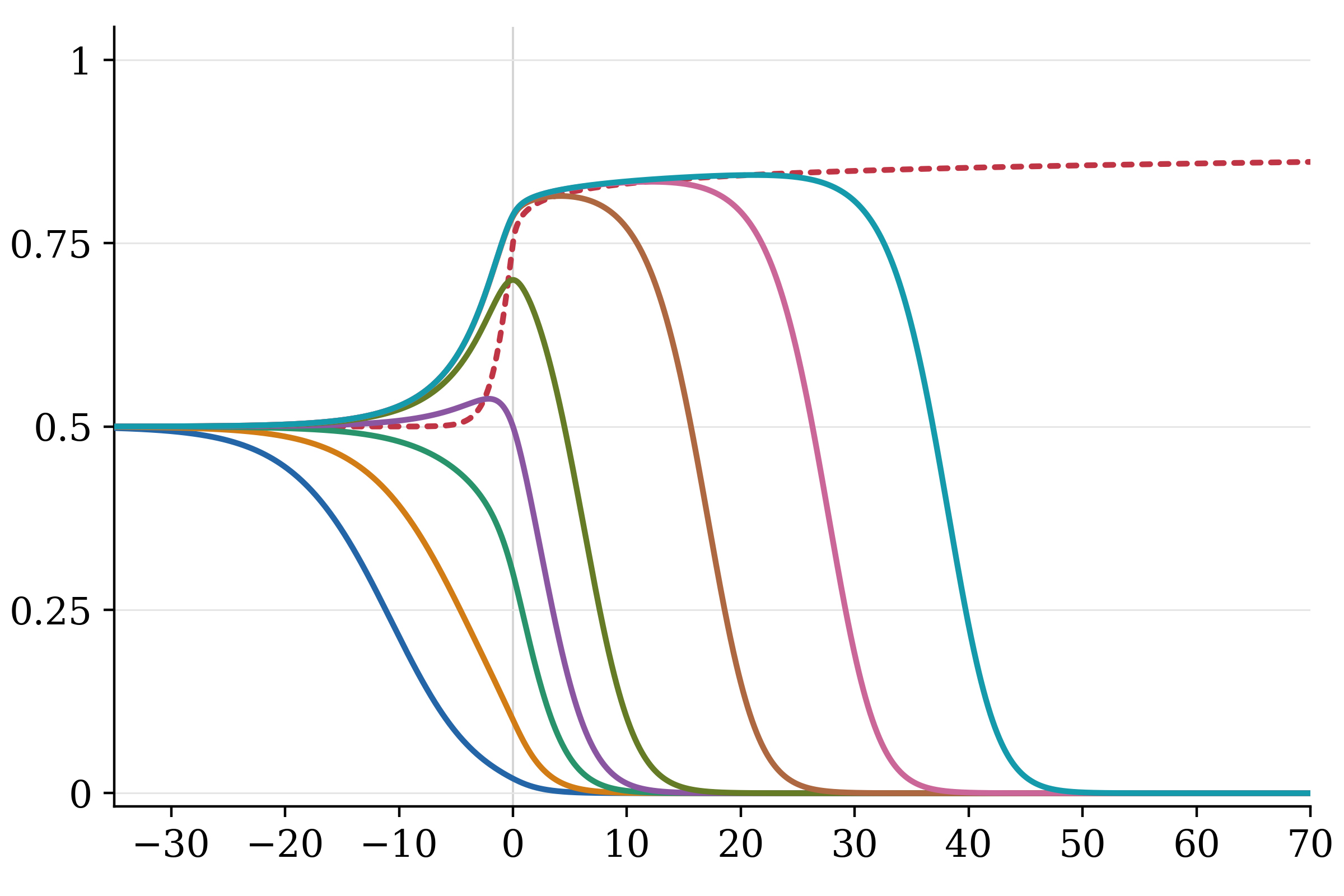}
        \caption{$\alpha = 0.1$}

    \end{subfigure}
    \hfill
    \begin{subfigure}[b]{0.3\textwidth}
        \centering
        \includegraphics[width=\textwidth]{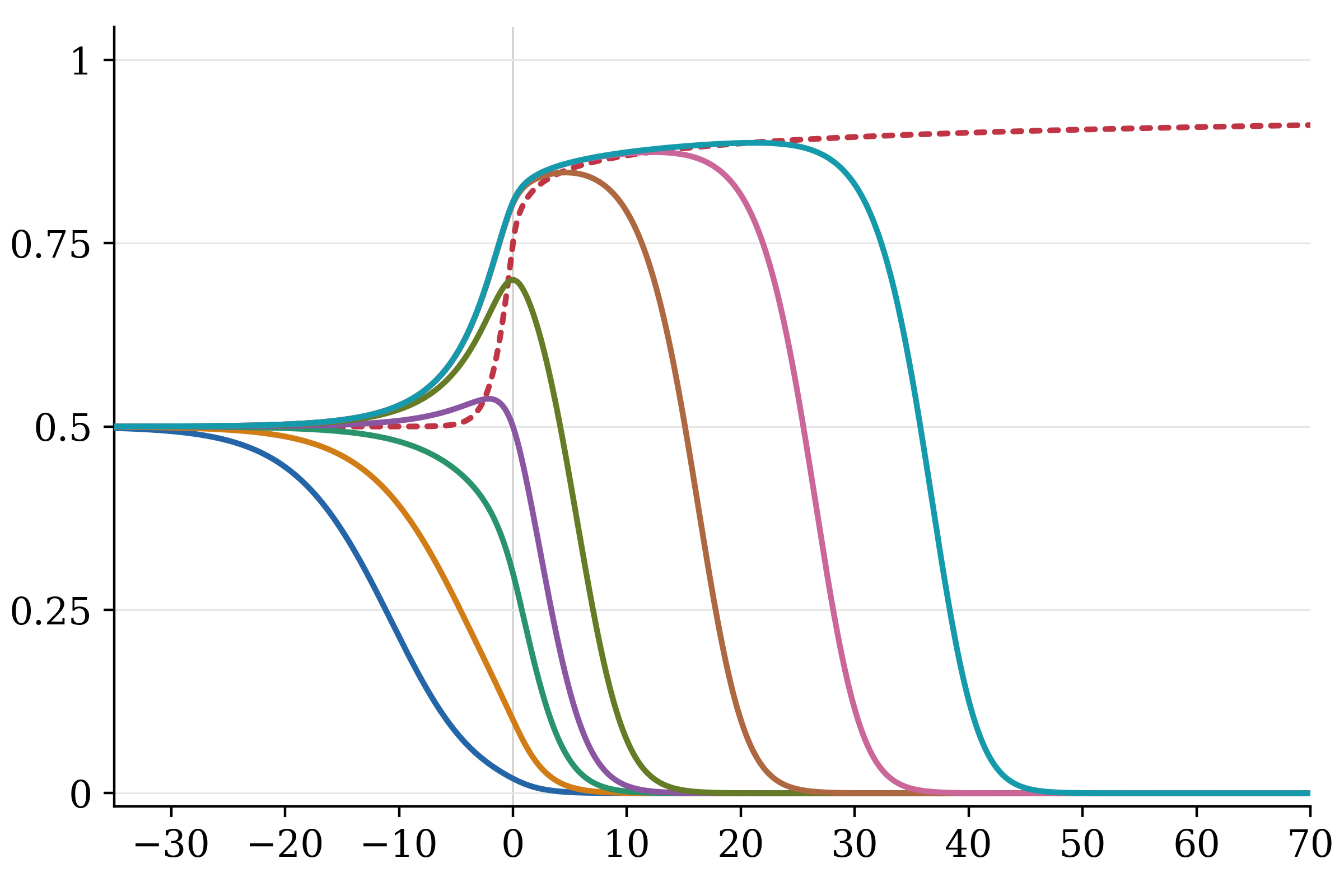}
        \caption{$\alpha = 0.2$}
   
    \end{subfigure}\\
    \begin{subfigure}[b]{0.3\textwidth}
        \centering
        \includegraphics[width=\textwidth]{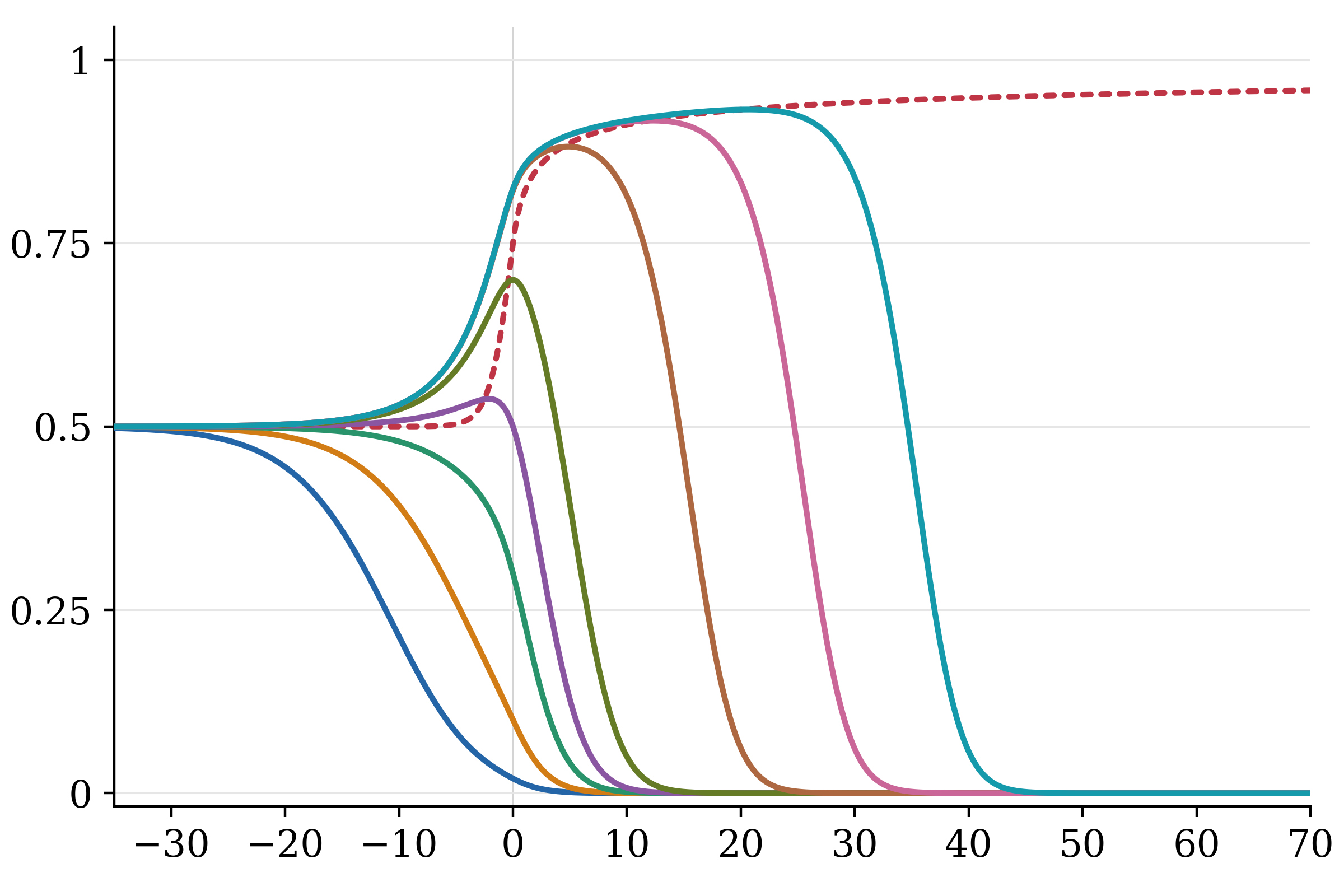}
        \caption{$\alpha = 0.4$}
    
    \end{subfigure}
    \hfill
    \begin{subfigure}[b]{0.3\textwidth}
        \centering
        \includegraphics[width=\textwidth]{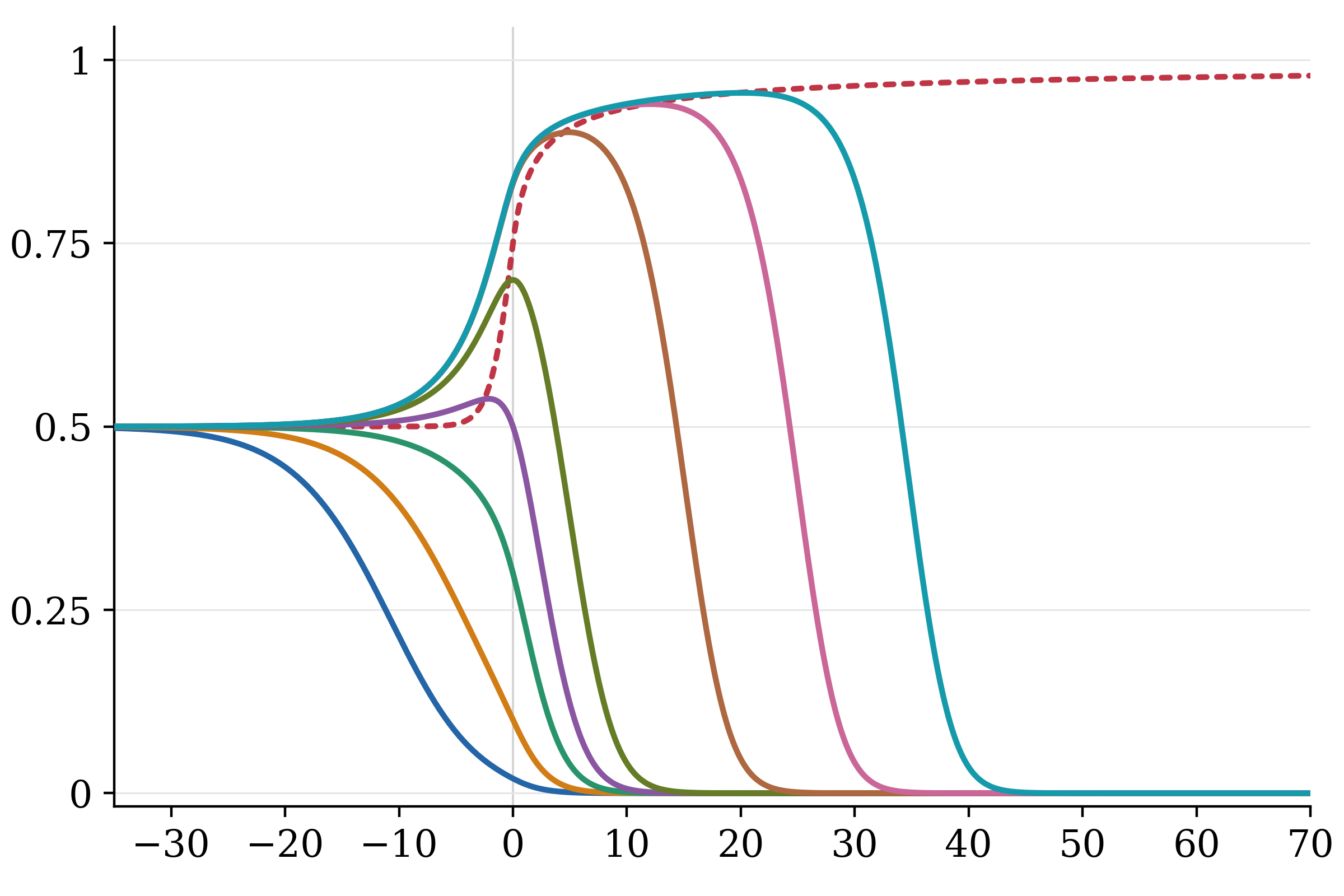}
        \caption{$\alpha = 0.6$}
     
    \end{subfigure}
    \hfill
    \begin{subfigure}[b]{0.3\textwidth}
        \centering
        \includegraphics[width=\textwidth]{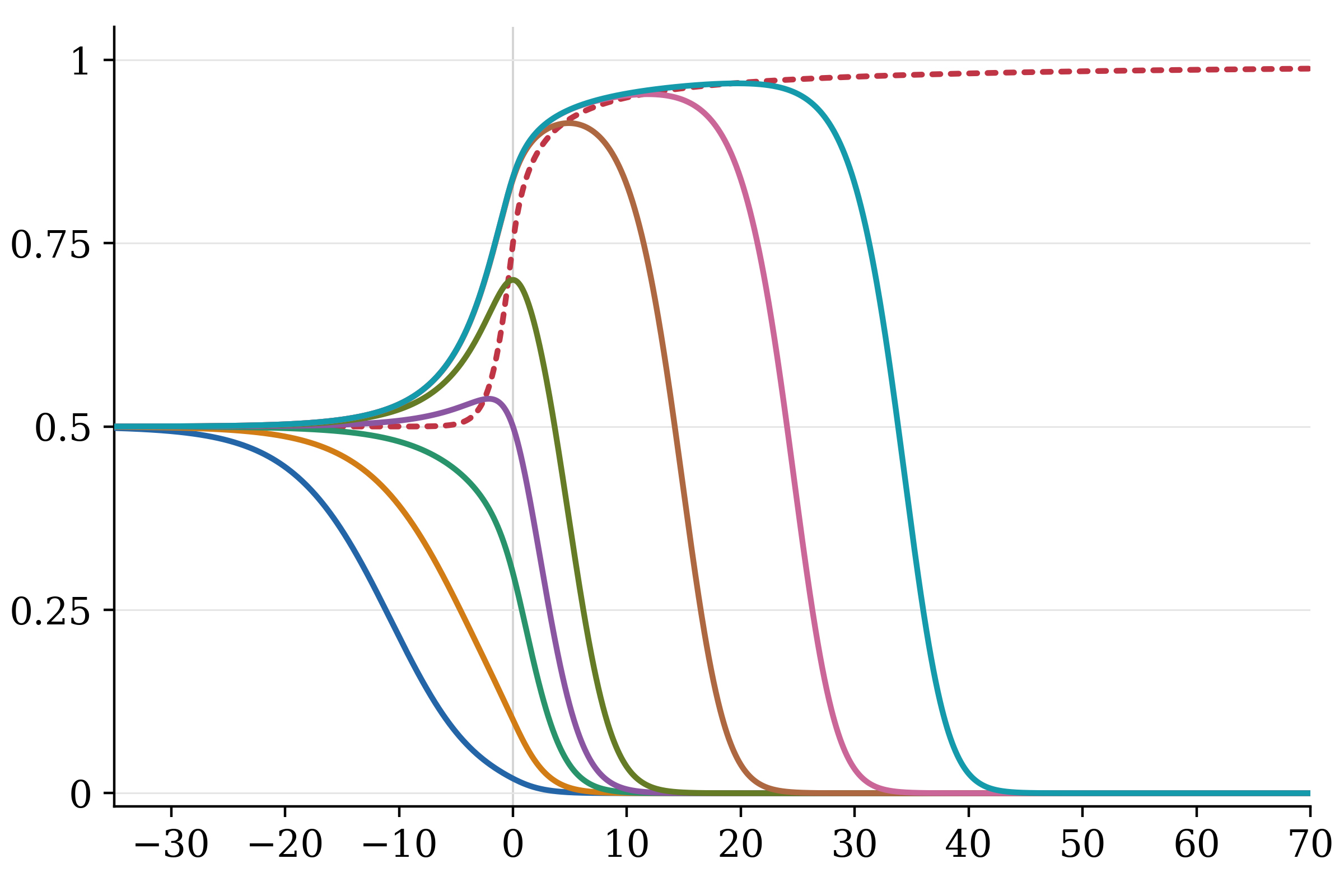}
        \caption{$\alpha = 0.8$}

    \end{subfigure}\\
     \begin{subfigure}[b]{0.3\textwidth}
        \centering
        \includegraphics[width=\textwidth]{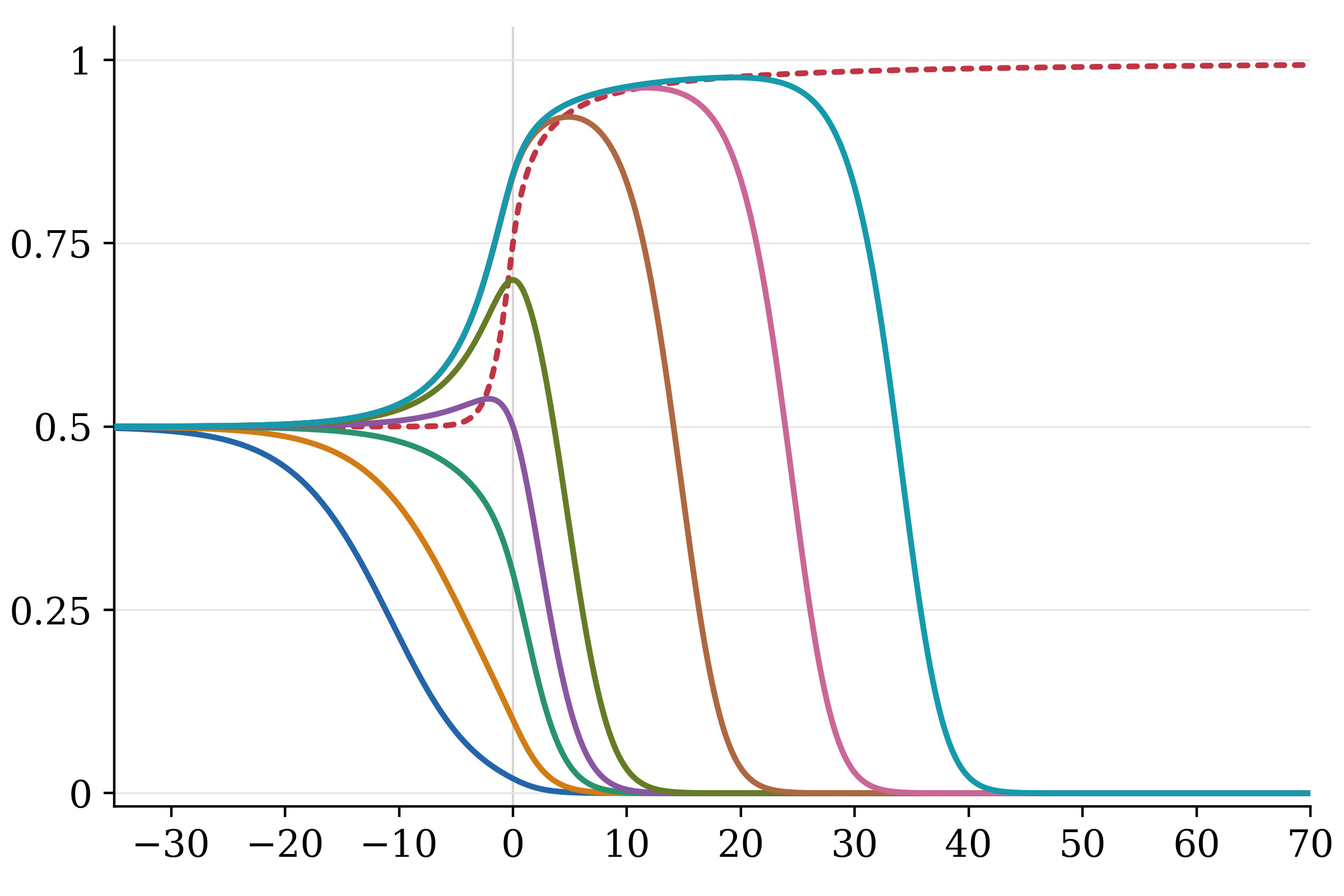}
        \caption{$\alpha = 1.0$}
       
    \end{subfigure}
    \hfill
    \begin{subfigure}[b]{0.3\textwidth}
        \centering
        \includegraphics[width=\textwidth]{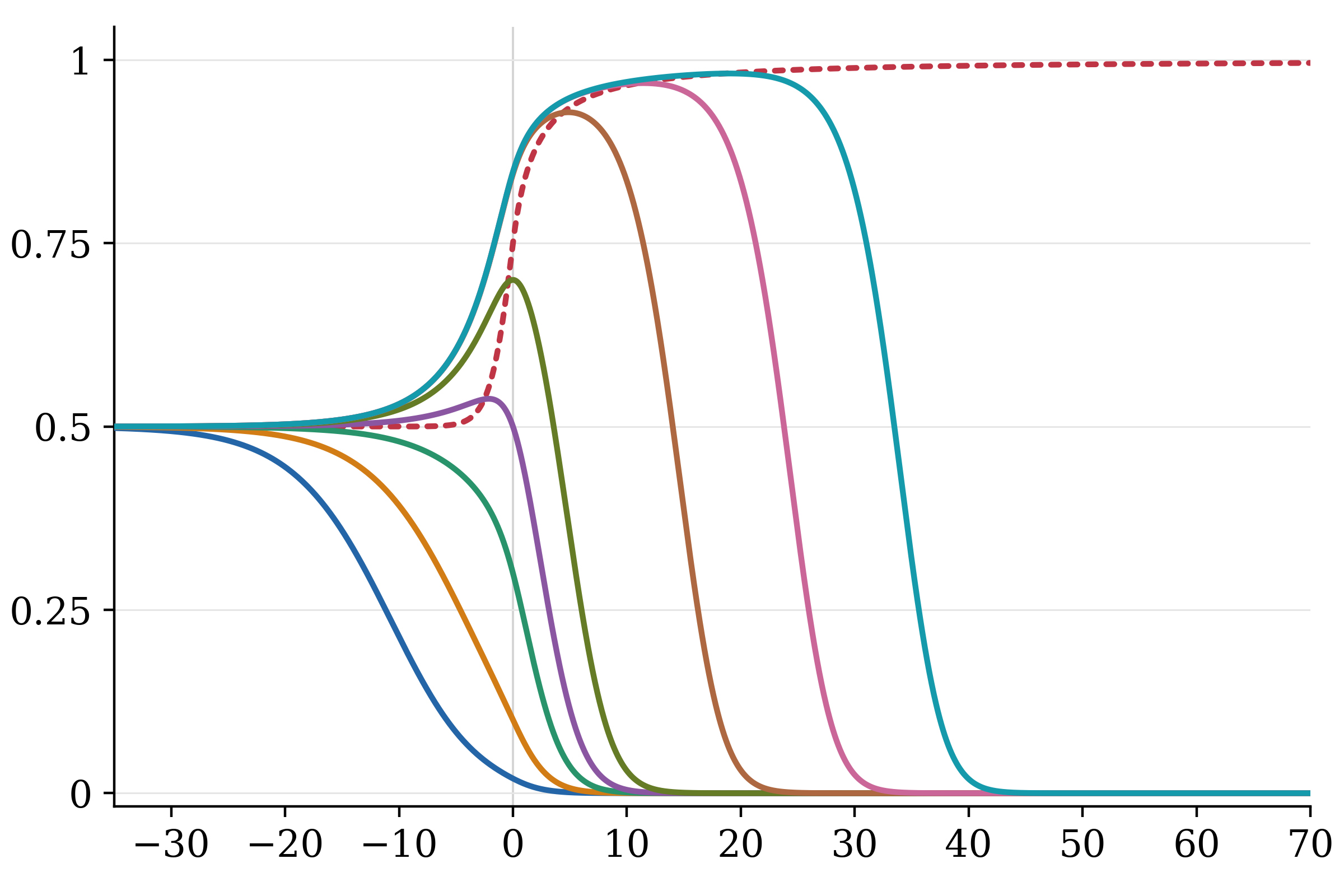}
        \caption{$\alpha = 1.2$}

    \end{subfigure}
    \hfill
    \begin{subfigure}[b]{0.3\textwidth}
        \centering
        \includegraphics[width=\textwidth]{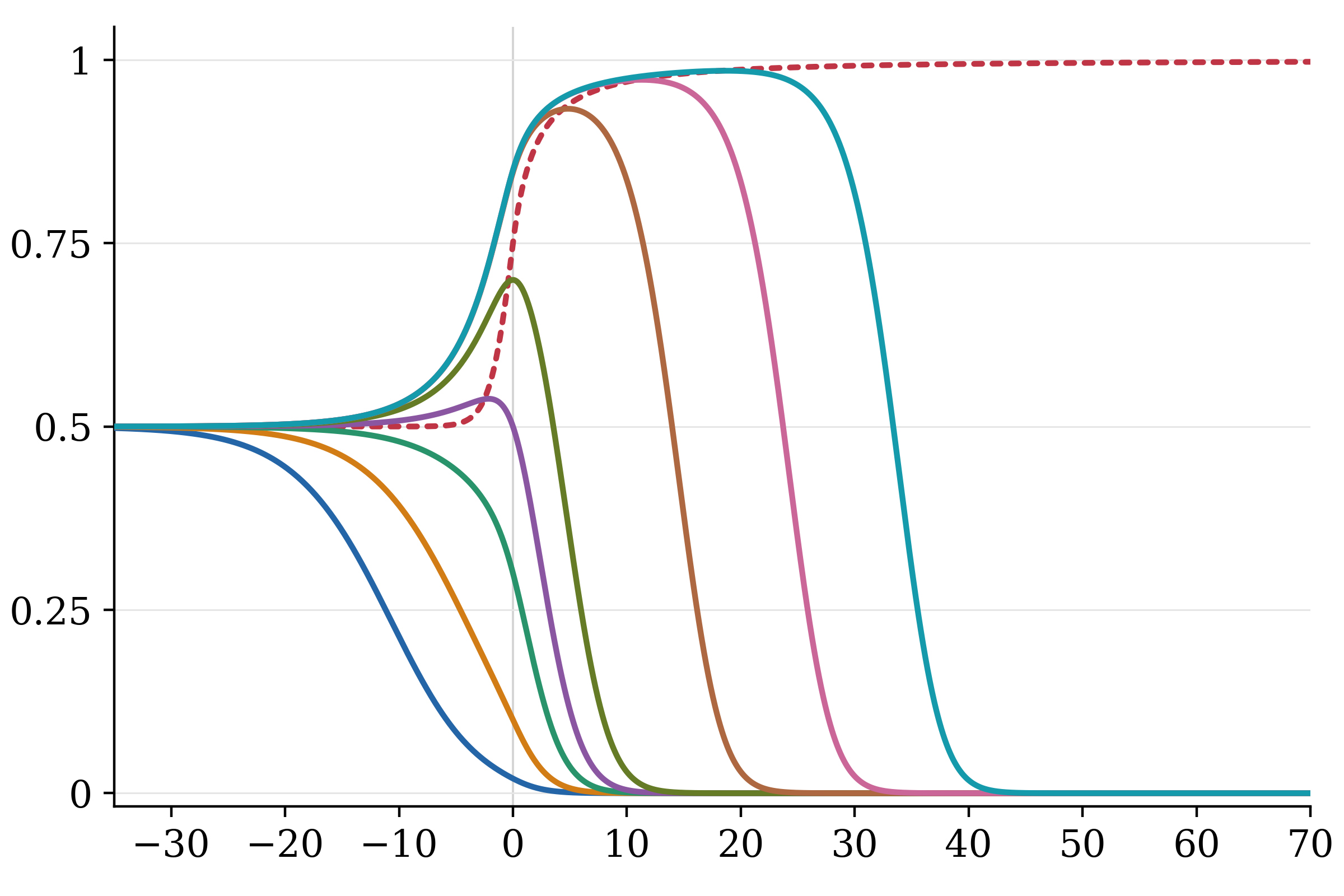}
        \caption{$\alpha = 1.4$}

    \end{subfigure}  \\
    \begin{subfigure}[b]{0.3\textwidth}
        \centering
        \includegraphics[width=\textwidth]{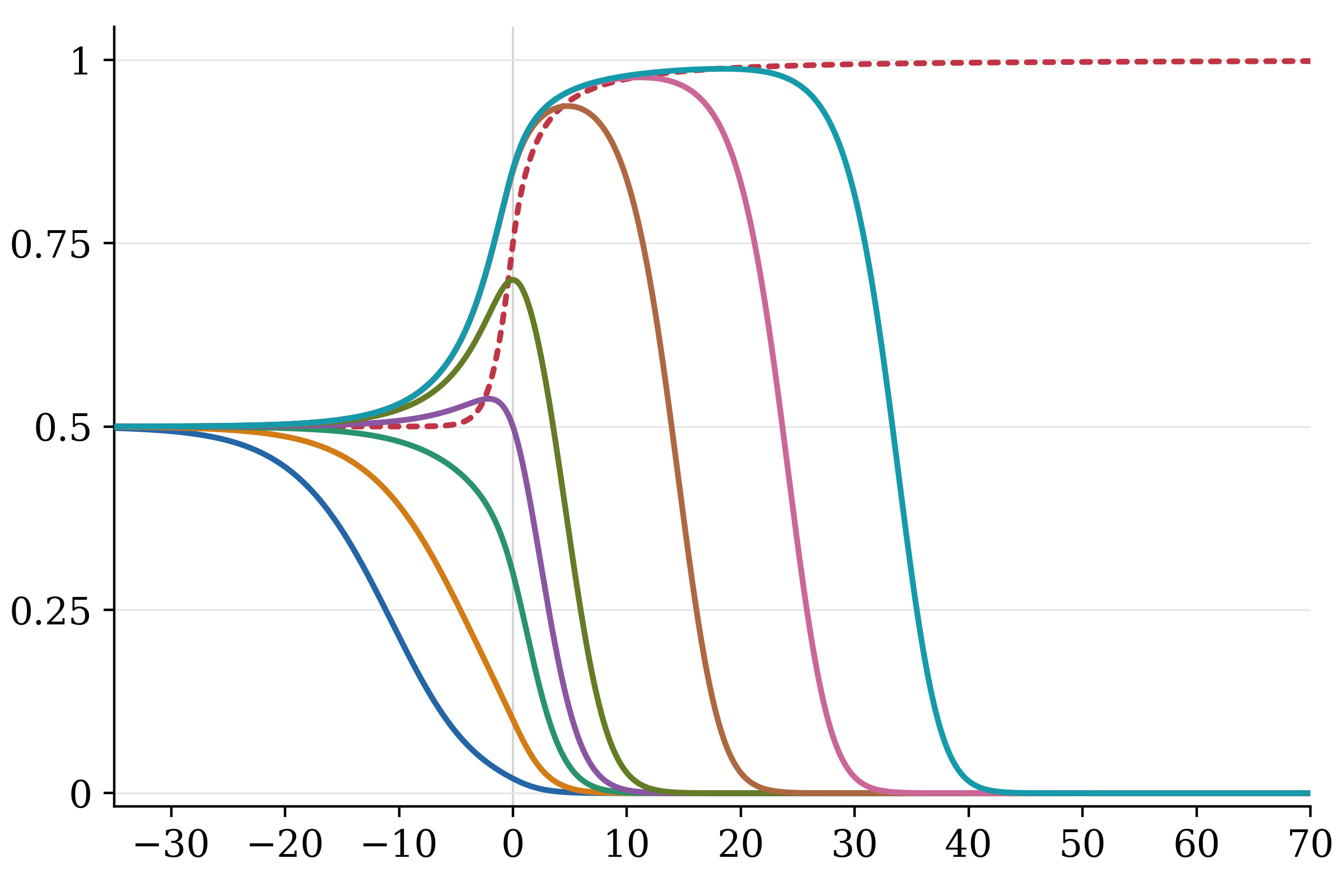}
        \caption{$\alpha = 1.6$}
 
    \end{subfigure}
    \hfill
    \begin{subfigure}[b]{0.3\textwidth}
        \centering
        \includegraphics[width=\textwidth]{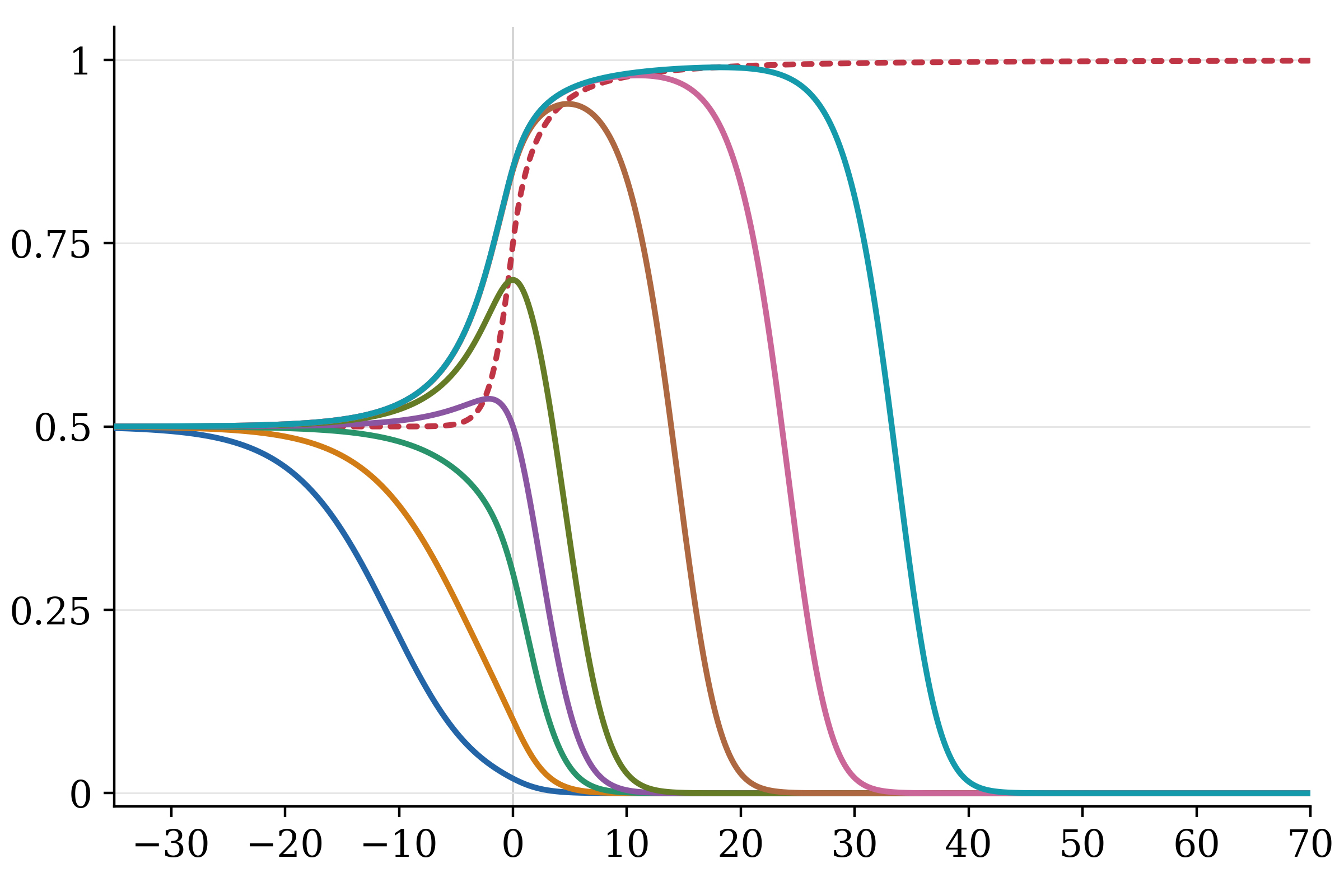}
        \caption{$\alpha = 1.8$}

    \end{subfigure}
    \hfill
    \begin{subfigure}[b]{0.3\textwidth}
        \centering
        \includegraphics[width=\textwidth]{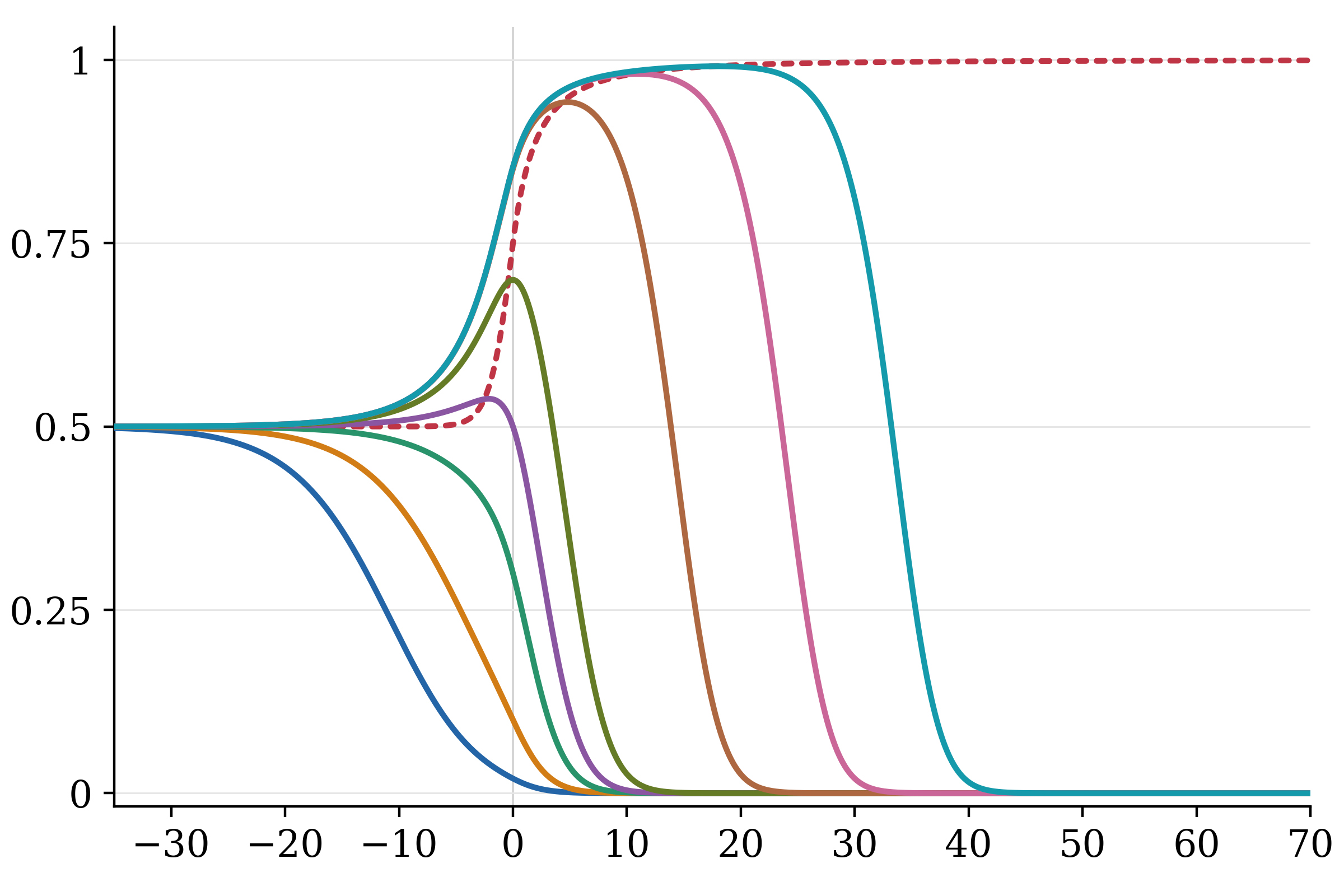}
        \caption{$\alpha = 2$}

    \end{subfigure}

        \bigskip
        
\textcolor[HTML]{2465A7}{\rule[0.5ex]{1.5em}{1pt}}~$0.02$\quad
\textcolor[HTML]{D27C15}{\rule[0.5ex]{1.5em}{1pt}}~$0.10$\quad
\textcolor[HTML]{29946C}{\rule[0.5ex]{1.5em}{1pt}}~$0.30$\quad
\textcolor[HTML]{8A56A2}{\rule[0.5ex]{1.5em}{1pt}}~$0.50$\quad
\textcolor[HTML]{657B25}{\rule[0.5ex]{1.5em}{1pt}}~$0.70$\\
\medskip
\textcolor[HTML]{AD6841}{\rule[0.5ex]{1.5em}{1pt}}~$M_\alpha-(M_\alpha-0.70)^{\frac23}\cdot 10^{-2}$ \quad 
\textcolor[HTML]{CA6698}{\rule[0.5ex]{1.5em}{1pt}}~$M_\alpha-(M_\alpha-0.70)^{\frac13} \cdot 10^{-4}$ \quad
\textcolor[HTML]{159AAC}{\rule[0.5ex]{1.5em}{1pt}}
$M_\alpha-10^{-6}$.
    \caption[Forced waves in polynomial environments]{Forced wave profiles satisfying
$U''+2U'+U(\mathbf g-U)=0$,
$U(-\infty)=\frac12$ and $U(+\infty)=0$, at the critical speed $\s=2$, computed
by a shooting method.
The red dotted curve represents the environment. For $y\le0$, $\mathbf g(y)=1-\frac{1}{2(1+e^y)}$.
For $y\ge0$, we use
$1-\mathbf g(y)=\frac14(1+\frac{y}{2\alpha})^{-\alpha}$ when $\alpha>0$,
and $1-\mathbf g(y)=\frac{1}{4(1+\frac1{20}\ln(1+10y))}$ when $\alpha=0$. The same colours and axis limits are used for all values of $\alpha$. Writing $M_\alpha$ for the numerical supremum of the admissible initial values, the solid curves correspond to various values of $U(0)$.}
    \label{fig:waves}
\end{figure}

 \Cref{fig:waves} illustrates forced-wave
profiles for several values of $\alpha$, including regimes beyond
the scope of \Cref{thm:forcedwave2}.

\subsection{The remaining speeds: \texorpdfstring{$0<\s<2$}{0<s<2} and \texorpdfstring{$\s>\s_{\mathrm c}$}{s>sc}}\label{sec:intro-other}
For $0<\s<2$ the front lies a distance $(2-\s)t+o(t)$ ahead of the shift, and the corrector plays no role. At time $\tau$ the leading edge sees the growth rate $\g((2-\s)\tau)$ instead of $1$, and the defect accumulated up to time $t$ is
\begin{equation}
\int_0^t(1-\g)\big((2-\s)\tau\big)\dd\tau=\frac{1}{2-\s}\int_0^{(2-\s)t}(1-\g(y))\dd y.
\end{equation}
The threshold for logarithmic divergence is therefore $\alpha=1$, not $\alpha=2$. We use the analogues of \eqref{hyp:inverse-square-equiv}--\eqref{hyp:inverse-square-BV} with the weight $y$ in place of $y^2$:

\begin{itemize}
\item[$\star$]
 There exists $\a \geq 0$ such that  \begin{equation}\label{hyp:inverse-square-equiv-prime}\tag{G1'}
    \lim_{y \to + \infty} y \,(1-\g(y)) = \a.
\end{equation}

\item[$\star$] There exist $Y>0$ and a function $\g_0$ such that 
\begin{equation}\label{hyp:inverse-square-BVprime}\tag{G2'}
\operatorname{Var}_{[Y,\infty)}\g_0<\infty,
\qquad
\int_Y^\infty
\left|y(1-\g(y))-\g_0(y)\right|
\frac{\dd y}{y}<\infty.
\end{equation}
    \end{itemize}
Note that the constant $\a$ in \eqref{hyp:inverse-square-equiv-prime} is not the one in \eqref{hyp:inverse-square-equiv}, and that \eqref{hyp:inverse-square-BVprime} implies \eqref{hyp:inverse-square-equiv-prime}.

\begin{theorem}\label{thm:cauchy-subcritical}
Assume $0<\s<2$, and let $n$ solve \eqref{eq:mainshift}.
For every $\kappa\in(0,1-a)$, the following statements hold.

\medskip
\noindent (i) If $1-\g\in\mathsf{RV}_{-\alpha}$ for some $0\le\alpha<1$, then
\begin{equation}
\xi_\kappa(t)
=2t-\frac{1}{2-\s}\int_0^{(2-\s)t}(1-\g(y))\dd y
+o\left(\int_0^t(1-\g(y))\dd y\right).
\end{equation}

\medskip
\noindent (ii) Assume \eqref{hyp:inverse-square-equiv-prime}. Then
\begin{equation}
\xi_\kappa(t)
=2t-\left(\frac{3}{2}+\frac{\mathfrak a}{2-\s}\right)\ln (1+t)
+o(\ln (1+t)).
\end{equation}
\medskip
\noindent (iii) Assume \eqref{hyp:inverse-square-equiv-prime}, \eqref{hyp:inverse-square-BVprime} and
$\int_1^\infty\frac{|h(t)|}{t^2}\dd t<\infty$. Then
\begin{equation}\label{e.261125}
\xi_\kappa(t)
=2t-\frac{3}{2}\ln t
-\frac{1}{2-\s}\int_1^{(2-\s)t}(1-\g(y))\dd y+O(1).
\end{equation}

\end{theorem}

In view of (ii), the level set asymptotics recover the homogeneous coefficient of $\ln t$ whenever $y(1-\g(y)) \to 0$ as $y\to\infty$; smaller unbounded corrections may persist, as part~(iii) shows (see also \cite{Ducrot2015}). 
For example, if $h=0$ and $1-\g(y)=\frac{1}{y\ln y}$ for large $y$, part~(iii) gives
\begin{equation}
\xi_\kappa(t)=2t-\frac{3}{2}\ln t -\frac{\ln\ln t}{2-\s}+O(1).
\end{equation}

For $\s>\s_{\mathrm c}$ the environment no longer pulls the front, and the Bramson correction is recovered, irrespective of the right-hand tail of $\g$ and of the delay.

\begin{theorem}[No pulling: $\s>\s_{\mathrm c}$]
\label{thm:cauchy-no-pulling}
Assume that $\s>\s_{\mathrm c}$. Under the standing hypotheses,
and without any further restriction on the right-hand tail of
$\g$ or on the sublinear delay $h$, the solution satisfies
\begin{equation}
    \lim_{L\to+\infty}\limsup_{t\to+\infty}
    \left(
        \sup_{x\leq\xi(t)-L}|n(t,x)-(1-a)|
        +\sup_{x\geq\xi(t)+L}n(t,x)
    \right)=0,
\end{equation}
where
\begin{equation}
    \xi(t)=2\sqrt{1-a}\,t
    -\frac{3}{2\sqrt{1-a}}\ln(1+t).
\end{equation}
\end{theorem}

\Cref{tab:summary} collects the leading correction for an exactly linear shift in all regimes.

\begin{table}[H]
\begin{center}\small
\renewcommand{\arraystretch}{1.9}
\begin{tabular}{@{}llll@{}}
\toprule
Speed & Tail of $1-\g$ & $\xi_\kappa(t)-c_\star t$ for $h\equiv0$ & Statement\\
\midrule
$0<\s<2$ & $\mathsf{RV}_{-\alpha}$, $0\le\alpha<1$ & $-\frac{1}{2-\s}\int_0^{(2-\s)t}(1-\g(y))\dd y$ & \Cref{thm:cauchy-subcritical}(i)\\
 & \eqref{hyp:inverse-square-equiv-prime} & $-\big(\frac32+\frac{\a}{2-\s}\big)\ln(1+t)$ & \Cref{thm:cauchy-subcritical}(ii)\\
$\s=2$ & $\mathsf{RV}_{-\alpha}$, $0\le\alpha<2$ & $-\frac{\Theta_\alpha}{1-\sqrt a}\,\frac{\r(t)^2}{1+t}$ & \Cref{thm:BLW1}\\
 & \eqref{hyp:inverse-square-equiv}& $-\frac{\rho}{1-\sqrt a}\ln(1+t)$ & \Cref{thm:BLW2}\\
$2<\s<\s_{\mathrm c}$ & $\mathsf{RV}_{-\alpha}$, $0\le\alpha<2$ & $-\frac{1}{\lambda_\star}\vartheta_\s^{\frac{2-\alpha}{2+\alpha}}\Theta_\alpha\,\frac{\r(t)^2}{1+t}$ & \Cref{thm:BLW1}\\
 & \eqref{hyp:inverse-square-equiv}& $-\frac{\rho}{\lambda_\star}\ln(1+t)$ & \Cref{thm:BLW2}\\
$\s=\s_{\mathrm c}$ & $\mathsf{RV}_{-\alpha}$, $0\le\alpha<2$ & $-\frac{3}{2\lambda_\star}\ln(1+t)$ & \Cref{thm:BLW1}\\
 & \eqref{hyp:inverse-square-equiv}& $-\frac{\min\{3,\rho+1\}}{2\lambda_\star}\ln(1+t)$ & \Cref{thm:BLW2}\\
$\s>\s_{\mathrm c}$ & Any & $-\frac{3}{2\sqrt{1-a}}\ln(1+t)$ & \Cref{thm:cauchy-no-pulling}\\
\bottomrule
\end{tabular}
\end{center}
\caption{Leading correction to the front position for an exactly linear shift, $h\equiv0$, read off from the theorems of this introduction with $A=0$ or $\ell=0$. Each entry holds up to an error of lower order, specified in the corresponding statement. In the rows assuming \eqref{hyp:inverse-square-equiv-prime} or \eqref{hyp:inverse-square-equiv}, $\a$ denotes the corresponding tail limit. Faster tails are included by taking $\a=0$.}
\label{tab:summary}
\end{table}

\subsection{Heuristics: the optimal path and the scale \texorpdfstring{$\r(t)$}{r(t)}}\label{sec:heuristics}

The computations of this subsection are formal and are not used in the proofs. They show that three regimes of sublinear corrections come from a single variational problem.

\medskip
\noindent\textbf{The Dirichlet problem ahead of the shift.}
As in \cite{HamelNolenRoquejoffreRyzhik2013,LamWu2026,BouinLamWu2026}, we measure the population ahead of the shift by the solution of
\begin{equation}\label{eq:model}
\begin{cases}
u_t=u_{xx}+u\left(\g(x-s(t))-u\right),&t>0,\quad x>s(t),\\
u(t,s(t))=0,&t>0,\\
u(0,x)=u_0(x),&x\ge0,
\end{cases}
\end{equation}
where $u_0\in \mathsf{L}^\infty((0,\infty))$ is nontrivial, compactly supported, and $0\leq u_0\leq1$. In the frame of the shift,
\begin{equation}\label{eq:not}
v(t,y)=u(t,s(t)+y),\qquad
v_t=v_{yy}+(\s-\dot{h})v_y+\g v-v^2,\qquad v(t,0)=0,
\end{equation}
and $0<v<1$ for $t,y>0$. The quantity that governs the front is $u(t,s(t)+1)=v(t,1)$.

\medskip
\noindent\textbf{Reduction to a potential.}
Take $h\equiv0$, neglect $-v^2$, and write $Q:=1-\g\geq0$ and
\begin{equation}\label{eq:heur-gauge}
v(t,y)=\exp\left(-\left(\frac{\s^2}{4}-1\right)t-\frac{\s}{2}\,y\right)\,w(t,y),
\qquad
w_t=w_{yy}-Q(y)\,w,\quad w(t,0)=0.
\end{equation}
The first factor produces the speed $c_\star$; the dependence on the environmental tail is entirely in $w(t,1)$.

\medskip
\noindent\textbf{The guiding principle.} By the Feynman--Kac formula, $w(t,1)$ is an average over the Brownian paths $X$ with generator $\partial_{yy}$ that start at height one, stay positive, and are back at height $O(1)$ at time $t$, each weighted by $\exp(-\int_0^t Q(X_\tau)\dd \tau)$. Following a curve $\xi$ costs a probability of order $\exp(-\int_0^t\frac{\xi'(\tau)^2}{4}\dd \tau)$ (Schilder's theorem). Optimising over the curve,
\begin{equation}\label{eq:heur-var}
-\ln w(t,1)=\mathcal A(t)+\mathcal F(t),\qquad\mathcal A(t):=\min_{\substack{\xi(0)=\xi(t)=1\\ \xi>0}}\int_0^t\left(\frac{\xi'(\tau)^2}{4}+Q(\xi(\tau))\right)\dd \tau,
\end{equation}
where $\mathcal F(t)$ accounts for the fluctuations around the optimal path. For $Q\equiv0$, $\mathcal A\equiv0$ and $\mathcal F(t)=\frac32\ln t+O(1)$: a factor $t^{-\frac12}$ for the return and $t^{-1}$ for staying positive, by the ballot theorem \cite{zeitouni2012branching}. This is the coefficient $\frac32$ of Bramson. The regime is decided by the size of $\mathcal A(t)$ compared with $\ln t$:
\begin{equation}\label{eq:heur-action}
\mathcal A(t)\approx
O(1)\ (\alpha>2),\qquad
\sqrt{\a}\,\ln t\ (\alpha=2),\qquad
\Theta_\alpha\,\frac{\r(t)^2}{t}\ (0<\alpha<2),
\end{equation}
and the maximal height $M(t)$ of the optimal path is of order $t^{\frac{2}{2+\alpha}}$, much smaller than, comparable to, or much larger than the size $\sqrt t$ of the free fluctuations.

\begin{figure}[t]
\centering
\providecommand{\figdata}{figdata}
\providecommand{\figscale}{0.75}
\providecommand{\figfont}{\footnotesize}
\providecommand{\figfontsmall}{\scriptsize}
\begin{tikzpicture}[scale=\figscale, line cap=round, line join=round, font=\figfont,
  slowA/.style={figslow, line width=1.0pt},
  slowB/.style={figslow, line width=0.55pt},
  fastA/.style={figfast, line width=0.8pt, dash pattern=on 5pt off 1.5pt on 1pt off 1.5pt},
  fastB/.style={figfast, line width=0.8pt, dash pattern=on 3pt off 2pt}]

\begin{scope}[x=0.0685cm, y=0.10cm]
  \fill[figtube] plot file {\figdata/tube.table} -- cycle;
  \draw[slowA] plot file {\figdata/opt_half.table};
  \draw[slowB] plot file {\figdata/opt_1.table};
  \draw[fastA] plot file {\figdata/opt_2.table};
  \draw[fastB] plot file {\figdata/opt_3.table};
  \draw[line width=0.8pt] (0,0) -- (200,100);

  \draw[-{Stealth[length=5pt]}] (0,0) -- (227,0) node[below=2pt] {$x$};
  \draw[-{Stealth[length=5pt]}] (0,0) -- (0,108) node[left] {$\tau$};
  \foreach \xx/\lab in {0/0, 100/t, 200/2t} \draw (\xx,0) -- (\xx,-1.2) node[below] {$\lab$};
  \foreach \yy/\lab in {50/\frac t2, 100/t} \draw (0,\yy) -- (-1.5,\yy) node[left] {$\lab$};
  \draw[figguide, densely dotted] (0,100) -- (200,100);
  \draw[figguide, densely dotted] (0,50) -- (100,50);

  \node[figguide, anchor=west] at (135,96) {behind the shift};
  \node[figguide, anchor=west] at (150,50) {ahead of the shift};

  \draw[figguide, line width=0.3pt] (91,45.65) rectangle (131,54.35);
  \draw[figguide, line width=0.3pt] (91,54.35) -- (8.76,66) (131,54.35) -- (108.76,66);
  \node[figguide, anchor=east] (dr) at (53,40) {diffusive region};
  \draw[figguide, line width=0.3pt] (dr.east) -- (73.5,34.6);
\end{scope}

\begin{scope}[shift={(-14.984cm,-4.8125cm)}, x=0.17125cm, y=0.25cm]
  \begin{scope}
    \clip (91,45.65) rectangle (131,54.35);
    \fill[figtube] plot file {\figdata/tube.table} -- cycle;
    \draw[figguide, densely dotted] (80,50) -- (140,50);
    \draw[slowA] plot file {\figdata/opt_half.table};
    \draw[slowB] plot file {\figdata/opt_1.table};
    \draw[fastA] plot file {\figdata/opt_2.table};
    \draw[fastB] plot file {\figdata/opt_3.table};
    \draw[line width=0.8pt] (0,0) -- (200,100);
  \end{scope}
  \draw[figguide, line width=0.3pt] (91,45.65) rectangle (131,54.35);
  \node[figguide, anchor=east, font=\figfontsmall, inner sep=1.5pt] at (91,50) {$\frac t2$};

  \foreach \xx/\lab in {108.70/{x=s(\tau)}, 115.78/{\alpha=3}, 118.69/{\alpha=2}, 124.64/{\alpha=1}, 128.79/{\alpha=\frac12}}
    \node[rotate=45, anchor=south west, inner sep=1.5pt, font=\figfontsmall] at (\xx,54.35) {$\lab$};
\end{scope}

\begin{scope}[shift={(8.75cm,1.95cm)}, x=0.95cm, y=1.2cm]
  \draw[figguide, densely dotted] (1,0.0525) -- (6,0.0525);
  \draw[slowA] plot file {\figdata/peak_half.table};
  \draw[slowB] plot file {\figdata/peak_1.table};
  \draw[fastA] plot file {\figdata/peak_2.table};
  \draw[fastB] plot file {\figdata/peak_3.table};
  \draw (1,-0.72) rectangle (6,1.62);
  \foreach \xx in {1,...,6} \draw (\xx,-0.72) -- (\xx,-0.78) node[below, font=\figfontsmall] {$10^{\xx}$};
  \foreach \yy/\lab in {-0.5229/0.3, 0/1, 0.4771/3, 1/10, 1.4771/30} \draw (1,\yy) -- (0.94,\yy) node[left, font=\figfontsmall] {$\lab$};
  \node[anchor=west, font=\figfontsmall] at (6.42,-0.99) {$t$};
  \node[anchor=south west, inner sep=1pt, font=\figfontsmall] at (1,1.66) {$\frac{M(t)}{\sqrt t}$};
  \node[anchor=west, font=\figfontsmall] at (6.05,1.50) {$\alpha=\frac12$};
  \node[anchor=west, font=\figfontsmall] at (6.05,0.87) {$\alpha=1$};
  \node[anchor=west, font=\figfontsmall] at (6.05,0.03) {$\alpha=2$};
  \node[anchor=west, font=\figfontsmall] at (6.05,-0.55) {$\alpha=3$};
\end{scope}
\end{tikzpicture}
\caption[Optimal paths ahead of the moving boundary]{Optimal paths ahead of the moving boundary, in the coordinates $(x,\tau)$ of \eqref{eq:mainshift} and at true scale, for $s(\tau)=2\tau$, $Q(y)=y^{-\alpha}$ and $t=100$. Each curve is $x=s(\tau)+\xi(\tau)$, where $\xi$ minimises the action in \eqref{eq:heur-var}, and $M(t)=\xi(\frac t2)$ is its maximal height. The grey region is $s(\tau)\le x\le s(\tau)+4\sqrt{\frac{\tau(t-\tau)}{\pi t}}$; its width is the mean height of a Brownian path with generator $\partial_{yy}$ conditioned to stay ahead of the boundary and to return to it at time $t$, when $Q\equiv0$. Upper left: enlargement of the window around $\tau=\frac t2$. Inset: $\frac{M(t)}{\sqrt t}$ against $t$ on logarithmic axes; the dotted line is the top of the grey region at $\tau=\frac t2$.}
\label{fig:spacetime}
\end{figure}
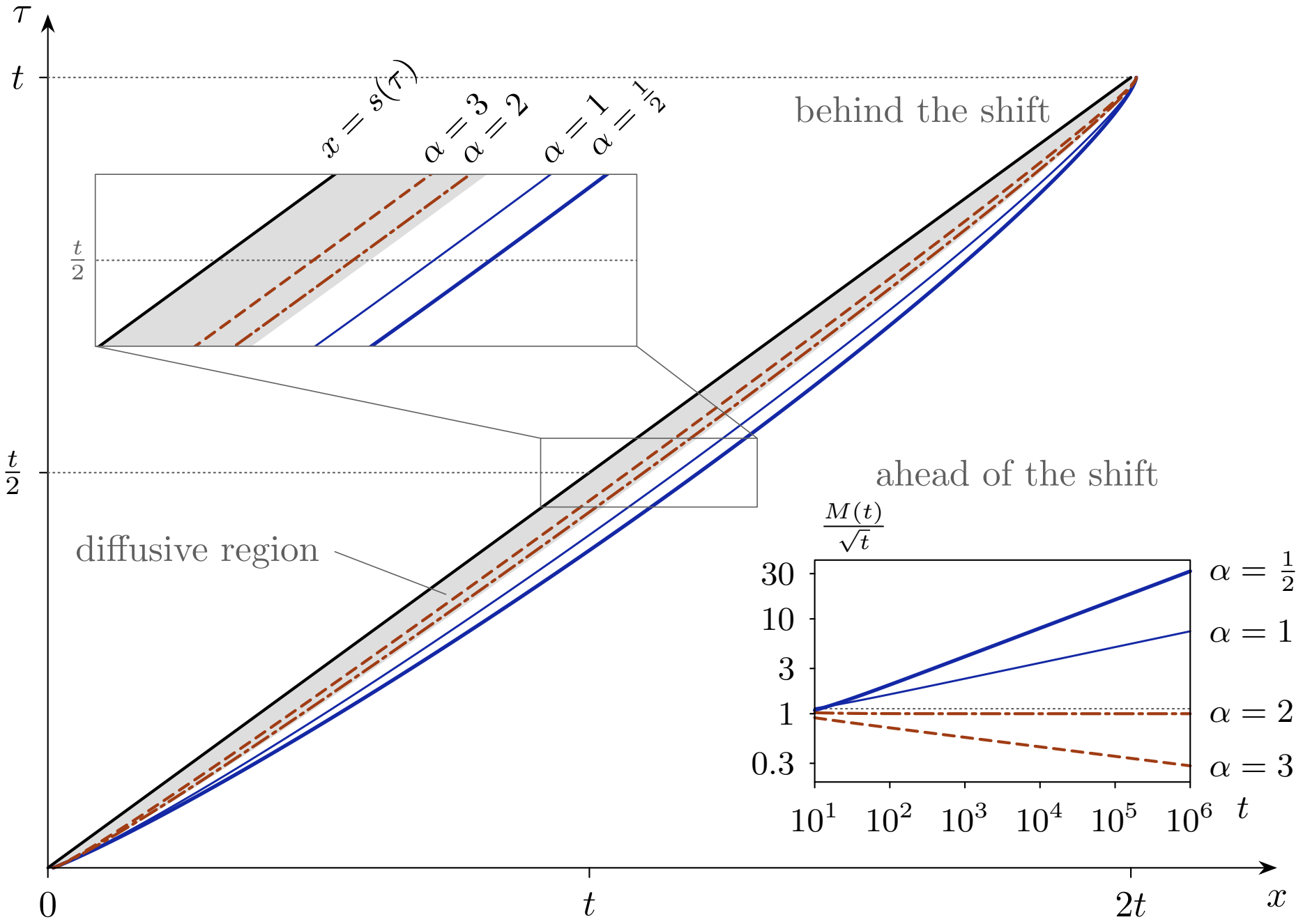

\medskip
\noindent\textbf{Slower tails: the action dominates.}
Let $0<\alpha<2$. A path that spends most of the time at heights of order $L\gg\sqrt t$ pays of order $\frac{L^2}{t}$ to get there and back, and $t\,Q(L)$ to survive. The best height balances them, $\frac{L^2}{t^2}\approx Q(L)$, which is \eqref{eq:balance-intro}. For $Q(y)\sim\a\,y^{-\alpha}$ this gives $\r(t)\sim\a^{\frac{1}{2+\alpha}}t^{\frac{2}{2+\alpha}}$ and $\frac{\r(t)^2}{t}\sim\a^{\frac{2}{2+\alpha}}t^{\frac{2-\alpha}{2+\alpha}}$. Inserting $\xi(\tau)=\r(t)\,\zeta(\frac \tau t)$ in \eqref{eq:heur-var},
\begin{equation}\label{eq:heur-theta}
\mathcal A(t)\sim\Theta_\alpha\,\frac{\r(t)^2}{1+t},\qquad\Theta_\alpha=\min_{\substack{\zeta\in \mathsf{H}^1_0(0,1)\\ \zeta>0}}\int_0^1\left(\frac{\zeta'(\sigma)^2}{4}+\frac{1}{\zeta(\sigma)^{\alpha}}\right)\dd\sigma.
\end{equation}
Its explicit value \eqref{eq:globaltheta} is computed in \Cref{prop:theta}, where
$\Theta_\alpha$ is also identified with the value at the origin of the
Hamilton--Jacobi phase of \cite{BouinHenderson2021}, on which our barriers are built.
(For $\alpha=0$ the infimum is approached by paths close to $0$, the kinetic term is
negligible, and $\Theta_0=1$.) The action has a simpler reading. Time-invariance of the variational problem implies that the energy $\frac{\xi'^2}{4}-Q(\xi)$ is conserved along the optimal path, for fixed $t$; at the maximal height $M(t)$ along the path
we have $\xi'=0$, so the energy equals $-Q(M(t))$. Since the derivative of the minimal
action with respect to the time horizon is minus the energy,
\begin{equation}\label{eq:heur-rate}
\frac{\mathrm d}{\mathrm dt}\mathcal A(t)=Q(M(t)),\qquad
\mathcal A(t)=\mathcal A(1)+\int_1^t(1-\g)(M(\tau))\dd\tau,
\end{equation}
where $M(\tau)$ is the maximal height of the optimal path for the horizon $\tau$.
Thus the population at the boundary decays as if its growth rate were $\g(M(t))$,
the growth rate at the top of the optimal path. The same mechanism appears for
$\s<2$ in \Cref{thm:cauchy-subcritical}: there the front leads the shift by
$(2-\s)\tau$, and the defect $(1-\g)((2-\s)\tau)$ accumulates in the same way.

\medskip
\noindent\textbf{Inverse-square and faster tails: the fluctuations decide.}
Let now $\alpha\ge2$. The action is at most logarithmic and the optimal path does not leave the diffusive scale, so $\mathcal A(t)\lesssim\mathcal F(t)\asymp\ln t$. Under \eqref{hyp:inverse-square-equiv}, the variational problem predicts the right scale but not the coefficient: $\mathcal A(t)=\sqrt{\a}\ln t+O(1)$, whereas the exponent of $w(t,1)$ is $\rho(\a)=1+\sqrt{\a+\frac14}$; the ratio between the two agree only as $\a\to\infty$. Writing $w=\m\varphi$ removes the potential and the boundary condition, at the price of a drift:
\begin{equation}\label{eq:heur-doob}
\varphi_t=\varphi_{yy}+\frac{2\m'(y)}{\m(y)}\,\varphi_y.
\end{equation}
For $Q\equiv0$, $\m(y)=y$ and \eqref{eq:heur-doob} is the radial heat equation in dimension three. Under \eqref{hyp:inverse-square-equiv}, $\frac{y\m'(y)}{\m(y)}\to p=\frac12(1+\sqrt{1+4\a})$ and \eqref{eq:heur-doob} is the radial heat equation in dimension $2p+1$, with fundamental solution $t^{-(p+\frac12)}e^{-\frac{y^2}{4t}}$. The conservation of $\int_0^\infty\m\,w\dd y$, with the ansatz $w\approx c(t)\m(y)e^{-\frac{y^2}{4t}}$, retains the slowly varying factors:
\begin{equation}\label{eq:heur-alg}
w(t,1)\asymp\frac{1}{\sqrt t\,\m(\sqrt t)^2}.
\end{equation}
Thus $\ln w(t,1)=-\rho\ln t+o(\ln t)$ with $\rho=p+\frac12$, which is \Cref{thm:BLW2}, and the critical delay of \Cref{thm:BLW3,thm:forcedwave2} is the logarithm of the denominator in \eqref{eq:heur-alg}. For $\alpha>2$, and more generally when $\int_1^\infty y\,(1-\g(y))\dd y<\infty$, the potential acts only during the time of order one that the path spends near the boundary, since $\int_1^tQ(\sqrt \tau)\dd \tau=2\int_1^{\sqrt t}y\,Q(y)\dd y$, and the Bramson regime of \cite{BouinLamWu2026} is recovered.

\medskip
\noindent\textbf{A delay on the critical scale.}
For $s(t)=\s t-h(t)$, the same gauge with an extra factor $e^{\frac{\s}{2}h(t)}$ gives $w_t=w_{yy}-\dot h\,w_y-Q\,w$. When $\dot h\to0$ regularly, the delay acts to leading order only through $e^{\frac{\s}{2}h(t)}$: the boundary sits further back, where the reference exponential is larger. A delay is visible exactly when it is comparable to $-\ln w(t,1)$, that is, $\frac{(1+t)h(t)}{\r(t)^2}\to A$ for $\alpha<2$ and $\frac{h(t)}{\ln(1+t)}\to\ell$ for $\alpha=2$. For $\s>2$,
\begin{equation}\label{eq:heur-boundary}
\ln v(t,1)\approx-\left(\frac{\s^2}{4}-1\right)t+
\begin{cases}
\displaystyle \left(\frac{\s A}{2}-\Theta_\alpha+o(1)\right)
     \frac{\r(t)^2}{1+t} ,&0\le\alpha<2,\\[3mm]
\displaystyle\frac{\s}{2}\,h(t)-\ln\big(\r(t)\,\m(\r(t))^2\big),&\alpha=2,
\end{cases}
\end{equation}
which is made rigorous in \Cref{thm:main-super}. For $\s=2$ the boundary value is capped at order one by the nonlinearity once the delay exceeds the cost, and $A-\Theta_\alpha$ becomes $-(\Theta_\alpha-A)_+$ (\Cref{thm:main-slow,thm:main-inverse}).

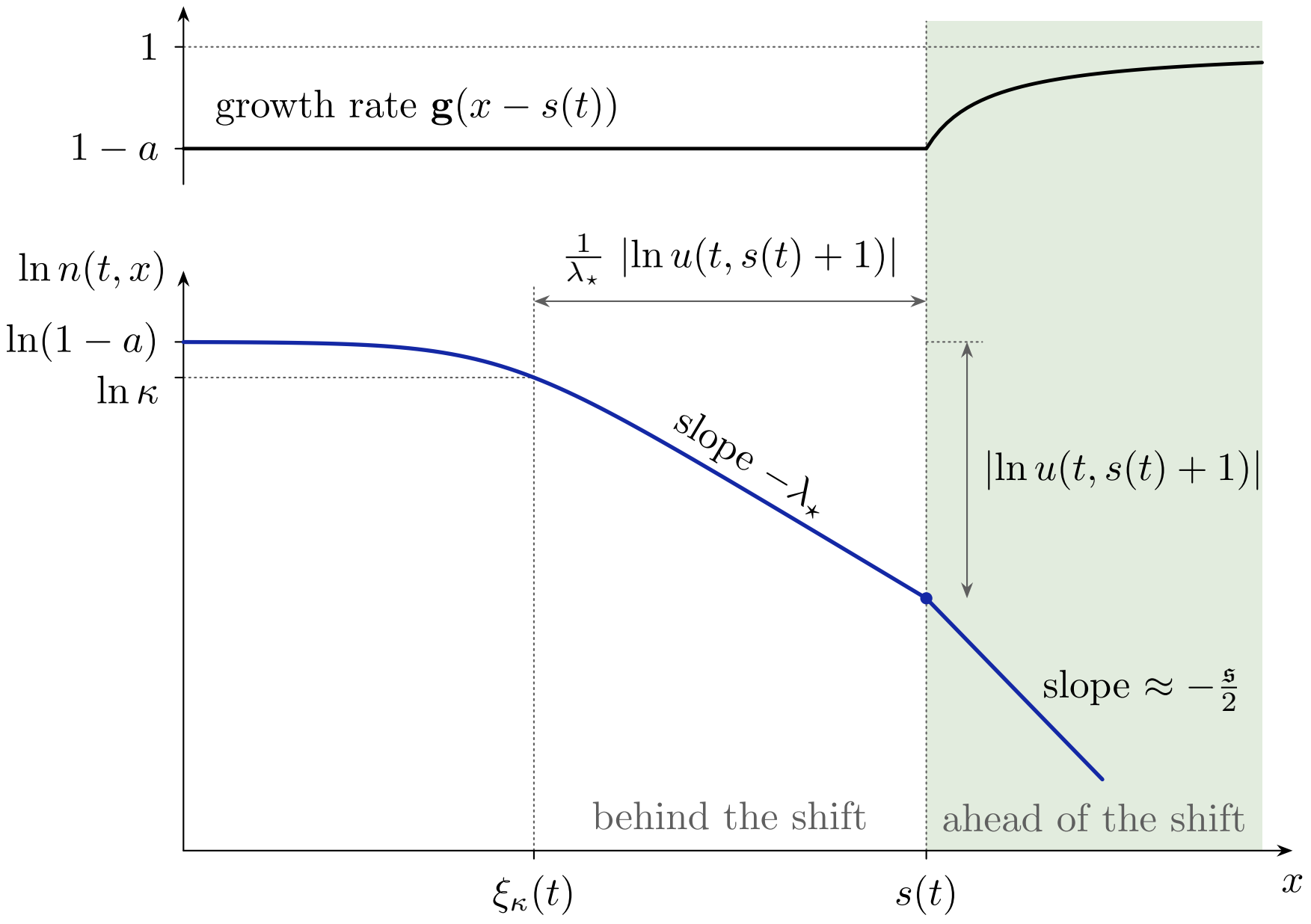
\begin{figure}[t]
\centering
\begin{tikzpicture}[line cap=round, line join=round, font=\footnotesize, >={Stealth[length=4pt]}, scale=0.9]
  \fill[figfav] (7.6,-5.0) rectangle (10.9,3.15);
  \draw[figguide, densely dotted] (7.6,-5.0) -- (7.6,3.15);
  \draw[figguide, densely dotted] (3.744,-5.0) -- (3.744,0.55);
  \draw[->] (0.3,1.55) -- (0.3,3.3);
  \draw[figguide, densely dotted] (0.3,2.9) -- (10.9,2.9);
  \draw[line width=0.9pt] (0.3,1.9) -- (7.6,1.9) -- plot[domain=7.6:10.9, samples=50] (\x,{2.9-1/(1+(\x-7.6)/0.6)});
  \draw (0.3,1.9) -- (0.22,1.9) node[left] {$1-a$};
  \draw (0.3,2.9) -- (0.22,2.9) node[left] {$1$};
  \node[anchor=south west] at (0.45,1.95) {growth rate $\g(x-s(t))$};
  \draw[->] (0.3,-5.0) -- (0.3,0.7) node[left] {$\ln n(t,x)$};
  \draw[->] (0.3,-5.0) -- (11.2,-5.0) node[below=2pt] {$x$};
  \draw[figguide, densely dotted] (0.3,-0.35) -- (3.744,-0.35);
  \draw (0.3,0) -- (0.22,0) node[left] {$\ln(1-a)$};
  \draw (0.3,-0.35) -- (0.22,-0.35) node[left, yshift=-3pt] {$\ln\kappa$};
  \draw[figslow, line width=1.0pt] plot[domain=0.3:7.6, samples=90] (\x,{-(1/3)*ln(1+exp(1.8*(\x-3.4)))}) -- (9.33,-4.30);
  \fill[figslow] (7.6,-2.52) circle (1.7pt);
  \draw[<->, figguide] (3.744,0.4) -- (7.6,0.4) node[midway, above, text=black] {$\frac{1}{\lambda_\star}\,\left\vert\ln u(t,s(t)+1)\right\vert$};
  \draw[<->, figguide] (8.0,0) -- (8.0,-2.52) node[midway, right, text=black] {$\left\vert\ln u(t,s(t)+1)\right\vert$};
  \draw[figguide, densely dotted] (7.6,0) -- (8.15,0);
  \node[rotate=-31, anchor=south, inner sep=2pt] at (5.75,-1.42) {slope $-\lambda_\star$};
  \node[anchor=west, inner sep=3pt] at (8.62,-3.42) {slope $\approx-\frac{\s}{2}$};
  \draw (3.744,-5.0) -- (3.744,-5.08) node[below] {$\xi_\kappa(t)$};
  \draw (7.6,-5.0) -- (7.6,-5.08) node[below] {$s(t)$};
  \node[figguide, anchor=south] at (5.67,-4.95) {behind the shift};
  \node[figguide, anchor=south] at (9.25,-4.97) {ahead of the shift};
\end{tikzpicture}
\caption{Schematic profile of the solution at a large time $t$, for $2<\s<\s_{\mathrm c}$. Top: the growth rate. Bottom: $\ln n(t,x)$. Behind the shift $n$ decays at the rate $\lambda_\star=\frac{\s}{2}-\sqrt a$; ahead of the shift the decay is close to $\frac{\s}{2}$. The horizontal distance illustrates \eqref{eq:heur-match}.}
\label{fig:profile}
\end{figure}

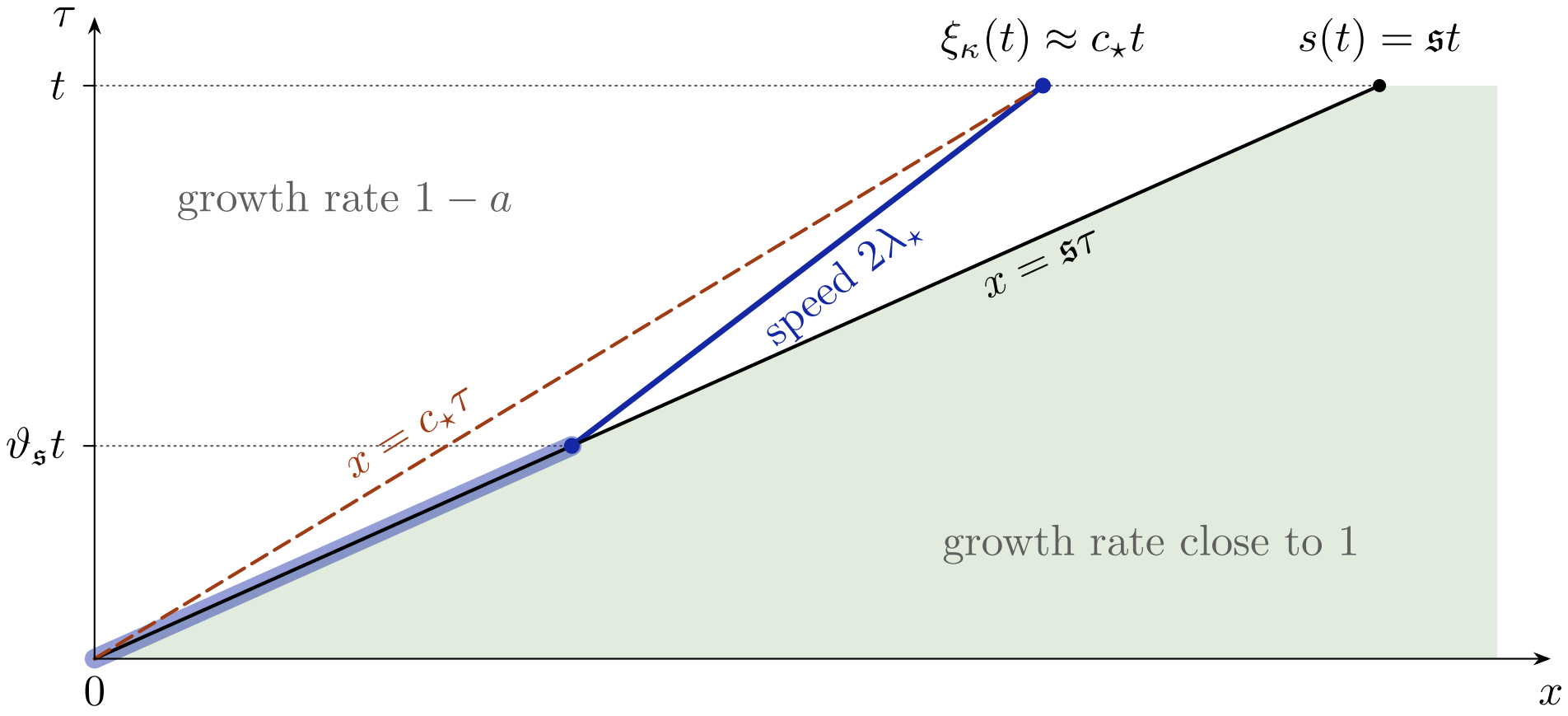
\begin{figure}[t]
\centering
\begin{tikzpicture}[x=4.3cm, y=4.6cm, line cap=round, line join=round, font=\footnotesize, >={Stealth[length=4pt]}]
  \fill[figfav] (0,0) -- (2.4,1) -- (2.62,1) -- (2.62,0) -- cycle;
  \draw[figguide, densely dotted] (0,1) -- (2.4,1);
  \draw[figguide, densely dotted] (0,0.3714) -- (0.8914,0.3714);
  \draw[figslow, line width=4.5pt, opacity=0.45] (0,0) -- (0.8914,0.3714);
  \draw[figslow, line width=1.3pt] (0.8914,0.3714) -- (1.7714,1);
  \draw[line width=0.8pt] (0,0) -- (2.4,1);
  \draw[figcrit, line width=0.8pt, dash pattern=on 4pt off 2pt] (0,0) -- (1.7714,1);
  \fill[figslow] (0.8914,0.3714) circle (1.8pt);
  \fill[figslow] (1.7714,1) circle (1.8pt);
  \fill (2.4,1) circle (1.5pt);
  \draw[->] (0,0) -- (2.72,0) node[below=2pt] {$x$};
  \draw[->] (0,0) -- (0,1.12) node[left] {$\tau$};
  \foreach \yy/\lab in {0.3714/{\vartheta_\s t}, 1/t} \draw (0,\yy) -- (-0.02,\yy) node[left] {$\lab$};
  \node[below] at (0,0) {$0$};
  \node[above] at (1.7714,1.01) {$\xi_\kappa(t)\approx c_\star t$};
  \node[above] at (2.4,1.01) {$s(t)=\s t$};
  \node[rotate=24.5, anchor=north, inner sep=3pt] at (1.75,0.729) {$x=\s\tau$};
  \node[rotate=31.8, anchor=south, inner sep=3pt, text=figcrit] at (0.62,0.35) {$x=c_\star\tau$};
  \node[rotate=37.9, anchor=north, inner sep=3pt, text=figslow] at (1.36,0.706) {speed $2\lambda_\star$};
  \node[figguide, anchor=west] at (0.12,0.80) {growth rate $1-a$};
  \node[figguide, anchor=west] at (1.55,0.2) {growth rate close to $1$};
\end{tikzpicture}
\caption{The path that feeds the front in the nonlocal pulling regime, for $a=\frac14$ and $\s=2.4$ ($\lambda_\star=0.7$, $c_\star\approx1.77$, $\vartheta_\s\approx0.37$). The path follows the shift until the time $\vartheta_\s t$, then crosses the region of growth rate $1-a$ at the speed $2\lambda_\star$. The correction at time $t$ is inherited from the boundary value at time $\vartheta_\s t$.}
\label{fig:theta}
\end{figure}

\medskip
\noindent\textbf{From the boundary value to the front location.}
For $\s\in(2,\s_{\mathrm c})$, behind the shift the growth rate is close to $1-a$ and $n$ decays in $x$ at the rate $\lambda_\star=\frac{\s}{2}-\sqrt a$ (\Cref{fig:profile}). If the profile behind the shift were in equilibrium with the boundary value, the front would be at
\begin{equation}\label{eq:heur-match}
s(t)+\frac{1}{\lambda_\star}\ln u(t,s(t)+1),
\end{equation}
and, since $\frac{\s}{2}-\lambda_\star=\sqrt a$, the net displacement for $\alpha<2$ would be $-\frac{\Theta_\alpha-\sqrt a\,A}{\lambda_\star}\frac{\r(t)^2}{1+t}$. A modulation of the amplitude behind the shift travels at the speed $2\lambda_\star$, so what reaches the front at time $t$ left the boundary at the time $\vartheta_\s t$ (\Cref{fig:theta}), and $\frac{\r(\vartheta_\s t)^2}{1+\vartheta_\s t}\sim\vartheta_\s^{\frac{2-\alpha}{2+\alpha}}\frac{\r(t)^2}{1+t}$ by regular variation. This is the second line of \eqref{eq:xi-asymptotics}. A logarithm does not see the difference between $t$ and $\vartheta_\s t$, which gives the coefficient $\frac{\rho-\sqrt a\,\ell}{\lambda_\star}$ of \Cref{thm:BLW2}. As $\s\downarrow2$, $\vartheta_\s\to1$ and $\lambda_\star$ is replaced by $1-\sqrt a$, which gives $\mathcal C_\alpha(A)$ and $\mathcal C_2(\ell)$.

\medskip
\noindent\textbf{The critical pulling speed.}
As $\s\uparrow\s_{\mathrm c}$, $\vartheta_\s\to0$, and at $\s=\s_{\mathrm c}$ the front of the homogeneous equation with growth rate $1-a$, with its Bramson delay $\frac{3}{2\lambda_\star}\ln t$, travels at the same speed $c_\star$ as the pulled front. What the boundary emits at a time $\tau\ll t$ must cover the additional distance $(\s_{\mathrm c}-c_\star)\tau=2\sqrt a\,\tau$ by diffusion, at the cost $\frac{a\tau^2}{t}$, and carries the gain $(\sqrt a\,A-\Theta_\alpha)\frac{\r(\tau)^2}{1+\tau}$. Optimising in $\tau$ gives $S_D(t)$ with $D=\sqrt a\,A-\Theta_\alpha$, and the pulling wins when $D>0$: this is the threshold $A=\frac{\Theta_\alpha}{\sqrt a}$ in \eqref{eq:xi-asymptotics}.

\medskip
\noindent\textbf{What the heuristics do not give.}
These arguments identify scales and leading constants, but they do not control the errors; in particular they say nothing about the front position up to a bounded error, which for inverse-square tails requires \eqref{hyp:inverse-square-BV} (\Cref{thm:BLW3}). The rigorous versions of \eqref{eq:heur-theta}, \eqref{eq:heur-alg} and \eqref{eq:heur-boundary} are \Cref{thm:main-slow,thm:main-inverse,thm:main-super}, in that order.

\subsection{Strategy and organisation}\label{sec:intro-organisation}

We follow the strategy of \cite{LamWu2026,BouinLamWu2026}: we first estimate the boundary value $u(t,s(t)+1)$ of the Dirichlet problem \eqref{eq:model}, and then transfer these estimates to the Cauchy problem. The paper is organised as follows.
\begin{itemize}
\item[$\hexagon$]
(\Cref{sec:22}) We state the boundary estimates, \Cref{thm:main-slow,thm:main-inverse,thm:main-super}, and the properties of the scale $\r$, \Cref{lem:scale}.
\item[$\hexagon$] (\Cref{sec:m}) We study the stationary corrector $\m$ and prove \Cref{lem:riccati,lem:scale}. Under \eqref{hyp:inverse-square-BV}, we show that $\frac{y\m'(y)}{\m(y)}$ has finite total variation (\Cref{prop:gvariation}).
\item[$\hexagon$] (\Cref{sec:power}) We prove \Cref{thm:main-slow} for $0<\alpha<2$. The sub- and supersolutions combine the corrector $\m$ with the Hamilton--Jacobi phase of \cite{BouinHenderson2021}; regular variation controls the error on the whole half-line.
\item[$\hexagon$] (\Cref{sec:inverse}) We prove \Cref{thm:main-inverse}, which holds up to multiplicative constants. By \Cref{prop:gvariation}, we can use Gaussian barriers with slightly different widths, and the errors are integrable in time. The construction adapts \cite{BouinHenderson2021} and extends \cite{BouinLamWu2026}.
\item[$\hexagon$] (\Cref{sec:slow}) We prove \Cref{thm:main-slow} for $\alpha=0$, using Gaussian barriers.
\item[$\hexagon$] (\Cref{sec:supercriticalspeed}) We prove \Cref{thm:main-super} by reducing supercritical speeds to speed $2$.
\item[$\hexagon$] (\Cref{sec:proofshift}) We prove \Cref{thm:BLW1,thm:BLW2,thm:BLW3,thm:cauchy-subcritical,thm:cauchy-no-pulling} by transferring the boundary estimates to the Cauchy problem. We compare with homogeneous Fisher--KPP solutions whose initial tails reproduce the boundary estimates along $x=s(t)$. At $\s=\s_{\mathrm c}$ we use Bramson's centering results \cite{Bramson1983,Bramson1986}; in the inverse-square case, whether a weighted first moment is finite decides which centering formula applies. For $\s<2$, explicit sub- and supersolutions in a moving frame suffice.
\item[$\hexagon$] (\Cref{sec:forcedwave}) We prove convergence to a forced wave, \Cref{thm:forcedwave2}, combining \cite{BouinLamWu2026} and \cite{BouinHenderson2021}.
\item[$\hexagon$] (\Cref{sec:formal}) We examine formally the case $\s=2$, $A=\Theta_\alpha$, where the delay cancels the leading correction. The expansion predicts a logarithmic next term for $1<\alpha<2$, a modified coefficient at $\alpha=1$, additional powers of time for $0<\alpha<1$, and thresholds at $\alpha=\frac{2}{n+1}$. These finer asymptotics are left for future work.
\item[$\hexagon$] (\Cref{app:regular-variation}) We collect the results on regular variation from \cite{BinghamGoldieTeugels1989}.
\item[$\hexagon$] (\Cref{app:bramson}) We recall the results of Bramson used in \Cref{sec:proofshift}.
\end{itemize}

\section{Boundary estimates and properties of the scale}\label{sec:22}
Following \cite{LamWu2026,BouinLamWu2026}, we estimate the solution $n$ near the moving boundary $s(t)$. The relevant object is the boundary value $u(t,s(t)+1)$ of the Dirichlet problem \eqref{eq:model}, written as \eqref{eq:not} in the moving frame, which was introduced in \Cref{sec:heuristics}.

\begin{proposition}\label{thm:main-slow}
Assume $\s=2$ and $1-\g\in\mathsf{RV}_{-\alpha}$ with $0\le\alpha<2$. Assume either 
\begin{itemize}
    \item[$\to$] $h\equiv 0$, in which case we set $A=0$; 
    \item[$\to$] $h$ is eventually nondecreasing and concave, and satisfies
    \begin{equation}
        \lim_{t \to +\infty} \frac{(1+t)h(t)}{\r(t)^2} = A,
    \end{equation}
    for some $A>0$.
\end{itemize}
Then, for every $\eps>0$ and all sufficiently large times, the following bounds hold.
\begin{equation}\label{eq:globalstretch}
\begin{aligned}
\exp\!\left[(- \left( \Theta_\alpha-A \right)_+-\eps)\frac{\r(t)^2}{1+t}\right]
\lesssim u(t,s(t)+1)
\lesssim\min\!\left\{1,
\exp\!\left[(- \left( \Theta_\alpha-A \right)_++\eps)\frac{\r(t)^2}{1+t}\right]\right\}.
\end{aligned}
\end{equation}
\end{proposition}
The proof for $0<\alpha<2$ is in \Cref{sec:power}, while the case $\alpha=0$ (where $\Theta_0=1$) is proved in \Cref{sec:slow}.

Let us now discuss the boundary case $\alpha = 2$. For example, for $\overline{y}>0$, $p\geq1$ and $1-\g(y)=\frac{\a}{(y+\overline{y})^2}$, one may check that, with $p(p-1)=\a$,
\begin{equation}\label{eq:mexplicit}
 \m(y)=\frac{\overline{y}}{2p-1}
 \left[\left(1+\frac{y}{\overline{y}}\right)^p
 -\left(1+\frac{y}{\overline{y}}\right)^{1-p}\right].
\end{equation}
It satisfies $\m(0)=0$, $\m'(0)=1$, and $1-\g\le a$ for $\overline{y}$ sufficiently large.

\begin{proposition}\label{thm:main-inverse}
Let $\s=2$. Assume \eqref{hyp:inverse-square-equiv} and \eqref{hyp:inverse-square-BV}. Suppose
\begin{itemize}  \item[(i)] The delay satisfies
\begin{equation}\label{eq:delayinverse}
|\dot{h}(t)|\lesssim\frac{1}{1+t},\qquad
|\ddot{h}(t)|\lesssim\frac{1}{(1+t)^2}
\quad(t\text{ large}).
\end{equation} 
\item[(ii)] The function $t \mapsto \frac{e^{h(t)}}{\r(t)\m(\r(t))^2}$ is comparable to a monotone positive function when $t$ is large.
\end{itemize}
Then
\begin{equation}\label{eq:globalmsharp}
\begin{aligned}
u(t,s(t)+1) \asymp \min\!\left\{1,\frac{e^{h(t)}}{\r(t)\m(\r(t))^2}\right\}.
\end{aligned}
\end{equation}
\end{proposition}

Next, we prove (G2) implies (G1) (the proof of (G2') $\Rightarrow$ (G1') is similar). 
Indeed, finite variation gives the limit of $\g_0$, and the weighted integrability gives
\begin{equation}
\int_y^{cy} z^2(1-\g(z))\frac{\dd z}{z} \longrightarrow \a\ln c\qquad(c>1).
\end{equation}
Applying monotonicity on $[y,cy]$ and $[\frac{y}{c},y]$ gives
\begin{align}
\frac{2\a\ln c}{c^2-1}&\le\liminf_{y\to\infty}y^2(1-\g(y))\le\limsup_{y\to\infty}y^2(1-\g(y))\le\frac{2\a\ln c}{1-c^{-2}}.
\end{align}
Letting $c\downarrow1$ proves the claim.

A sufficient condition for \eqref{hyp:inverse-square-BV} to hold is finite variation of $y \mapsto y^2(1-\g)(y)$ itself. \Cref{sec:m} proves that \eqref{hyp:inverse-square-BV} is \emph{equivalent} to finite variation of $y \mapsto \frac{y\m'}{\m}(y)$. Note that $(ii)$ holds trivially for the critical delay $h\in \mathsf{W}^{2,\infty}_{\mathrm{loc}}$ given by
\begin{equation}
h_{\mathrm{crit}}(t)=\frac12\ln(1+t)+2\ln\m(\sqrt{1+t}),
\end{equation}
for all sufficiently large $t$ since the quotient tends to a positive constant. Note that second derivatives and differential inequalities are understood almost everywhere.

When $\a=0$, we have $p=1$ and $\rho=\frac{3}{2}$, but $\m(y)$ need not
be asymptotically linear. For example, if
$1-\g(y)=\frac{1}{y^2\ln y}$ for large $y$, then \eqref{hyp:inverse-square-BV} holds and
$\m(y)\sim Cy\ln y$ for some $C>0$. Consequently,
\begin{equation}
\frac{1}{2}\ln(1+t)+2\ln\m(\sqrt{1+t})
=\frac{3}{2}\ln(1+t)+2\ln\ln(1+t)+O(1).
\end{equation}

\begin{table}
\begin{center}\small
\renewcommand{\arraystretch}{1.55}
\begin{tabular}{
@{}|>{\centering\arraybackslash}m{.30\textwidth}
|>{\centering\arraybackslash}m{.65\textwidth}@{}|}
\toprule
Tail of $1-\g$
&
Expansion of $\ln\!\left(\r(t)\m(\r(t))^2\right)$
\\
\midrule

$\displaystyle \frac{\a}{y^2}$
&
$\displaystyle
\left(p+\frac12\right)\ln(1+t)$
\\[8pt]
$\displaystyle
\frac1{y^2}\left(\a+\frac{\b}{\ln y}\right)$
&
$\begin{aligned}
&\left(p+\frac12\right)\ln(1+t)+\frac{2\b}{2p-1}\ln\ln(1+t)
\end{aligned}$
\\[8pt]

$\begin{gathered}
\displaystyle
\frac1{y^2}\left(\a+\frac{\b}{(\ln y)^\nu}\right), \frac12<\nu<1
\end{gathered}$
&
$\begin{aligned}
&\left(p+\frac12\right)\ln(1+t) +
\frac{2^\nu \b}{(1-\nu)(2p-1)}
\left(\ln(1+t)\right)^{1-\nu}
\end{aligned}$
\\[8pt]
$\displaystyle
\frac1{y^2}\left(\a+\frac{\b}{\sqrt{\ln y}}\right)$
&
$\begin{aligned}
&\left(p+\frac12\right)\ln(1+t) +\frac{2^{\frac32}\b}{2p-1}\sqrt{\ln(1+t)} -\frac{2\b^2}{(2p-1)^3}\ln\ln(1+t)
\end{aligned}$
\\
\bottomrule

\end{tabular}
\end{center}
\vspace{12pt}
\caption{Examples from
\Cref{thm:main-inverse}. All expansions in the right column are up to an $O(1)$ term. Here, $p=\frac{1+\sqrt{1+4\a}}2, \a \geq 0, \b\in\mathbb R$ with $\b \geq 0$ if $\a = 0$. Note that each expression in the first column describes the tail for sufficiently
large $y$, \textit{up to an additive remainder integrable with respect to
$y\dd y$}.}
\label{tab:inverse-square}
\end{table}

We also get estimates when  $\s>2$.

\begin{proposition}\label{thm:main-super}
Assume $\s>2$.

\begin{itemize}
    \item[(i)] Assume $1-\g\in\mathsf{RV}_{-\alpha}$ for some $0\leq\alpha<2$, and impose the assumptions on $h$ stated in \Cref{thm:main-slow}. Then, for every $\eps>0$ and all sufficiently large times,
\begin{equation}\label{eq:globalsuperstretch}
\begin{aligned}
e^{-\left[\frac{\s^2}{4} -1\right]t +
 \left(\frac{\s A}{2}-\Theta_\alpha-\eps\right)\frac{\r(t)^2}{1+t}}
\le u(t,s(t)+1)\le e^{-\left[\frac{\s^2}{4} -1\right]t +
 \left(\frac{\s A}{2}-\Theta_\alpha+\eps\right)\frac{\r(t)^2}{1+t}}.
\end{aligned}
\end{equation}
 \item[(ii)] Under \eqref{hyp:inverse-square-equiv}, \eqref{hyp:inverse-square-BV}, and \eqref{eq:delayinverse},
\begin{equation}\label{eq:globalsuperinverse}
\begin{aligned}
u(t,s(t)+1) \asymp  \frac{\exp\left[-\left[\frac{\s^2}{4} -1\right]t+ \frac{\s}{2}h(t)\right]}{\r(t)\m(\r(t))^2}.
\end{aligned}
\end{equation}
\end{itemize}
 
\end{proposition}

We finally record the properties of the scale $\r$ that are used throughout the paper.

\begin{proposition}\label{lem:scale}
For each $\alpha \geq 0$, the relation \eqref{eq:Rmain} defines a unique increasing and strictly concave function $\r \in \mathscr{C}^{1,1}_{{\rm loc}}([0,\infty))$. 
\begin{itemize}
\item[{\rm(a)}] Let $\alpha \in [0,2)$. 
If $1-\g$ is of regular variation of index $-\alpha$, then $\r$ is of regular variation of index $\frac{2}{2+\alpha}$ and
\begin{equation}\label{eq:RD}
\frac{\r(t)\m(\r(t))}{\m'(\r(t))}\sim1+t,\qquad
\frac{(1+t)\r'(t)}{\r(t)}\longrightarrow\frac{2}{2+\alpha},
\end{equation}
\begin{equation}\label{eq:Rasym}
\begin{gathered}
\frac{\r(t)^2}{(1+t)^2}\sim (1-\g)(\r(t)), \quad
\frac{\r(t)^2}{1+t}\longrightarrow\infty,\quad
\frac{\r(t)^2}{1+t}=o(t),\quad
\ln\frac{\m(\r(t))}{\m(1)}
\sim\frac{2 \r(t)^2}{(2-\alpha)(1+t)}.
\end{gathered}
\end{equation}

\item[{\rm(b)}] Let $\alpha = 2$, and assume that there exists a constant $\a \geq 0$ such that
\begin{equation}
y^2(1-\g(y))\longrightarrow \a.
\end{equation}
Then 
\begin{itemize}
    \item[\rm(i)] If $\a >0$, the function $Q=1-\g$ is of regular variation of index $-\alpha=-2$;
    \item[\rm(ii)] the function $\r$ is of regular variation of index $\frac12 $ and
\begin{equation}\label{eq:RD2}
\frac{\r(t)\m(\r(t))}{\m'(\r(t))}\sim1+t,\qquad
\frac{(1+t)\r'(t)}{\r(t)}\longrightarrow\frac{1}{2};
\end{equation}
    \item[\rm(iii)] the function 
    $\m$ is of regular variation of index $p:=\frac12(1+\sqrt{1+4\a})$, and
\begin{equation}\label{eq:Rinverse}
\begin{gathered}
\frac{y\, \m' (y)}{\m(y)}\longrightarrow p,\qquad 
\qquad \r(t)\sim\sqrt{p(1+t)}, \qquad
\frac{\r(t)\m(\r(t))^2}{\sqrt{1+t}\,\m(\sqrt{1+t})^2}
\longrightarrow p^{p+\frac{1}{2}}.
\end{gathered}
\end{equation}
\end{itemize}
\end{itemize}

\end{proposition}

\section{The stationary corrector}\label{sec:m}
\addtocontents{toc}{\protect\setcounter{tocdepth}{2}}

\begin{proof}[{\bf Proof of \Cref{lem:riccati}}]
Since $Q$ is nonincreasing, integration gives 
\begin{align}
0&=\m_{\mathrm{Q}}(y)^2 Q(y)- Q(y)\int_0^y 2  \m_Q(z)\m_Q'(z)  \dd z \\
&\geq 
\m_{\mathrm{Q}}(y)^2 Q(y)- \int_0^y 2  Q(z) \m_Q(z)\m_Q'(z)  \dd z =  \m_{\mathrm{Q}}(y)^2 Q(y) + 1 -
\m _{\mathrm{Q}}'(y)^2.
\end{align}
Thus 
\begin{equation}\label{e.1025.0}\left(\frac{\m _{\mathrm{Q}}'}{\m _{\mathrm{Q}}}\right)'=Q-\left(\frac{\m _{\mathrm{Q}}'}{\m _{\mathrm{Q}}}\right)^2<0,\qquad \frac{\m _{\mathrm{Q}}'}{\m _{\mathrm{Q}}}\ge Q^{\frac12} \qquad \text{ for almost every }y >0.\end{equation} 
This implies that the limit $ \lim_{y \to +\infty} \frac{\m _{\mathrm{Q}}'}{\m _{\mathrm{Q}}}$ exists and is nonnegative. Moreover, integrating the first part of \eqref{e.1025.0} from $1$ to $\infty$, we see that 
\begin{equation}
Q-\left(\frac{\m _{\mathrm{Q}}'}{\m _{\mathrm{Q}}}\right)^2 \in \mathsf{L}^1((1,\infty)).    
\end{equation}
Hence,
\begin{equation}\label{e.1025.1}
    \lim_{y \to +\infty} \left(\frac{\m _{\mathrm{Q}}'}{\m _{\mathrm{Q}}}\right)^2 = \lim_{y \to +\infty} Q =0.
\end{equation}
Next, we claim
\begin{equation}\label{e.1025.2}
    \frac{\m _{\mathrm{Q}}'(y)}{\m _{\mathrm{Q}}(y)} \leq \sqrt{Q((1-\eps)y)} + \frac{1}{\eps y} \qquad \text{ for }\eps \in (0,1),~ y >0.
\end{equation}
Denote $\widetilde{m}(y) =  \frac{\m _{\mathrm{Q}}'(y)}{\m _{\mathrm{Q}}(y)}$ and $Q_0 = Q((1-\eps)y)$. Then for fixed $\eps,y$, using the fact that $Q$ is nonincreasing, we have 
\begin{equation}
    \widetilde{m}'(t) \leq Q_0 - \widetilde{m}(t)^2 \qquad \text{ for }t \in [(1-\eps) y,y].
\end{equation}
If $\widetilde{m}(y) \leq \sqrt{Q_0}$, then we are done. Otherwise, we must have $\widetilde{m}(t) > \sqrt{Q_0}$ for all $t \in [(1-\eps) y,y]$, and almost everywhere, 
\begin{equation}
\left(\frac{1}{\widetilde{m}(t)-\sqrt{Q_0}} \right)' \geq -\frac{Q_0 - \widetilde{m}(t)^2}{(\widetilde{m}(t) -\sqrt{Q_0})^2} \geq \frac{\sqrt{Q_0} + \widetilde{m}(t)}{\widetilde{m}(t) - \sqrt{Q_0}}\geq 1 \qquad \text{ in }[(1-\eps) y,y].
\end{equation}
Integrating from $t=(1-\eps )y$ to $t=y$, we have
\begin{equation}
\frac{1}{\widetilde{m}(y)-\sqrt{Q_0}} \geq \frac{1}{\widetilde{m}((1-\eps)y)-\sqrt{Q_0}} + \eps y \ge \eps y.
\end{equation}
This proves \eqref{e.1025.2}. 

Dividing \eqref{e.1025.2} by $\sqrt{Q(y)}$ and letting $y \to \infty$, we obtain
\begin{equation}\label{e.1025.4a}
\limsup_{y\to \infty} \, \frac{\m _{\mathrm{Q}}'(y)}{\m _{\mathrm{Q}}(y)} Q(y)^{-\frac12} \leq \limsup_{y \to \infty} \left(\sqrt{\frac{Q((1-\eps)y)}{Q(y)}} + \frac1{\eps y \sqrt{Q(y)}}\right) \leq (1-\eps)^{-\frac{\alpha}2},
\end{equation}
where we used $y\sqrt{Q(y)} \to \infty$ for $\alpha <2$ and the regular variation of $Q$. The lower bound comes from \eqref{e.1025.0}. Letting $\varepsilon\downarrow0$ completes the proof.

\end{proof}

\begin{proof}[{\bf Proof of \Cref{lem:scale}}]

\noindent \# Since $\m\in \mathsf{W}_{\rm loc}^{2,\infty}(\R^+)\cap \mathscr{C}^{1,1}_{\rm loc}(\R^+)$, the quotient $\frac{\m}{\m'}$ is locally Lipschitz and behaves like $y$ at zero.
In addition, by \Cref{lem:riccati}, we have $\frac{\m}{\m'}\to\infty$
as $y\to\infty$. Moreover,
\begin{equation}
\left(\frac{\m}{\m'}\right)'
=1-(1-\g)\left(\frac{\m}{\m'}\right)^2
\ge\frac1{(\m')^2}>0
\quad\text{a.e.}
\end{equation}
The primitive $\int_0^x \frac{\m(y)}{\m '(y)}\dd y$ is therefore of class $\mathscr{C}^{1,1}(\R^+)$, strictly increasing and strictly convex. Inverting at values $1+t\ge1$ gives $\r\in \mathscr{C}^{1,1}_{\rm loc}(\R^+)$, increasing and strictly concave.

\medskip
\noindent \# Next, we prove (a). 
Suppose $1-\g \in \mathsf{RV}_{-\alpha}$ for some $\alpha \in [0,2)$. Then  $\frac{\m'}{\m}\sim\sqrt{1-\g}$ by
\Cref{lem:riccati}, so $\frac{\m}{\m'}$ is of regular variation of index
$\frac{\alpha}{2}$. Karamata's integration theorem
\cite[Theorem~1.5.11]{BinghamGoldieTeugels1989} (see also \Cref{thm:app-karamata} in \Cref{app:regular-variation}) gives
\begin{equation}\label{eq:Rprimitive}
\left(1+\frac{\alpha}{2}\right)\int_0^x\frac{\m(y)}{\m'(y)}\dd y
\sim x\frac{\m(x)}{\m'(x)} \qquad \text{ as }x \to +\infty.
\end{equation}

Since $1+\frac{\alpha}2>0$, the function
$G : x \mapsto \left(1+\frac{\alpha}{2}\right)\int_0^x \frac{\m(y)}{\m'(y)}\dd y$
is therefore continuous, strictly increasing, and of regular variation of index
$1+\frac{\alpha}{2}$, and $G(\r(t))=1+t$ by \eqref{eq:Rmain}. Hence
$\r\in\mathsf{RV}_{\frac{2}{2+\alpha}}$: given $\lambda'>\lambda>0$ and $c>0$ with
$c^{1+\frac{\alpha}{2}}>\lambda'>\lambda$, we have
$\frac{G(c\,\r(t))}{G(\r(t))}\to c^{1+\frac{\alpha}{2}}$, so for $t\gg 1$, 
\begin{equation}
\frac{G(c\,\r(t))}{ G(\r( t))}> \frac{1+\lambda t}{1+t} = \frac{G (\r(\lambda t))}{G(\r(t))} \quad \Longrightarrow \quad G(c\,\r(t)) > G (\r(\lambda t)),
\end{equation}
which implies $\r(\lambda t)<c\,\r(t)$. The same argument with
$c^{1+\frac{\alpha}{2}}<\lambda$ gives $\r(\lambda t)>c\,\r(t)$ for large $t$, and letting
$c\to\lambda^{\frac{2}{2+\alpha}}$ proves $\frac{\r(\lambda t)}{\r(t)}\to\lambda^{\frac{2}{2+\alpha}}$. Combining \eqref{eq:Rprimitive} with \eqref{eq:Rmain} proves the first
relation in \eqref{eq:RD}. 

The second relation in \eqref{eq:RD} follows from 
\begin{equation}\label{eq:Rlogderivative}
\frac{(1+t)\r'(t)}{\r(t)}
=\frac{\displaystyle\int_0^{\r(t)}\frac{\m(y)}{\m'(y)} \dd y}
{\displaystyle \frac{\r(t)\m(\r(t))}{\m'(\r(t))}}
\longrightarrow\frac{1}{1+\frac{\alpha}{2}},
\end{equation}
where the equality is a consequence of \eqref{eq:Rmain} and its derivative.

The first and third relations in \eqref{eq:Rasym} come from
\begin{equation}\label{e.1025.5}
\frac{\r(t)}{1+t}\sim \frac{\m'(\r(t))}{\m(\r(t))}\sim\sqrt{1-\g(\r(t))} = o(1), 
\end{equation}
where we used \eqref{eq:RD} and \Cref{lem:riccati}. 
The second relation in \eqref{eq:Rasym} is deduced from the fact that the function $\frac{\r(t)^2}{1+t}$ has positive index
$\frac{2-\alpha}{2+\alpha}$. 
  
A second application of Karamata's integration theorem, now to $\frac{\m'}{\m}$ of index
$-\frac{\alpha}{2}>-1$, yields
\begin{equation}
\ln\frac{\m(y)}{\m(1)}=\int_1^y \frac{\m'(z)}{\m(z)} \dd z
\sim\frac{y}{1-\frac{\alpha}{2}}\frac{\m'(y)}{\m(y)}.
\end{equation}
Setting $y = \r(t)$ and combining with \eqref{e.1025.5} gives the last relation in \eqref{eq:Rasym}. This proves (a).

\medskip
\noindent \# Proof of (b). By a straightforward computation, 
\begin{equation}\label{eq:dRiccati}
y \frac{\dd}{\dd y} \left(y\frac{\m'(y)}{\m(y)} \right) =y^2(1-\g(y))+y\frac{\m'(y)}{\m(y)} -\left(y\frac{\m'(y)}{\m(y)} \right)^2.
\end{equation}
Set $\widehat{m}(y):= y \frac{\m'(y)}{\m(y)}$. Then 
\begin{equation}
y\widehat{m}'(y) = \a +o(1) + \widehat{m}(1-\widehat{m}), \qquad \widehat{m}(y) \geq 1,
\end{equation}
where we used $y^2(1-\g(y)) \to \a$ and that $\widehat{m}(y) \ge1$ by the convexity of $\m$. 

Assume $\a >0$ and set $\widehat{M}(\tau)=\widehat m(e^\tau)$. Then
\begin{equation}
\widehat{M}'=\a+o(1)+\widehat{M}-\widehat{M}^2,\qquad \widehat{M}\ge1.
\end{equation}
The negative quadratic term bounds $\widehat{M}$ from above. For each sufficiently
small $\delta>0$, the vector field points towards the interval between the
positive roots of $x^2-x-(\a-\delta)$ and
$x^2-x-(\a+\delta)$, for all sufficiently large $\tau$.
Comparison, followed by $\delta\downarrow0$, yields $\widehat{M}\to p$. Hence, $\widehat{m}(y)=y\frac{\m'(y)}{\m(y)}$ converges to $p$, which is the unique positive root of the polynomial $x\mapsto x^2 -x - \a$.  

If $\a=0$, the bound $\frac{y\m'(y)}{\m(y)}\ge1$ and comparison
in \eqref{eq:dRiccati} give, for every $\delta>0$,
\begin{equation}
1\le\liminf_{y\to\infty}\frac{y\m'(y)}{\m(y)}
\le\limsup_{y\to\infty}\frac{y\m'(y)}{\m(y)}
\le\frac{1+\sqrt{1+4\delta}}{2}.
\end{equation}
Letting $\delta\downarrow0$ gives $p=1$.

Integrating $\frac{\m'}{\m}= \frac{1}{y} \cdot y\frac{\m'(y)}{\m(y)} \sim \frac{p}{y}$ on $[t,tx]$ (for $t>1$ and $x>0$) gives $\frac{\m(tx)}{\m(t)}\to x^p$ as $t \to \infty$, which means that $\m$ is of regular variation of index $p$.
Next, $\frac{\m(y)}{\m'(y)}\sim \frac{y}{p}$, so \eqref{eq:Rmain} with $\alpha=2$
gives
\begin{equation}\label{e.1025.6}
1+t=2\int_0^{\r(t)}\frac{\m(y)}{\m'(y)}\dd y
\sim\frac{\r(t)^2}{p} \sim \frac{\r(t) \m(\r(t))}{\m'(\r(t))}.
\end{equation}
It follows that $\r(t)\sim\sqrt{p(1+t)}$. Combining \eqref{e.1025.6} and the derivative of \eqref{eq:Rmain} gives \eqref{eq:RD2}.

The last limit in \eqref{eq:Rinverse} follows from $\frac{\r(t)}{\sqrt{1+t}} \to p^{\frac12}$ and the regular variation of $y \mapsto y\m(y)^2$ of index $1+2p$.
\end{proof}

\begin{proposition}\label{prop:gvariation}

Under \eqref{hyp:inverse-square-equiv}, condition \eqref{hyp:inverse-square-BV} is equivalent to
\begin{equation}\label{eq:mvariation}
\int_1^\infty\left|\frac{\dd}{\dd y}
\left(\frac{y\m' (y)}{\m(y)}\right)\right|\dd y<\infty.
\end{equation}
In particular, a sufficient condition for \eqref{eq:mvariation} is
\begin{equation}\label{eq:gvariation-simple}
\operatorname{Var}_{[1,\infty)}\left(y^2(1-\g(y))\right)<\infty.
\end{equation}
\end{proposition}
\begin{proof}[{\bf Proof of \Cref{prop:gvariation}}] 

Since $1-\g\ge0$, replacing $\g_0$ by its positive part if
necessary preserves the assumptions. We may therefore assume
$\g_0\ge0$ and set
\begin{equation}
p_0(y):=\frac{1+\sqrt{1+4\g_0(y)}}2,
\qquad
e_0(y):=\frac{y\m'(y)}{\m(y)}-p_0(y).
\end{equation}
Then $p_0\ge1$ and
\begin{equation}
\operatorname{Var}_{[Y,\infty)}p_0
\le \operatorname{Var}_{[Y,\infty)}\g_0<\infty.
\end{equation}
Since $\frac{y\m'}{\m}$ is locally Lipschitz on $(0,\infty)$,
$e_0$ is locally of bounded variation. Equation
\eqref{eq:dRiccati} gives, as Radon measures on $(Y,\infty)$,
\begin{equation}
\dd e_0
+\frac{\frac{y\m'}{\m}+p_0-1}{y}\,e_0\dd y
=
\frac{y^2(1-\g)-\g_0}{y}\dd y-\dd p_0.
\end{equation}
Here $\dd e_0$ and $\dd p_0$ denote distributional derivatives.
Since $\m\le y\m'$ and $p_0\ge1$, the coefficient of $e_0$
is positive. The chain rule therefore yields
\begin{equation}
\dd|e_0|
+\frac{\frac{y\m'}{\m}+p_0-1}{y}\,|e_0|\dd y
\le
\frac{|y^2(1-\g)-\g_0|}{y}\dd y+|\dd p_0|,
\end{equation}
where $|\dd p_0|$ is the total variation measure of $\dd p_0$.
Integrating this inequality and using \eqref{eq:dRiccati}, we obtain
\begin{align}
\int_Y^\infty
\left|\frac{\dd}{\dd y}
\left(\frac{y\m'(y)}{\m(y)}\right)\right|\dd y
&\le
\int_Y^\infty |y^2(1-\g)-\g_0|\frac{\dd y}{y}
+
\int_Y^\infty
\frac{\frac{y\m'}{\m}+p_0-1}{y}|e_0|\dd y\\
&\le
|e_0(Y^+)|
+2\int_Y^\infty |y^2(1-\g)-\g_0|\frac{\dd y}{y}
+\operatorname{Var}_{[Y,\infty)}p_0
<\infty,
\end{align}
where $e_0(Y^+)$ denotes the right trace.
Local Lipschitz continuity of $\frac{y\m'}{\m}$ then gives
\eqref{eq:mvariation}.

Conversely, assume \eqref{eq:mvariation} holds. Then $\frac{y\m'}{\m}$ is bounded, greater than or equal to $1$, and of bounded variation on $[1,\infty)$. Therefore, the function $\g_0=(\frac{y\m'}{\m})^2-\frac{y\m'}{\m}$ is nonnegative and of bounded variation, and \eqref{eq:dRiccati} gives
\begin{equation}
\int_Y^\infty|y^2(1-\g)-\g_0|\frac{\dd y}{y}
=\int_Y^\infty \left|\frac{\dd}{\dd y}
\left(\frac{y\m' (y)}{\m(y)}\right)\right| \dd y<\infty.
\end{equation}
Thus \eqref{hyp:inverse-square-BV} holds. 

Finally, if \eqref{eq:gvariation-simple} holds, then \eqref{hyp:inverse-square-BV} holds with  $\g_0:=y^2(1-\g)$. This proves the sufficient condition.
\end{proof}

\section{Proof of \texorpdfstring{\Cref{thm:main-slow}}{thm:slow} in the case \texorpdfstring{$0<\alpha<2$}{0 < alpha < 2}}\label{sec:power}

Fix $0<\alpha<2$ and set
\begin{equation}
\gamma=\frac{2}{2+\alpha},
\qquad
\beta=\frac{2-\alpha}{2+\alpha}=2\gamma-1.
\end{equation}

\subsection{The phase from \texorpdfstring{\cite{BouinHenderson2021}}{BouinHenderson2021}}

We will make use of the phase constructed in
\cite[Proposition~4.1, Remark~4.2, and Proposition~4.3]{BouinHenderson2021},
with $r=1+\alpha$ and $A=1$ in their notation.
This function
$\Phi\in \mathscr{C}([0,\infty)) \cap \mathscr{C}^1\left((0,\infty) \right)\cap W^{2,\infty}_{\rm loc}\left((0,\infty) \right)$ is positive, convex, and 
satisfies
\begin{equation}\label{eq:HJ}
-\beta\Phi(z)+\gamma z\Phi'(z)-\Phi'(z)^2+z^{-\alpha}=0,
\qquad z>0.
\end{equation}
Set $\Theta_\alpha=\Phi(0)>0$.
The relevant solution is selected by switching between the two
quadratic branches at
\begin{equation}\label{eq:contact}
z_\star=(2+\alpha)^\gamma.
\end{equation}
Namely,
\begin{equation}\label{eq:phase-branches}
\Phi'(z)=\frac{\gamma}{2} z
+
\begin{cases}
-\sqrt{\dfrac{\gamma^2z^2}{4}+z^{-\alpha}-\beta\Phi(z)},
&0<z<z_\star,\\[10pt]
\sqrt{\dfrac{\gamma^2z^2}{4}+z^{-\alpha}-\beta\Phi(z)},
&z>z_\star,
\end{cases}
\end{equation}
with
\begin{equation}
\Phi(z_\star)=\frac{1}{\beta} \left( \gamma^2\frac{z_\star^2}{4}+\frac{1}{z_\star^{\alpha}}\right),
\qquad
\Phi'(z_\star)=\frac{\gamma}{2} z_\star.
\end{equation}
Thus the two branches meet with the same first derivative.
In particular, \eqref{eq:HJ} alone is not used as a uniqueness
condition: the branch selection above is part of the definition.

The estimates from \cite[Propositions~4.1 and~4.3]{BouinHenderson2021} yield
\begin{equation}\label{eq:phibounds}
\begin{gathered}
\Phi(z)\gtrsim 1,
\qquad
|\Phi'(z)|\lesssim z+z^{-\frac{\alpha}{2}},
\qquad z>0,\\
0\le\Phi''(z)\lesssim 1+z^{-1-\frac{\alpha}{2}} 
\qquad\text{for almost every }z>0,\\
0\le\Phi(z) - \frac{z^2}{4}\lesssim 1,
\qquad z\ge z_\star.
\end{gathered}
\end{equation}
The first derivative is singular at the origin:
\begin{equation}
\Phi'(z)\sim-z^{-\frac{\alpha}{2}},
\qquad
\Theta_\alpha-\Phi(z)
\sim\frac{z^{1-\frac{\alpha}{2}}}{1-\frac{\alpha}{2}}
\qquad(z\downarrow0).
\end{equation}
At infinity, \eqref{eq:phase-branches} and
\eqref{eq:phibounds} also imply
\begin{equation}
\Phi'(z)=\frac z2+O(z^{-1}).
\end{equation}

For later use in the construction of sub- and supersolutions, we remove the leading spatial
singularity by defining
\begin{equation}\label{eq:Psi}
\Psi(z)=\Phi(z)-\Theta_\alpha
+\frac{z^{1-\frac{\alpha}{2}}}{1-\frac{\alpha}{2}},
\qquad z\ge0.
\end{equation}
The following properties are consequences of the preceding
construction and estimates. We have
\begin{equation}
\Psi\in \mathscr{C}^1([0,\infty)),
\qquad
\Psi(0)=\Psi'(0)=0,
\qquad
\Psi'(z)>0\qquad\text{ for }~z>0,
\end{equation}
and substitution into \eqref{eq:HJ} gives
\begin{equation}\label{e.1025.psi}
-\beta(\Theta_\alpha+\Psi)
+\gamma z\Psi'
-(\Psi')^2
+2z^{-\frac{\alpha}{2}}\Psi'=0 \qquad\text{ for }~z>0.
\end{equation}
More precisely,
\begin{equation}\label{eq:psizero}
\begin{gathered}
\Psi'(z)\sim
\frac{\beta\Theta_\alpha}{2}z^{\frac{\alpha}{2}}, \qquad \Psi(z)\sim
\frac{\beta\Theta_\alpha}{2+\alpha}z^{1+\frac{\alpha}{2}}
\qquad(z\downarrow0).
\end{gathered}
\end{equation}
The first equivalent follows from \eqref{eq:phase-branches}, and the second is obtained by integration from zero. Similarly,
\begin{equation}
\Psi(z)\sim\frac{z^2}{4},
\qquad
\Psi'(z)\sim\frac z2
\qquad(z\to\infty).
\end{equation}
Consequently,
\begin{equation}\label{eq:psibounds}
\begin{gathered}
\Psi'(z)
\asymp z^{\frac{\alpha}{2}}+z ,
\qquad \text{ uniformly for }z>0,\\
|\Psi''(z)|
\lesssim 1+z^{\frac{\alpha}{2}-1} 
\qquad\text{for almost every }z>0.
\end{gathered}
\end{equation}
In particular, $\Psi\ge0$, and
$|\Psi''(z)|\lesssim \frac{\Psi'(z)}{z}$.

For completeness, these renormalised estimates can be checked
directly without differentiating an asymptotic equivalent.
If $\Phi'(z)\le0$, positivity of $\Phi$ and \eqref{eq:HJ}
give $\Phi'(z)^2<z^{-\alpha}$; hence
$\Phi'(z)>-z^{-\frac{\alpha}{2}}$ in all cases, proving $\Psi'>0$.
On the negative branch, rationalisation gives the exact identity
\begin{equation}
\Psi'(z)
=
\frac{\gamma z}{2}
+
\frac{\beta\Phi(z)-\gamma^2\frac{z^2}{4}}
{z^{-\frac{\alpha}{2}}
+\sqrt{z^{-\alpha}-\beta\Phi(z)+\gamma^2\frac{z^2}{4}}}.
\end{equation}
Since $\Phi(z)\to\Theta_\alpha$, this proves
\eqref{eq:psizero}. Differentiating the same identity for
$0<z<z_\star$ gives
\begin{equation}
\Psi''(z)\sim
\frac{\alpha\beta\Theta_\alpha}{4}z^{\frac{\alpha}{2}-1}
\qquad(z\downarrow0).
\end{equation}
Together with the local $W^{2,\infty}$ regularity and the
bounds at infinity, this yields \eqref{eq:psibounds}.
These estimates provide both the cancellation near the boundary
and the Gaussian behaviour at infinity required in the barrier
construction.

\subsection{Explicit computation of the constant \texorpdfstring{$\Theta_\alpha$}{Thetaalpha} from \texorpdfstring{\cite{BouinHenderson2021}}{BouinHenderson2021}}\label{sec:phase}
In this section, we compute $\Phi(0)$, which was left undetermined in \cite{BouinHenderson2021}.

\begin{proposition}\label{prop:theta}
We have
\begin{equation}\label{eq:Theta}
\Theta_\alpha =\frac{2+\alpha}{2-\alpha}\,
 \left(\sqrt\pi\,\frac{\Gamma(\frac{1}{\alpha}+\frac{1}{2})}{\Gamma(\frac{1}{\alpha})}\right)^{\frac{2\alpha}{2+\alpha}}.
\end{equation}
The constant is also the value of the variational problem
\begin{equation}
\Theta_\alpha=\min_{\substack{\xi\in \mathsf{H}_0^1(0,1)\\\xi>0 \, \mathrm{on} \, (0,1)}}
\int_0^1\left(\frac{\xi'^2}{4}+\frac{1}{\xi^{\alpha}}\right)\dd s.
\end{equation}
\end{proposition}

\begin{proof}[{\bf Proof of \Cref{prop:theta}}]
The integrand is strictly convex on $\xi>0$. Since $s \mapsto \left[s(1-s)\right]^\gamma$ has finite action, a direct argument (weak compactness in $\mathsf H^1_0(0,1)$, uniform convergence along a subsequence and Fatou's lemma) shows that a minimiser $\xi_\star$ exists and is unique, symmetric with respect to $s=\frac{1}{2}$. For each nonnegative test function $\varphi$, the potential term can only decrease along $\xi_\star+\eps\varphi$. Minimality therefore gives $\int_0^1\xi_\star'\varphi'\dd s\ge0$. Thus $\xi_\star$ is concave and positive in $(0,1)$. Interior variations now give
\begin{equation}\label{eq:EL}
\xi_\star''=-2\alpha \xi_\star^{-\alpha-1}.
\end{equation}
The first integral of \eqref{eq:EL} gives
\begin{equation}\label{eq:energytheta}
\frac{\xi_\star'^2}{4}=\xi_\star^{-\alpha}-{\xi_\star(\tfrac{1}{2})}^{-\alpha},
\end{equation}
since $\xi_\star'(\frac{1}{2})=0$. Hence
\begin{equation}
\frac12=\frac1{2}\int_0^{\xi_\star(\frac{1}{2})}
\frac{\dd x}{\sqrt{x^{-\alpha}-{\xi_\star(\frac{1}{2})}^{-\alpha}}}
=\frac{{\xi_\star(\frac{1}{2})}^{1+\frac{\alpha}{2}}}{2} \int_0^{1}
\frac{\dd z}{\sqrt{z^{-\alpha}-1}}.
\end{equation}
The latter integral may be computed by using Euler's beta integral after the change of variables $u=z^\alpha$:
\begin{equation}
    \int_0^{1} 
\frac{\dd z}{\sqrt{z^{-\alpha}-1}} = \sqrt\pi\,\frac{\Gamma(\frac{1}{\alpha}+\frac{1}{2})}{\Gamma(\frac{1}{\alpha})},
\end{equation}
which holds for $\alpha >0$, and thus 
\begin{equation}
\sqrt\pi\,\frac{\Gamma(\frac{1}{\alpha}+\frac{1}{2})}{\Gamma(\frac{1}{\alpha})}  {\xi_\star(\tfrac{1}{2})}^{1+\frac{\alpha}{2}}  = 1.
\end{equation}
Observe that the variation $\ell \mapsto\ell\xi_\star$ gives
\begin{equation}
0=\left.\frac\dd{\dd\ell}\left(\ell^2 \int_0^1 \frac{\xi_\star'(s)^2}{4}  \dd s+\ell^{-\alpha}\int_0^1 \frac{1}{\xi_\star^{\alpha}} \dd s\right)\right|_{\ell=1}
=2 \int_0^1 \frac{\xi_\star'(s)^2}{4}  \dd s-\alpha \int_0^1 \frac{1}{\xi_\star^{\alpha}} \dd s.
\end{equation}
On the other hand, integrating \eqref{eq:energytheta} over $[0,1]$ gives 
\begin{equation}\int_0^1 \frac{\xi_\star'(s)^2}{4}  \dd s-\int_0^1 \frac{1}{\xi_\star^{\alpha}} \dd s=-\xi_\star(\tfrac{1}{2})^{-\alpha}.\end{equation} 
It follows that
\begin{align}\label{eq:KV}
&\int_0^1 \frac{\xi_\star'(s)^2}{4}  \dd s=\frac\alpha{2-\alpha}  \, \xi_\star(\tfrac{1}{2})^{-\alpha},\qquad
\int_0^1 \frac{1}{\xi_\star^{\alpha}} \dd s=\frac2{2-\alpha}  \, \xi_\star(\tfrac{1}{2})^{-\alpha},
\end{align}
and thus
\begin{equation}\int_0^1\left(\frac{\xi_\star'^2}{4}+\frac{1}{\xi_\star^{\alpha}}\right)\dd s=\frac{2+\alpha}{2-\alpha}  \, \xi_\star(\tfrac{1}{2})^{-\alpha}.
\end{equation}

It remains to identify this minimum with $\Phi(0)$. For a terminal point $y\ge0$, let $\mathcal S(t,y)$ be the value of the same action on $[0,t]$, with $\xi(0)=0$ and $\xi(t)=y$:
\begin{equation}
\mathcal S(t,y) = \min_{\substack{\xi\in \mathsf{H}^1(0,t)\\\xi>0 \, \mathrm{on} \, (0,t)\\\xi(0)=0 \, \mathrm{and} \, \xi(t)=y}}
\int_0^t\left(\frac{\xi'^2}{4}+\frac{1}{\xi^{\alpha}}\right)\dd s.
\end{equation}
Scaling $s=t\sigma$, $\xi=t^\gamma\zeta$ gives the first identity below, and the dynamic programming principle gives the second.
\begin{equation}
\mathcal S(t,y)=t^\beta \mathcal S_\star\left(\frac{y}{t^\gamma}\right),
\qquad \mathcal S_t+\mathcal S_y^2-\frac{1}{y^{\alpha}}=0.
\end{equation}
Thus $\mathcal S_\star$ satisfies \eqref{eq:HJ} and is convex. For $y=z_\star$, the path $\xi(s)=z_\star s^\gamma$ satisfies \eqref{eq:EL} and minimises the action. We compute
\begin{equation}
\mathcal S_\star(z_\star)=\frac{1}{\beta} \left( \gamma^2\frac{z_\star^2}{4}+\frac{1}{z_\star^{\alpha}}\right),
\qquad \mathcal S_\star'(z_\star)=\frac{\xi'(1)}2=\frac{\gamma z_\star}{2}.
\end{equation}
This gives the same contact and the same convex branch as \eqref{eq:contact}--\eqref{eq:phase-branches}. For $0<z<z_\star$, let $\xi$ minimise the action with $\xi(1)=z$. The function $w(s)=zs^\gamma$ has the same endpoints and satisfies $w''+2\alpha w^{-1-\alpha}>0$. By \eqref{eq:EL}, $\xi-w$ cannot have a negative interior minimum. Thus $\xi\ge w$ and $\xi'(1)\le\gamma z$. Varying the endpoint gives $2\mathcal S_\star'(z)=\xi'(1)$ wherever $\mathcal S_\star$ is differentiable. Hence $\mathcal S_\star$ takes the negative branch in \eqref{eq:phase-branches} on $(0,z_\star)$. Subtracting the two equations \eqref{eq:HJ} gives
\begin{equation}
(\gamma z-\mathcal S_\star'-\Phi')(\mathcal S_\star-\Phi)'=\beta(\mathcal S_\star-\Phi).
\end{equation}
The first factor is nonnegative, so $(\mathcal S_\star-\Phi)^2$ is nondecreasing. It vanishes at $z_\star$ and hence throughout $(0,z_\star)$. At zero, lower semicontinuity and the function $\xi_\star(s)+zs$ give $\mathcal S_\star(z)\to\mathcal S_\star(0)$. Therefore $\mathcal S_\star(0)=\Phi(0)$. 
\end{proof}

\subsection{Construction of sub- and supersolutions}

\begin{proposition}
\label{prop:phase-barriers}
Assume the hypotheses of \Cref{thm:main-slow}, with
$0<\alpha<2$. Define
\begin{equation}\label{eq:bounds-F}
F(t,y)
=
\m(y)\exp\!\left[
-\frac{\r(t)^2}{1+t}
\left\{
\Theta_\alpha+\Psi\!\left(\frac{y}{\r(t)}\right)
\right\}
\right].
\end{equation}
Then 
\begin{equation}
    0 \leq F(t,y) \leq \m(y) \exp\!\left[
-\frac{\r(t)^2}{1+t}
\Theta_\alpha
\right], \qquad \lim_{t \to \infty} \frac{F(t,y)}{{\m(y)}\exp\!\left[
-\frac{\r(t)^2}{1+t}
\Theta_\alpha
\right]} =1 \quad \text{ for each }y>0.
\end{equation}
Moreover, fix
\begin{equation}\label{eq:barp}
0<\overline p<1<\underline p,
\qquad
\vartheta<A,
\qquad
\vartheta\le\underline p\,\Theta_\alpha.
\end{equation}
For $t_0$ and $C$ sufficiently large and
$\eps>0$ sufficiently small, the functions
\begin{align}
&\overline v(t,y)
=
C F(t,y)^{\overline p}
\exp\!\left[
h(t)-y+
\frac{\overline p}{2(1-\overline p)}
\int_{t_0}^t \dot{h}(s)^2\dd s
\right], \\
&\underline v(t,y)
=
\eps F(t,y)^{\underline p}
\exp\!\left[
-\frac{2-\dot{h}(t)}{2}\,y
+\vartheta\frac{\r(t)^2}{1+t}
\right],\label{eq:subpower}
\end{align}
are respectively a supersolution and a subsolution at speed $\s = 2$. 
\end{proposition}

\begin{proof}[{\bf Proof of \Cref{prop:phase-barriers}}]

\qquad

\medskip
\noindent {\bf \# Step 1: estimate on $F$.}
\medskip

The asserted bounds on $F$ follow from $\Psi\ge0$ and
\eqref{eq:psizero}, since, for fixed $y>0$,
\begin{equation}
\frac{\r(t)^2}{1+t}
\Psi\!\left(\frac{y}{\r(t)}\right)
=
O_y\!\left(
\frac{\r(t)^{1-\frac{\alpha}{2}}}{1+t}
\right)
=o(1),
\end{equation}
where we used the fact that $\r$ is of index $\frac{2}{2+\alpha}$.

In this step, write $\r=\r(t)$, $z= \frac{y}{\r}$, and
\begin{equation}
S(t,y)=\frac{\r^2}{1+t}\Psi(z).
\end{equation}

\begin{lemma}\label{lem:phase-error}
  There exists a function $\varepsilon :\R^+ \to \R^+$ vanishing at infinity such that 
\begin{equation}\label{eq:phase-error}
|\mathcal E|
\leq \varepsilon(t) \mathcal D,
\end{equation}
for all sufficiently large $t$ and almost every $y>0$, where
\begin{equation}
\mathcal E:=\frac{F_t - F_{yy} + (1-\g)F}{F}, \qquad 
\mathcal D:= 1-\g +\left(\frac{F_y}{F}\right)^2.
\end{equation}
\end{lemma}
Note that all sub- and supersolution inequalities are considered in the weak sense. 

\begin{proof}[{\bf Proof of \Cref{lem:phase-error}}]

Direct differentiation yields
\begin{align}
S_y&=\frac{\r}{1+t}\Psi',\qquad 
S_{yy}=\frac{\Psi''}{1+t},\\
S_t&= \left(\frac{\r^2}{1+t}\right)' \Psi(z) + \frac{\r^2}{1+t} \frac{\dd}{\dd t}\Psi(z) =
\frac{\r^2}{(1+t)^2}
\left[
\left(
2\frac{(1+t)\r'}{\r}-1
\right)\Psi(z)
-
\frac{(1+t)\r'}{\r}\,z\Psi'(z)
\right].
\end{align}
Using $\m''=(1-\g)\m$ and 
$F=\m e^{-\Theta_\alpha \frac{\r(t)^2}{1+t} -S}$ gives, at $(t,y)$,
\begin{align}\label{eq:Eexact}
&\mathcal{E} =
-\Theta_\alpha
\left(\frac{\r^2}{1+t}\right)'
-S_t-S_y^2 +2\frac{\m'}{\m}S_y+S_{yy},\\
&= -
\left(\frac{\r^2}{1+t}\right)' \left(\Theta_\alpha + \Psi\right)
+
\frac{\r \, \r'}{1+t}\,z\Psi' -\frac{\r^2}{(1+t)^2}\vert\Psi'\vert^2
+2\frac{\m'}{\m}\frac{\r}{1+t}\Psi'+\frac{\Psi''}{1+t}, 
\end{align}
Subtracting the following identity, which follows from \eqref{e.1025.psi}, from \eqref{eq:Eexact},
\begin{equation}
    0 = \frac{\r^2}{(1+t)^2} \left( -\beta(\Theta_\alpha+\Psi)
+\gamma z\Psi'
-\vert\Psi'\vert^2
+2z^{-\frac{\alpha}{2}}\Psi' \right),
\end{equation}
we obtain
\begin{align}
&\mathcal{E}=\left( \beta \frac{\r^2}{(1+t)^2}  -
\left(\frac{\r^2}{1+t}\right)' \right) \left(\Theta_\alpha + \Psi\right) + \left( \frac{\r \, \r'}{1+t} - \gamma \frac{\r^2}{(1+t)^2} \right)\,z\Psi'\\
&\qquad \qquad \qquad \qquad +2 \left[\frac{\m'}{\m}\frac{\r}{1+t} -  \frac{\r^2}{(1+t)^2} z^{-\frac{\alpha}{2}}\right]\Psi'+\frac{\Psi''}{1+t}\\
&=\frac{\r^2}{(1+t)^2} \left\{\left( \beta +1   -
2\frac{(1+t)\r'(t)}{\r(t)} \right) \left(\Theta_\alpha + \Psi\right)
+ \left(\frac{(1+t)\r'}{\r}  - \gamma  \right)\,z\Psi'\right.\\
&\qquad \qquad \qquad \qquad \left.+2 \left[\frac{\m'}{\m} \frac{1+t}{\r} -   z^{-\frac{\alpha}{2}}\right]\Psi' \right\}+\frac{\Psi''}{1+t}, 
\end{align}
where we have used \Cref{lem:scale} to get
\begin{equation}\label{eq:direct-scale}
\left(\frac{\r(t)^2}{1+t}\right)'=\frac{\r(t)^2}{(1+t)^2}
\left(2\frac{(1+t)\r'(t)}{\r(t)}-1
\right)\sim\beta\frac{\r(t)^2}{(1+t)^2}.
\end{equation}
\Cref{lem:scale} also gives
\begin{equation}\label{eq:direct-scale2}
\frac{\r(t)^2}{(1+t)^2}
\sim
\left(
\frac{\m'(\r(t))}{\m(\r(t))}
\right)^2
\sim1-\g(\r(t)), \qquad 
\frac{(1+t)\r'}{\r} \longrightarrow \gamma.
\end{equation}
Moreover, 
\begin{equation}
 \frac{F_y}{F} = \frac{\m'}{\m}   - \frac{\r}{1+t}\Psi'.
\end{equation}

Note that
\begin{equation}
\mathcal E = \frac{\r^2}{(1+t)^2} \left\{\left(\frac{(1+t)\r'}{\r} - \gamma \right)\left( -2(\Theta_\alpha + \Psi) + z \Psi'\right) + 2\left[ \frac{\m'}{\m} \frac{1+t}{\r} - z^{-\alpha/2}\right]\Psi'\right\}+ \frac{\Psi''}{1+t},
\end{equation}
where $\frac{(1+t)\r'}{\r} \to \gamma$. 
We shall split the spatial domain into four regions. 

\medskip
\noindent {\bf \#\# Zone 1: $z < \frac{y_0}{\r}$.}
\medskip

For bounded $y < y_0$, we first prove that $\mathcal D\gtrsim \frac{1}{y^2}$. The estimates in \eqref{eq:psizero} also give
\begin{equation}
\frac{\r}{1+t}\Psi' \lesssim
\frac{\r^{1-\frac{\alpha}{2}}}{1+t}y^{\frac{\alpha}{2}},
\qquad
\frac{\vert \Psi'' \vert}{1+t}\lesssim \frac{y^{\frac{\alpha}{2}-1}}{(1+t)\r^{\frac{\alpha}{2}-1}},
\qquad
\frac{\m'}{\m}\lesssim\frac1y 
\end{equation}
Since $\frac{\r(t)^{1-\frac{\alpha}{2}}}{1+t}\to0$ and
$\frac{\r(t)^2}{(1+t)^2}\to0$, we have
\begin{equation}
|\mathcal E| \lesssim \frac{\r}{1+t} y^{-2} +\frac{\r^{1-\frac{\alpha}{2}}}{(1+t)}y^{\frac{\alpha}{2}-1}.
\end{equation}
Using $\frac{\m'}{\m} \geq \frac{1}{y}$ and the uniform smallness of $\frac{\r}{1+t} \Psi'\left(z\right)$ compared to $\frac{1}{y}$ for bounded $y$, we obtain $\mathcal D \gtrsim y^{-2}$ and the conclusion follows. 

\medskip

\noindent {\bf \#\# Zone 2: $\frac{y_0}{\r}<z<z_1$.}
\medskip

Choose $y_0$ sufficiently large that \Cref{lem:riccati} gives
\begin{equation}
\left(\frac{\m'}{\m}\right)^2\asymp 1-\g(y),
\qquad
y\frac{\m'}{\m}\gtrsim1,
\qquad y\ge y_0.
\end{equation}
Fix $0<\sigma<\alpha$. Potter bounds
\cite[Theorem~1.5.6]{BinghamGoldieTeugels1989}
and \Cref{thm:app-potter} in
\Cref{app:regular-variation}, together with
\eqref{eq:direct-scale2} and \eqref{eq:psizero}, imply
\begin{equation}
\frac{\frac{\r^2}{(1+t)^2}}{1-\g(y)}
\lesssim z^{\alpha-\sigma},
\qquad
\frac{\frac{\r}{1+t}|\Psi'|}
     {\frac{\m'}{\m}}
\lesssim z^{\alpha-\frac{\sigma}{2}},
\end{equation}
uniformly in this zone for all sufficiently large $t$.

Moreover, the small-$z$ estimates on $\Psi$ give
\begin{equation}
\frac{\frac{|\Psi''|}{1+t}}{1-\g(y)}
\lesssim
\frac{\frac{\r}{1+t}|\Psi'|}
     {y\left(\frac{\m'}{\m}\right)^2}
=
\frac{\frac{\r}{1+t}|\Psi'|}
     {\frac{\m'}{\m}}
\frac{1}{y\frac{\m'}{\m}}
\lesssim z^{\alpha-\frac{\sigma}{2}}.
\end{equation}

Since $\mathcal{D}\ge 1-\g(y)$, while
$\frac{(1+t)\r'}{\r}$ and
$\Theta_\alpha+\Psi+z|\Psi'|$ are bounded here,
\eqref{eq:Eexact} yields
\begin{align}
\frac{|\mathcal{E}|}{\mathcal{D}}
&\lesssim
\frac{\frac{\r^2}{(1+t)^2}}{1-\g(y)}
+
\frac{\frac{\r}{1+t}|\Psi'|}
     {\frac{\m'}{\m}}
+
\left(
\frac{\frac{\r}{1+t}|\Psi'|}
     {\frac{\m'}{\m}}
\right)^2
+
\frac{\frac{|\Psi''|}{1+t}}{1-\g(y)}
\\
&\lesssim
z^{\alpha-\sigma}
+z^{\alpha-\frac{\sigma}{2}}
+z^{2\alpha-\sigma}
\lesssim z_1^{\alpha-\sigma}.
\end{align}
All implicit constants are independent of $z_1$ for
$z_1$ sufficiently small. Thus, for every $\eta>0$,
choosing $z_1$ sufficiently small gives $|\mathcal{E}|\le \eta\,\mathcal{D}$ throughout this zone, almost everywhere in $y$, for all sufficiently large $t$.

\medskip
\noindent {\bf \#\# Zone 3: $z_1<z<z_2$.}
\medskip

Fix $0<z_1<z_2<\infty$. The uniform convergence theorem
(\cite[Theorems~1.2.1 and~1.5.2]{BinghamGoldieTeugels1989}
and \Cref{thm:app-uniform} in
\Cref{app:regular-variation}),
\eqref{eq:direct-scale2}, and \Cref{lem:riccati} give
\begin{equation}
\sup_{z\in[z_1,z_2]}
\left|
\frac{(1+t)\m'(\r z)}{\r\,\m(\r z)}
-z^{-\frac{\alpha}{2}}
\right|\longrightarrow0,
\qquad
1-\g(\r z)\asymp\frac{\r^2}{(1+t)^2},
\end{equation}
and 
\begin{equation}
\frac{\Psi''}{1+t} = O\!\left(\frac1{1+t}\right) = o\!\left(\frac{\r^2}{(1+t)^2}\right),
\end{equation}
where the comparison is uniform in $z\in[z_1,z_2]$.
In particular,
\begin{equation}
\mathcal{D}\ge 1-\g(\r z) \asymp 1-\g(\r )
\asymp \frac{\r^2}{(1+t)^2}.
\end{equation}

The phase estimates give boundedness of $\Psi$, $\Psi'$
and $\Psi''$ on this compact interval, with the latter
understood almost everywhere. Since
$\r$ has index $\frac{2}{2+\alpha}$ for some $0<\alpha<2$, we have
\begin{equation}
\frac{1+t}{\r^2}\longrightarrow0.
\end{equation}
Subtracting the phase identity \eqref{e.1025.psi}
from \eqref{eq:Eexact}, and using $\beta+1=2\gamma$,
therefore yields
\begin{align}
\frac{|\mathcal{E}|}{\mathcal{D}}
\lesssim_{z_1,z_2}\;&
\left|\frac{(1+t)\r'}{\r}-\gamma\right|
+
\sup_{\zeta\in[z_1,z_2]}
\left|
\frac{(1+t)\m'(\r\zeta)}{\r\,\m(\r\zeta)}
-\zeta^{-\frac{\alpha}{2}}
\right|
+\frac{1+t}{\r^2}
\longrightarrow0.
\end{align}
Thus the required estimate holds uniformly in this zone,
almost everywhere in $y$.

\medskip
\noindent {\bf \#\# Zone 4: $z_2 < z$.}
\medskip

As $z\to\infty$, Potter bounds and \eqref{eq:psibounds}
yield
\begin{equation}
\frac{\r}{1+t}\Psi' \asymp\frac{y}{1+t},
\qquad
\frac{\frac{\m'}{\m}}{\frac{\r}{1+t}\Psi'}\longrightarrow0,
\qquad
\mathcal D =
1-\g+\left(\frac{F_y}{F}\right)^2\asymp \left\vert \frac{\r}{1+t}\Psi' \right\vert^2,
\end{equation}
and, as $t \to \infty$,
\begin{equation}
\frac{(1+t)\Psi''}{\r^2\left\vert \Psi' \right\vert^2}
\lesssim\frac{1+t}{y^2}
\lesssim\frac{1+t}{\r^2}
\longrightarrow0.
\end{equation}

For $z\geq z_2$ sufficiently large,
$\Theta_\alpha+\Psi(z)+z\Psi'(z)\lesssim\Psi'(z)^2$.
Hence, since $\beta+1=2\gamma$, \eqref{eq:Eexact} gives
\begin{align}
\frac{|\mathcal{E}|}{\mathcal D}
&\lesssim
\left|\frac{(1+t)\r'}{\r}-\gamma\right|
+\frac{(1+t)\m'(\r z)}
       {\r\m(\r z)\Psi'(z)}
+\frac{z^{-\frac{\alpha}2}}{\Psi'(z)}
+\frac{1+t}{\r^2}
 \frac{|\Psi''(z)|}{\Psi'(z)^2}
\\
&\lesssim
\left|\frac{(1+t)\r'}{\r}-\gamma\right|
+z_2^{-1-\frac{\alpha-\sigma}{2}}
+\frac{1+t}{\r^2},
\end{align}
uniformly for $z\geq z_2$, where $0<\sigma<\alpha$.
The last inequality follows from Potter bounds and
\eqref{eq:psibounds}. Choosing $z_2$ sufficiently large
and then $t$ sufficiently large proves the required
estimate in this zone, since $\frac{(1+t)\r'}{\r}-\gamma=o(1)$.

Combining the estimates in the four regions proves the lemma.
\end{proof}
\medskip
\noindent {\bf \# Step 2: the sub- and supersolutions.}
\medskip

\#\# Start with the supersolution. Direct computations give 
\begin{equation}
\begin{aligned}
\frac{\overline v_t}{\overline v}
&=
\overline p\,\frac{F_t}{F}
+\dot h
+\frac{\overline p}{2(1-\overline p)}\dot h^{\,2},\quad 
\frac{\overline v_y}{\overline v}
=\overline p\,\frac{F_y}{F}-1,\\
\frac{\overline v_{yy}}{\overline v}
&=
\overline p\,\frac{F_{yy}}F
+\overline p(\overline p-1)\left(\frac{F_y}{F}\right)^2
-2\overline p\,\frac{F_y}F+1.
\end{aligned}
\end{equation}
Consequently, 
\begin{align}\label{eq:respowerupper}
&\frac{1}{\overline v} \left(\overline v_t-\overline v_{yy}-(2-\dot{h})\overline v_y-\g \overline v+\overline v^2\right) \\
&= \overline p\, \left( \frac{F_t-F_{yy}+(1-\g)F}{F} \right)
+(1-\overline p)(1-\g)
+\frac{\overline p(1-\overline p)}{2}
\left(\frac{F_y}{F}\right)^2 \\
&\qquad \qquad +
\frac{\overline p(1-\overline p)}{2}
\left(
\frac{F_y}{F}
+\frac{\dot{h}}{1-\overline p}
\right)^2
+\overline v\\
&\geq \overline p\, \left( \frac{F_t-F_{yy}+(1-\g)F}{F} \right)
+(1-\overline p)(1-\g)
+\frac{\overline p(1-\overline p)}{2}
\left(\frac{F_y}{F}\right)^2
\end{align}
Since $0<\overline p<1$, estimate \eqref{eq:phase-error}
allows us to absorb the first bracket into
\begin{equation}
(1-\overline p)(1-\g)
+
\frac{\overline p(1-\overline p)}{2}
\left(\frac{F_y}{F}\right)^2
\end{equation}
for sufficiently large $t_0$. Hence the required inequality follows.

\#\# For the subsolution, we have
\begin{equation}
\begin{aligned}
\frac{\underline v_t}{\underline v}
&=
\underline p\,\frac{F_t}{F}
+\frac{\ddot h\,y}{2}
+\vartheta\frac{\dd}{\dd t}
\left(\frac{\r(t)^2}{1+t}\right),\quad 
\frac{\underline v_y}{\underline v}
=
\underline p\,\frac{F_y}{F}
-\frac{2-\dot h}{2},\\[1mm]
\frac{\underline v_{yy}}{\underline v}
&=
\underline p\,\frac{F_{yy}}F
+\underline p(\underline p-1)\left(\frac{F_y}{F}\right)^2
-\underline p(2-\dot h)\frac{F_y}{F}
+\frac{(2-\dot h)^2}{4}.
\end{aligned}
\end{equation}
Thus, 
\begin{align}\label{eq:respowerlower}
&\frac{1}{\underline v} \left(\underline v_t-\underline v_{yy}-(2-\dot{h})\underline v_y-\g \underline v+\underline v^2\right) \\
&= \underline p\,\left(
\frac{F_t-F_{yy}+(1-\g)F}{F}\right)
-(\underline p-1)(1-\g)
-\underline p(\underline p-1)
\left(\frac{F_y}{F}\right)^2
+\vartheta\frac{\dd}{\dd t}
\left(\frac{\r(t)^2}{1+t}\right)\\
& \qquad \qquad \qquad -\dot h(t)
+\frac{\dot h(t)^2}{4}
+\frac{\ddot h(t)y}{2}
+\underline v.
\end{align}
Similarly, since $\underline p>1$, we absorb the first bracket into the two negative terms in
\eqref{eq:respowerlower}, retaining at least
$\frac12(\underline p-1)(1-\g)$.
The delay function $h$ is concave, so $\ddot{h}\le0$.
Furthermore, the relation
\begin{equation}\label{eq:hderivative}
\dot{h}(t)\sim A\frac{2-\alpha}{2+\alpha}\frac{\r(t)^2}{(1+t)^2}
\quad(A>0),
\end{equation}
together with \eqref{eq:direct-scale} implies
\begin{equation}
\vartheta
\left(\frac{\r(t)^2}{1+t}\right)'
-\dot{h}
+\frac{\dot{h}^2}{4}
=
\left[\beta(\vartheta-A)+o(1)\right]
\frac{\r(t)^2}{(1+t)^2}<0.
\end{equation}
If $h\equiv0$, then $A=0$ and $\vartheta<0$, so the same bracket equals $[\beta\vartheta+o(1)]\frac{\r(t)^2}{(1+t)^2}<0$.

Finally, $\vartheta\le\underline p\,\Theta_\alpha$
and the bound on $F$ proved in Step 1 yield, for large $t$,
\begin{equation}
\underline v(t,y)
\le
\eps e^{-3\frac{y}{4}}\m(y)^{\underline p},
\qquad
\sup_{y>0}
\frac{e^{-3\frac{y}{4}}\m(y)^{\underline p}}
{1-\g(y)}
<\infty.
\end{equation}
The supremum is finite because $\m(y)\sim y$ at zero,
$\m$ is subexponential, and regular variation bounds
$1-\g$ below by a negative power at infinity.
Choosing $\eps$ sufficiently small ensures
\begin{equation}
\underline v(t,y)
\le
\frac{\underline p-1}{4}(1-\g(y)),
\end{equation}
and therefore $\underline v_t-\underline v_{yy}-(2-\dot{h})\underline v_y-\g \underline v+\underline v^2\le0$.

\end{proof}

\begin{proof}[{\bf Proof of \Cref{thm:main-slow} for $0<\alpha<2$}]

Let $v(t,y)=u(t,s(t)+y)$. Then $v(t,0)=0$ and
$0<v(t,y)\le1$ for $t,y>0$.
Fix $0<\bar p<1<\underline p$ and $\vartheta<A$ such that
$\vartheta\le\underline p\Theta_\alpha$.
The barriers from \Cref{prop:phase-barriers} are
\begin{align}
\overline v(t,y)
&=C F(t,y)^{\bar p}
\exp\left[
h(t)-y+\frac{\bar p}{2(1-\bar p)}
\int_{t_0}^t\dot h(s)^2\dd s
\right],\\
\underline v(t,y)
&=\eps F(t,y)^{\underline p}
\exp\left[
-\frac{2-\dot h(t)}2y
+\vartheta\frac{\r(t)^2}{1+t}
\right].
\end{align}

We first order these barriers at a sufficiently large time $t_0$.
Choose $t_0$ large enough for \Cref{prop:phase-barriers} to apply
and so that
\begin{equation}
\frac{1+t_0}{\underline p}<t_0-1<t_0<
\frac{1+t_0}{\bar p}.
\end{equation}
Since $\Psi(z)\sim\frac{z^2}4$ as $z\to\infty$ and
$\ln\m(y)=o(y)$, the definition of $F$ gives
\begin{equation}
\ln F(t_0,y)
=-\frac{y^2}{4(1+t_0)}+o(y^2),
\qquad y\to\infty.
\end{equation}
Standard heat-kernel estimates give constants depending on $t_0$, such that
\begin{equation}
c_1\exp\left[-\frac{y^2}{4(t_0-1)}- C_1 y\right]
\le v(t_0,y)
\le c_2\exp\left[-\frac{y^2}{4t_0}+ C_2 y\right],
\qquad y\ge1.
\end{equation}
Note that at the boundary, regularity and the Hopf lemma give
$v(t_0,y)\asymp y$, whereas the barriers behave like
$y^{\bar p}$ and $y^{\underline p}$, respectively. As a consequence, for well-chosen $C$ and $\eps$, 
\begin{equation}
\underline v(t_0,y)\le v(t_0,y)\le\overline v(t_0,y),
\qquad y\ge0.
\end{equation}
Both barriers vanish at $y=0$. Hence the comparison principle
yields
\begin{equation}
\underline v(t,y)\le v(t,y)\le\overline v(t,y),
\qquad t\ge t_0,\quad y\ge0.
\end{equation}

When $A>0$, concavity and regular variation of $h$ imply
\begin{equation}
\dot h(t)\sim
A\frac{2-\alpha}{2+\alpha}
\frac{\r(t)^2}{(1+t)^2}\longrightarrow0.
\end{equation}
Since $\dot h\ge0$ for large times, it follows that
\begin{equation}\label{eq:hsquare}
\int_{t_0}^t\dot h(s)^2\dd s
=o(h(t))
=o\left(\frac{\r(t)^2}{1+t}\right).
\end{equation}
When $A=0$, we have $h=0$, so the last estimate is immediate.

By \Cref{prop:phase-barriers},
\begin{align}\label{eq:Frvfixed}
0<F(t,y) \le \m(y)
\exp\left[-\Theta_\alpha\frac{\r(t)^2}{1+t}\right],\qquad F(t,y) \sim_{t\to\infty} \m(y)
\exp\left[-\Theta_\alpha\frac{\r(t)^2}{1+t}\right],
\end{align}
for every fixed $y>0$.
Using the barrier formulas, \eqref{eq:hsquare},
$\dot h(t)\to0$, and $v\le1$, we obtain
\begin{align}\label{e.1026.2}
\liminf_{t\to\infty}
\frac{1+t}{\r(t)^2}\ln v(t,y)
\ge \vartheta-\underline p\Theta_\alpha, \qquad \limsup_{t\to\infty}
\frac{1+t}{\r(t)^2}\ln v(t,y)
\le \min\{0,A-\bar p\Theta_\alpha\}.
\end{align}

\# If $A\le\Theta_\alpha$, let $\bar p\uparrow1$,
$\underline p\downarrow1$, and $\vartheta\uparrow A$.
These choices respect the constraints on the parameters and give
\begin{equation}
\lim_{t\to\infty}
\frac{1+t}{\r(t)^2}\ln v(t,y)
=A-\Theta_\alpha.
\end{equation}

\# If $A>\Theta_\alpha$, choose
$1<\underline p<\frac{A}{\Theta_\alpha}$ and
$\vartheta=\underline p\Theta_\alpha<A$.
The asymptotic equivalent in \eqref{eq:Frvfixed}, for fixed $y$, then gives
\begin{equation}
\underline v(t,y)\longrightarrow
\eps e^{-y}\m(y)^{\underline p}>0.
\end{equation}
Together with $v\le1$, this yields
\begin{equation}
\lim_{t\to\infty}
\frac{1+t}{\r(t)^2}\ln v(t,y)=0.
\end{equation}
Taking $y=1$ proves \Cref{thm:main-slow}.
\end{proof}

\section{The case \texorpdfstring{$\alpha = 2$}{alpha = 2}}\label{sec:inverse}

Assume \eqref{hyp:inverse-square-equiv}, \eqref{hyp:inverse-square-BV}, and
\eqref{eq:delayinverse}, with $\s=2$. We adapt a construction suggested by
\cite[Theorem~1.2(ii), Section~3]{BouinHenderson2021}; the adaptation is also related to \cite{BouinLamWu2026}.

Write
\begin{equation}
 d(y)=\frac{y\m'(y)}{\m(y)}.
\end{equation}
\Cref{lem:scale} and \Cref{prop:gvariation} give
\begin{equation}
 d\text{ bounded},\qquad \int_1^\infty |d'(y)|\dd y<\infty,
 \qquad
 \sqrt{1+t}\,\m(\sqrt{1+t})^2
 \asymp \r(t)\m(\r(t))^2.
\end{equation}
For $y\ge1$, define
\begin{equation}\label{eq:menvelope}
\omega(y)=\frac{1}{\sqrt y}
+\int_1^y\sqrt{\frac{z}{y}}\,|d'(z)|\dd z
+\int_y^\infty\sqrt{\frac{y}{z}}\,|d'(z)|\dd z.
\end{equation}
Direct differentiation gives $\omega\in C^1([1,\infty))$,  and dominated convergence yields
\begin{equation}\label{eq:menvelopeproperties}
\omega(y)\ge\frac{1}{\sqrt y},\qquad
|y\omega'(y)|\le\frac{1}{2}\omega(y),\quad \text{ for }y \geq 1,\quad \text{ and }\quad 
\lim_{y\to +\infty}\omega(y)=0.
\end{equation}
Moreover, Fubini's theorem yields
\begin{equation}\label{e.a.n14.1}
\int_1^\infty\frac{\omega(y)}{y}\dd y
=2+\int_1^\infty\left(4-\frac{2}{\sqrt z}\right)|d'(z)|\dd z
<\infty.
\end{equation}
Hence
\begin{equation}
\int_t^\infty
\frac{\omega(\sqrt{1+s})}{1+s}\dd s
=
2\int_{\sqrt{1+t}}^\infty
\frac{\omega(y)}y\dd y
\longrightarrow0 \qquad \text{ as }t\to\infty.
\end{equation}
Also, we derive from $|y \omega'(y)|\leq \frac12 \omega(y)$ that
\begin{equation}\label{e.a.n14.7}
\min\left\{\sqrt{\frac{y}{x}},\sqrt{\frac{x}{y}}\right\}\omega(x)
\le\omega(y)\le
\max\left\{\sqrt{\frac{y}{x}},\sqrt{\frac{x}{y}}\right\}\omega(x) \qquad \text{ for }x,y\ge1.
\end{equation}

Set
\begin{equation}\label{e.qtau}
q(y)=\kappa y^{-2}\omega(y)\quad(y\ge1),
\qquad
\tau_\pm(t)
=(1+t)\left(1\pm\omega(\sqrt{1+t})\right).
\end{equation}
Extend $q$ to $[0,1]$ by $q(y)=\kappa\omega(1)$, and choose
$\kappa>0$ sufficiently small that
\begin{equation}\label{e.a.n14.2}
\int_0^\infty yq(y)\dd y\le\frac{1}{5}.
\end{equation}
Then
\begin{equation}
\frac12\omega(\sqrt{1+t})
\le \pm(\dot\tau_\pm(t)-1)
\le \frac32\omega(\sqrt{1+t}).
\end{equation}

\begin{proposition}
\label{prop:inverse-barriers}

Define
\begin{align}\label{eq:mgeneralperturbed}
& \overline\m''=(1-\g - q)\overline\m,
 \qquad \overline\m(0)=0,\quad \overline\m'(0)=1,\\
 & \underline{\m}''=(1-\g +q)\underline{\m},
 \qquad \underline{\m}(0)=0,\quad \underline{\m}'(0)=1.
\end{align}
Then $\underline{\m}, \overline\m \asymp\m$ on $(0,\infty)$. For $t\geq t_0 \geq 1$, set
\begin{equation}\label{eq:tau}
 M(t)=\max\!\left\{1,\sup_{t_0\le s\le t}
 \frac{e^{h(s)}}{\r(s)\m(\r(s))^2}\right\}.
\end{equation}
Set $\overline\tau=\tau_+$ and $\underline\tau=\tau_-$, where $\tau_\pm$ is given in \eqref{e.qtau}. For each $K>0$ sufficiently large and $\eps_0>0$ sufficiently small, there exists $t_0$ such that for any $C_0>0$ the profiles
\begin{align}
 \overline v(t,y)
 &=C_0e^{h(t)-(2-\dot{h}(t))\frac{y}{2}}
 \frac{\overline{\m}(y)}{\sqrt{\overline{\tau}(t)}\,\m(\sqrt{\overline{\tau}(t)})^2}
 \exp\!\left[-\frac{y^2}{4\overline{\tau}(t)}
 -K\int_t^\infty\frac{\omega(\sqrt{1+s})}{1+s}\dd s\right],
 \label{eq:mgeneralupper}\\
 \underline v(t,y)
 &=\frac{\eps_0e^{h(t)-(2-\dot{h}(t))\frac{y}{2}}}{M(t)}
 \frac{\underline{\m}(y)}{\sqrt{\underline{\tau}(t)}\,\m(\sqrt{\underline{\tau}(t)})^2}
 \exp\!\left[-\frac{y^2}{4\underline{\tau}(t)}
 +K\int_t^\infty\frac{\omega(\sqrt{1+s})}{1+s}\dd s\right],
 \label{eq:mgenerallower}
\end{align}
are respectively a supersolution and a subsolution to \begin{equation}
v_t=v_{yy}+(2-\dot{h}(t))v_y+\mathbf g(y)v-v^2,
\qquad t\ge t_0,\quad y>0.
\end{equation}
Moreover, $\overline v$ is a supersolution of the corresponding linear equation.
\end{proposition}

\begin{proof}[{\bf Proof of \Cref{prop:inverse-barriers}}]

\qquad

\medskip
\noindent {\bf \# Step 0: preparatory estimates.}
\medskip

Here the width inequalities hold for sufficiently large $t$.
Indeed,
\begin{equation}
\pm\left(\dot\tau_\pm(t)-1\right)
=
\omega(\sqrt{1+t})
+\frac{\sqrt{1+t}}2\,\omega'(\sqrt{1+t}),
\end{equation}
and the lower bound $\omega(y)\ge y^{-1}$ also implies
$\underline{\tau}(t)\le1+t-\sqrt{1+t}<t$ for $t>0$.

We next compare the correctors $\m_\pm''=(1-\g\pm q)\m_\pm$, with $\m_\pm(0)=0$ and $\m_\pm'(0)=1$, to $\m$. Recall that the convexity of $\m$ implies $\m(y) = \int_0^y \m'(z)\dd z\leq y\m'(y)$ and thus 
\begin{equation}\label{e.a.n14.5}
\frac{y \m'(y)}{\m(y)}\geq 1,\qquad 
\left( \frac{\m (y)}{y}\right)' = \frac{\m(y)}{y^2}\left( \frac{y \m'(y)}{\m(y)}-1\right) \geq 0.
\end{equation}
And the same properties hold for $\m_+$ as well. Since $\frac{\m(y)}{y}$ is nondecreasing,
\begin{equation}
\m(z)^2\int_z^y\frac{\dd x}{\m(x)^2}\le z,
\qquad 0<z\le y.
\end{equation}

Next, we claim that
\begin{equation}\label{e.a.n14.3}
\frac{4}{5}\le\frac{\m_-(y)}{\m(y)}\le1 \qquad \text{ in }[0,\infty).
\end{equation}
Indeed, let $R(y) = \frac{\m_-(y)}{\m(y)}$ and $R(0) =1$ by continuity. Let $[0,x_0)$ be the maximal interval on which $R>0$. Then the identity
\begin{equation}
R(y)=\frac{\m_-(y)}{\m(y)}
=1-\int_0^y q(z)\m(z)\m_-(z)
\left(\int_z^y\frac{\dd x}{\m(x)^2}\right)\dd z
\end{equation}
implies $R(y) <1$ in $(0,x_0)$. Hence, 
\begin{equation}
    R(y)
\geq 1-\int_0^y q(z)\m(z)^2
\left(\int_z^y\frac{\dd x}{\m(x)^2}\right)\dd z
\geq 1- \int_0^y q(z) z^2 \left(\int_z^y \frac{\dd x}{x^2}\right)\dd z \geq \frac45
\end{equation}
where we used \eqref{e.a.n14.2}. This proves that $x_0 = +\infty$ and that \eqref{e.a.n14.3} holds in $[0,\infty)$.

The Wronskian identity then implies
\begin{align}
\frac{y\m_-'(y)}{\m_-(y)}-\frac{y\m'(y)}{\m(y)}
&=-\frac{y}{\m(y)\m_-(y)}
\int_0^y q(z)\m(z)\m_-(z)\dd z\\
&=- \frac{y}{\m(y)^2 R(y)} \int_0^y q(z) \m (z)^2 R(z)\dd z\\
&\ge - \frac{y}{y^2 \frac45}\int_0^y q(z) z^2\dd z \ge-\frac{5}{4}\int_0^y zq(z)\dd z
\ge-\frac{1}{4}.
\end{align}
Thus, combining with the first part of \eqref{e.a.n14.5}, we have $\frac{y\m_-'(y)}{\m_-(y)}\ge\frac{3}{4}$, whereas $\frac{y\m_+'(y)}{\m_+(y)}\ge1$ by convexity. Set, as before,
\begin{equation}
e_\pm(y)=\frac{y\m_\pm'(y)}{\m_\pm(y)}
-\frac{y\m'(y)}{\m(y)}.
\end{equation}
Subtracting the first-order Riccati equations for $d(y)=\frac{y \m'(y)}{\m(y)}$ and $d_\pm(y)=\frac{y \m_\pm'(y)}{\m_\pm(y)}$ gives
\begin{equation}
ye_\pm'
+\left(\frac{y\m_\pm'}{\m_\pm}+\frac{y\m'}{\m}-1\right)e_\pm
=\pm\kappa\omega,
\qquad y\ge1.
\end{equation}
The coefficient in parentheses is bounded from below by $\frac{3}{4}$. Since $e_\pm(1)=O(\kappa)$ and $\omega(z)\le\sqrt{\frac{y}{z}}\omega(y)$ for $1\le z\le y$, variation of constants gives
\begin{equation}\label{eq:mpertcomparison}
|e_\pm(y)| \le\frac{|e_\pm(1)|}{y^{\frac{3}{4}}} +\frac{\kappa}{y^{\frac{3}{4}}} \int_1^y z^{-\frac{1}{4}}\omega(z)\dd z \lesssim\kappa\omega(y).
\end{equation}

Moreover, 
\begin{equation}\label{e.a.n14.6}
\left|\frac{\dd}{\dd y}\ln\frac{\mathfrak m_\pm(y)}{\mathfrak m(y)}\right|= \left| \frac{1}{y} e_{\pm}(y) \right| \lesssim \kappa\frac{\omega(y)}{y},\qquad y\ge1.
\end{equation}
Since $\int_1^\infty\frac{\omega(y)}{y} \dd y<\infty$, the ratio $\frac{\m_\pm}{\m}$ has a finite positive limit at infinity. Together with the common normalisation at zero, this gives $\mathfrak m_\pm\asymp\mathfrak m$ on $(0,\infty)$.

We shall now prove that for all $\theta > 0$, there exists $C_\theta>0$ such that, for all sufficiently large $\tau$ and every $y>0$,
\begin{equation}\label{eq:mgeometric}
\frac{1}{\tau}
\left|
\frac{y\m_\pm'(y)}{\m_\pm(y)}
-\frac{\sqrt\tau \,\m'(\sqrt\tau)}{\m(\sqrt\tau)}
\right|
\le \frac{q(y)}{4}
+\theta\omega(\sqrt\tau)\frac{y^2}{\tau^2}
+C_\theta\frac{\omega(\sqrt\tau)}{\tau}.
\end{equation}

\noindent\# For $0<y\le1$, the expression inside the absolute value is uniformly bounded, whereas $q(y)=\kappa\omega(1)>0$ on $[0,1]$. Thus this region is absorbed by $\frac{q}{4}$ when $\tau$ is sufficiently large.

\medskip
\noindent \# If $1\le y\le z_0 \sqrt\tau$ and $0\leq z_0 < 1$, the definition of $\omega$ gives
\begin{equation}
\omega(y) \geq \int_y^{ \sqrt\tau} \sqrt{\frac{y}{z}} |d'(z)| \dd z \geq \frac{y}{\sqrt\tau} |d( \sqrt\tau) - d(y)|,
\end{equation}
where $d(y) = \frac{y \m'(y)}{\m(y)}$. Combining with
\eqref{eq:mpertcomparison} gives 
\begin{align}
\frac{1}{\tau}
\left|\frac{y\m_\pm'(y)}{\m_\pm(y)}-\frac{\sqrt\tau\m'(\sqrt\tau)}{\m(\sqrt\tau)}\right| 
&\le \frac{1}{\tau}\left|\frac{y\m_\pm'(y)}{\m_\pm(y)}-\frac{y\m'(y)}{\m(y)}\right|+\frac{1}{\tau}\left|\frac{y\m'(y)}{\m(y)}-\frac{\sqrt\tau\m'(\sqrt\tau)}{\m(\sqrt\tau)}\right| \\
&\le 
C\frac{\kappa\omega(y)}{\tau} + \frac{\omega(y)}{y \sqrt\tau} \leq 
Cz_0^2\frac{\kappa\omega(y)}{y^2} + \frac{z_0 \omega(y)}{y^2}\leq \frac14 \frac{\kappa\omega(y)}{y^2},
\end{align}
whenever $z_0$ is chosen sufficiently small, depending on $\kappa$. 

\medskip

\noindent \# For the remaining region, $y\ge z_0 \sqrt\tau$, 
\begin{align}
\left|\frac{y\m_\pm'(y)}{\m_\pm(y)}-\frac{\sqrt\tau\m'(\sqrt\tau)}{\m(\sqrt\tau)}\right|
&\le \left|\frac{y\m_\pm'(y)}{\m_\pm(y)}-\frac{y\m'(y)}{\m(y)}\right|+\left|\frac{y\m'(y)}{\m(y)}-\frac{\sqrt\tau\m'(\sqrt\tau)}{\m(\sqrt\tau)}\right| \\
&\lesssim\kappa\omega(y)
+\int_{\min(y,\sqrt\tau)}^{\max(y,\sqrt\tau)}\left|d'(z)\right| \dd z \\
&\lesssim\kappa\omega(y)
+\max\left\lbrace\frac{y}{\sqrt\tau},\frac{\sqrt\tau}{y}\right\rbrace\omega(\sqrt\tau),
\end{align}
where we used the definition of $\omega$ and \eqref{e.a.n14.6}. Using this bound, the comparison of $\omega(y)$  and $\omega( \sqrt\tau)$ (see \eqref{e.a.n14.7}), and \eqref{eq:mpertcomparison}, we obtain
\begin{equation}
\left|
\frac{y\m_\pm'(y)}{\m_\pm(y)}-\frac{\sqrt\tau\m'(\sqrt\tau)}{\m(\sqrt\tau)}
\right|
\lesssim \kappa \omega( \sqrt\tau) + \left(\frac{1}{z_0}+\frac{y}{\sqrt{\tau}}\right)\omega( \sqrt\tau) \lesssim \left(1+\frac{y}{\sqrt{\tau}}\right)\omega( \sqrt\tau).
\end{equation}
Finally, by Young's inequality, for each $\theta>0$ there is $C_\theta$ such that $1 + \frac{y}{\sqrt{\tau}} \lesssim \theta \frac{y^2}{\tau} + C_\theta$, and
\begin{equation}
\frac{1}{\tau}\left|
\frac{y\m_\pm'(y)}{\m_\pm(y)}-\frac{\sqrt\tau\m'(\sqrt\tau)}{\m(\sqrt\tau)}
\right|
\le
\frac14 \frac{\kappa\omega(y)}{y^2}
+ \theta \omega(\sqrt{\tau})\frac{y^2}{\tau^2}
+ C_\theta \frac{\omega(\sqrt{\tau})}{\tau}.
\end{equation}
Combining all steps gives \eqref{eq:mgeometric}.

\medskip
\noindent {\bf \# Step 1: the supersolution.}
\medskip

Direct differentiation gives
\begin{align}
\overline v_t 
={}&
\overline v \left[
\dot h +\frac{\ddot h y}{2}
+K\frac{\omega(\sqrt{1+t})}{1+t}
-\frac{\dot{\overline{\tau}} }
       {2\overline{\tau} }
-\frac{\dot{\overline{\tau}} }
       {\sqrt{\overline{\tau} }}
 \frac{\m'(\sqrt{\overline{\tau} })}
      {\m(\sqrt{\overline{\tau} })}
+\frac{\dot{\overline{\tau}} y^2}
       {4\overline{\tau} ^2}
\right],
\\[2mm]
\overline v_y 
={}&
\overline v \left[
\frac{\overline{\m}' }{\overline{\m} }
-\frac{2-\dot h }{2}
-\frac{y}{2\overline{\tau} }
\right],
\\[2mm]
\overline v_{yy} 
={}&
\overline v \left[
\frac{\overline{\m}'' }{\overline{\m} }
-\left(
2-\dot h +\frac{y}{\overline{\tau} }
\right)
\frac{\overline{\m}' }{\overline{\m} }
+\frac{(2-\dot h )^2}{4}
+\frac{(2-\dot h )y}{2\overline{\tau} }
+\frac{y^2}{4\overline{\tau} ^2}
-\frac{1}{2\overline{\tau} }
\right],
\end{align}
and thus, using $\overline\m''=(1-\g-q)\overline\m$, we obtain
\begin{equation}
\begin{aligned}
&\frac{1}{\overline v}
\left(
\overline v_t-\overline v_{yy}
-(2-\dot h)\overline v_y
-\g\,\overline v+\overline v^2
\right)
\\
&=
q
+\frac{\dot h ^2}{4}
+\frac{\ddot h}{2} y
+K\frac{\omega(\sqrt{1+t})}{1+t}
+\frac{1}{\overline{\tau} }
\left[
\frac{y\overline{\m}' }{\overline{\m} }
-\frac{\sqrt{\overline{\tau} }\,
       \m'(\sqrt{\overline{\tau} })}
      {\m(\sqrt{\overline{\tau} })}
\right]\\
& \qquad \qquad +\left(\dot{\overline{\tau}} -1\right)
\left[
\frac{y^2}{4\overline{\tau} ^2}
-\frac{1}{\overline{\tau} }
\left(
\frac12+
\frac{\sqrt{\overline{\tau} }\,
      \m'(\sqrt{\overline{\tau} })}
     {\m(\sqrt{\overline{\tau} })}
\right)
\right]
+\overline v
\end{aligned}
\end{equation}
The fifth term is controlled by \eqref{eq:mgeometric}.
Observe that the assumptions on $h$ give  $\left\vert \ddot h  \right\vert\lesssim \overline\tau^{-2}$. By Young's inequality,  
\begin{align}
\frac{|\ddot{h}|}{2} y\le \frac{1}{\overline\tau^{2}} \left(
 \frac{\theta}{8}\omega(\sqrt{\overline\tau})y^2
 +\frac{C_{\theta}}{\omega(\sqrt{\overline\tau})}   \right).
\end{align}
Moreover, $\dot h \lesssim \overline\tau^{-1}$. Thus,
\begin{equation}\label{eq:mdriftabsorb}
\frac1{\overline\tau^2\omega(\sqrt{\overline\tau})}+\dot{h}^2
\lesssim  \frac{\omega(\sqrt{\overline\tau})}{\overline\tau},
\end{equation}
since $\omega(\sqrt{1+t})\ge \overline\tau^{-\frac12}$.
Choose $\theta$ small to retain the signed quadratic term, then $K$ large to absorb the remaining
$\frac{\omega(\sqrt{\overline\tau})}{\overline\tau}$ terms, and finally $t$ large.

\medskip
\noindent {\bf \# Step 2: the subsolution.}
\medskip

Similarly, 
\begin{align}
\underline v_t
={}&
\underline v\left[
\dot h+\frac{\ddot hy}{2}
-\frac{\dot M}{M}
-K\frac{\omega(\sqrt{1+t})}{1+t}
-\frac{\dot{\underline{\tau}}}
       {2\underline{\tau}}
-\frac{\dot{\underline{\tau}}}
       {\sqrt{\underline{\tau}}}
 \frac{\m'(\sqrt{\underline{\tau}})}
      {\m(\sqrt{\underline{\tau}})}
+\frac{\dot{\underline{\tau}}y^2}
       {4\underline{\tau}^2}
\right],
\\[2mm]
\underline v_y
={}&
\underline v\left[
\frac{\underline{\m}'}{\underline{\m}}
-\frac{2-\dot h}{2}
-\frac{y}{2\underline{\tau}}
\right],
\\[2mm]
\underline v_{yy}
={}&
\underline v\left[
\frac{\underline{\m}''}{\underline{\m}}
-\left(
2-\dot h+\frac{y}{\underline{\tau}}
\right)
\frac{\underline{\m}'}{\underline{\m}}
+\frac{(2-\dot h)^2}{4}
+\frac{(2-\dot h)y}{2\underline{\tau}}
+\frac{y^2}{4\underline{\tau}^2}
-\frac{1}{2\underline{\tau}}
\right].
\end{align}
Then,
\begin{equation}
\begin{aligned}
&\frac{1}{\underline v}
\left(
\underline v_t-\underline v_{yy}
-(2-\dot h)\underline v_y
-\g\,\underline v+\underline v^2
\right)
\\
&\quad=
1-\g
-\frac{\underline{\m}''}{\underline{\m}}
+\frac{\dot h^2}{4}
+\frac{\ddot hy}{2}
-\frac{\dot M}{M}
-K\frac{\omega(\sqrt{1+t})}{1+t}
+\frac{1}{\underline{\tau}}
\left[
\frac{y\underline{\m}'}{\underline{\m}}
-\frac{\sqrt{\underline{\tau}}\,
       \m'(\sqrt{\underline{\tau}})}
      {\m(\sqrt{\underline{\tau}})}
\right]
\\
&\qquad\quad
+\left(\dot{\underline{\tau}}-1\right)
\left[
\frac{y^2}{4\underline{\tau}^2}
-\frac{1}{\underline{\tau}}
\left(
\frac12+
\frac{\sqrt{\underline{\tau}}\,
      \m'(\sqrt{\underline{\tau}})}
     {\m(\sqrt{\underline{\tau}})}
\right)
\right]
+\underline v.
\end{aligned}
\end{equation}

The remaining issue is the factor $M$. It is locally Lipschitz and nondecreasing; the subsolution inequality is understood almost everywhere. Moreover, 
\begin{equation}
 \frac{e^{h(t)}}{M(t)\sqrt{\underline{\tau}(t)}\,\m(\sqrt{\underline{\tau}(t)})^2}
 \lesssim\frac{e^{h(t)}}{M(t)\r(t)\m(\r(t))^2}\lesssim 1.
\end{equation}
Moreover, $\underline{\m}$ has polynomial growth, $q(y)\ge\kappa y^{-3}$
for $y\ge1$, and $2-\dot{h}\ge \frac32$ for large $t$. Consequently,
\begin{equation}
 \sup_{t\ge t_0,\ y>0}
 \frac{\underline v(t,y)}{\eps_0q(y)}<\infty.
\end{equation}
Taking $\eps_0$ small ensures $\underline v\le \frac{q}{2}$, completing the verification of the two barrier inequalities.

\end{proof}

\begin{proof}[{\bf Proof of \Cref{thm:main-inverse}}]

Choose $t_0$ so large that
\begin{equation}
\underline\tau(t_0)<t_0-1<t_0<\overline\tau(t_0).
\end{equation}
The Gaussian bounds for $v(t_0,\cdot)$ and the polynomial growth of the correctors order the profiles for large $y$. At $y=0$, all three functions vanish linearly, by the normalisation of the correctors and the Hopf lemma. Positivity on the remaining compact interval then allows us to choose $C_0$ large and $\varepsilon_0$ small so that
\begin{equation}
\underline v(t_0,y)\le v(t_0,y)\le\overline v(t_0,y),\qquad y\ge0.
\end{equation}
The comparison principle gives this ordering for all $t\ge t_0$.

Since $\frac{\tau_\pm}{1+t}\to1$, at every fixed $y>0$,
\begin{equation}
 \underline v(t,y)\asymp_y
 \frac{e^{h(t)}}{M(t)\r(t)\m(\r(t))^2}.
\end{equation}
Together with $v\le1$,
this gives
\begin{equation}\label{eq:globalm}
 \frac{c_y e^{h(t)}}{M(t)\r(t)\m(\r(t))^2}
 \le v(t,y) \lesssim\min\!\left\{1,
 \frac{e^{h(t)}}{\r(t)\m(\r(t))^2}\right\}.
\end{equation}
If
\begin{equation}\label{eq:globalm2}
 M(t)\lesssim \max\!\left\{1,
 \frac{e^{h(t)}}{\r(t)\m(\r(t))^2}\right\},
\end{equation}
the lower bound has the same order as the upper one, proving \eqref{eq:globalmsharp}. This condition holds when the quotient is comparable to an eventually monotone positive function.
\end{proof}

\section{Proof of \texorpdfstring{\Cref{thm:main-slow}}{thm:slow} in the case \texorpdfstring{$\alpha=0$}{alpha = 0}}\label{sec:slow} 
Assume the hypotheses of \Cref{thm:main-slow} with $\alpha=0$. Thus $\s=2$ and
\begin{equation}\label{eq:slow}
 \lim_{y \to \infty} \frac{1-\g(\lambda y)}{1-\g(y)} = 1,
 \qquad \text{for any} \quad\lambda >0.
\end{equation}
 \Cref{lem:scale} gives
\begin{equation}\label{eq:slow-direct-scale}
 \frac{\r(t)}{1+t}
 \sim\frac{\m'(\r(t))}{\m(\r(t))}
 \sim\sqrt{1-\g(\r(t))},
 \qquad \frac{\r(t)^2}{1+t}\longrightarrow\infty.
\end{equation}
Here $\frac{\r(t)}{1+t}$ is slowly varying and tends to zero.

The only auxiliary corrector in this section is
\begin{equation}\label{eq:slowcorrector}
 \underline{\m}''=(1-\g+e^{-\frac{y}{2}})\underline{\m},
 \qquad \underline{\m}(0)=0,\quad \underline{\m}'(0)=1.
\end{equation}
It is used in the subsolution to leave the negative margin $-e^{-\frac{y}{2}}$.
The unperturbed corrector $\m$ still defines $\r$.

\begin{proposition}
\label{prop:slow-barriers}
Fix $0<\theta<1$, $c>(1-\theta)^{-1}$ and $0<p<1$. There exist $t_0>1$ and $\eps_0>0$ such that for any $\eps \in (0,\eps_0)$ the following is a subsolution in the domain $\{(t,y):~ t>t_0,~y>0\}$: 
\begin{equation}\label{eq:slowsub}
 \underline v(t,y)=\eps\underline{\m}(y)\exp\left[
 -\frac{2-\dot{h}(t)}2y-\frac{y^2}{4\theta(1+t)} -\max\{c-A,0\}
 \int_{t_0}^t\frac{\r(s)^2}{(1+s)^2}\dd s\right].
\end{equation}
Moreover, for each $C>0$, the following is a supersolution in the same domain:
\begin{equation}\label{eq:slowsuper}
 \overline v(t,y)= \frac{Cy}{(1+t)^{\frac{3}{2}}}
\exp\left[
-p\int_{t_0}^t(1-\g)(\r(v))\dd v
-\frac{y^2}{8(1+t)} + h(t)-y
\right].
\end{equation}
Finally, by choosing $C$ sufficiently large and $\eps>0$ sufficiently small,
\begin{equation}
 \underline v(t,y)\le v(t,y)\le\overline v(t,y)
 \qquad(t\ge t_0,\ y\ge0).
\end{equation}
\end{proposition}

\begin{proof}[{\bf Proof of \Cref{prop:slow-barriers}}]

As in the proof of \Cref{thm:main-inverse}, the functions are ordered at $t_0$.

\medskip
\noindent {\bf \# Step 1: the subsolution.}
\medskip

Direct differentiation gives 
\begin{align}
\underline v_t
={}&
\underline v\left[
\frac{\ddot h\,y}{2}
+\frac{y^2}{4\theta(1+t)^2}
-\max\{c-A,0\}\frac{\r^2}{(1+t)^2}
\right],
\\[2mm]
\underline v_y
={}&
\underline v\left[
\frac{\underline{\m}'}{\underline{\m}}
-\frac{2-\dot h}{2}
-\frac{y}{2\theta(1+t)}
\right],
\\[2mm]
\underline v_{yy}
={}&
\underline v\left[
\frac{\underline{\m}''}{\underline{\m}}
-\left(
2-\dot h+\frac{y}{\theta(1+t)}
\right)
\frac{\underline{\m}'}{\underline{\m}}
+\frac{(2-\dot h)^2}{4}
+\frac{(2-\dot h)y}{2\theta(1+t)}
+\frac{y^2}{4\theta^2(1+t)^2}
-\frac{1}{2\theta(1+t)}
\right].
\end{align}
\begin{equation}\label{eq:slowres}
\begin{aligned}
&\frac{1}{\underline v}
\left(
\underline v_t-\underline v_{yy}
-(2-\dot h)\underline v_y
-\g\,\underline v+\underline v^2
\right)
\\
&\quad=
1-\g-\frac{\underline{\m}''}{\underline{\m}}
-\max\{c-A,0\}\frac{\r^2}{(1+t)^2}
-\dot h+\frac{\dot h^2}{4}
+\frac{\ddot h\,y}{2}
\\
&\qquad\quad
+\frac{1}{2\theta(1+t)}
+\frac{y}{\theta(1+t)}
 \frac{\underline{\m}'}{\underline{\m}}
-\frac{(1-\theta)y^2}{4\theta^2(1+t)^2}
+\underline v.
\end{aligned}
\end{equation}

Recall that $0<\theta<1$, $c>(1-\theta)^{-1}$, and
$\underline{\m}''=(1-\g+e^{-\frac{y}{2}})\underline{\m}$.
The Gaussian estimate gives
\begin{equation}
\frac{1}{2\theta(1+t)}
+ \frac{1}{\theta(1+t)} \sup_{y>0}\left\{
y
\frac{\underline{\m}'(y)}{\underline{\m}(y)}
-\frac{(1-\theta)y^2}{4\theta(1+t)}
\right\}
=
\left(\frac{1}{1-\theta}+o(1)\right)
\frac{\r^2}{(1+t)^2}.
\end{equation}
Indeed, the supremum above may be estimated as follows. \Cref{lem:riccati} gives
$\frac{\underline{\m}'}{\underline{\m}}\sim\sqrt{1-\g}\in \mathsf{RV}_0$.
Thus $y\mapsto y\frac{\underline{\m}'(y)}{\underline{\m}(y)}$
belongs to $\mathsf{RV}_1$ and remains bounded near zero.
By \Cref{thm:app-uniform} (ii) and \eqref{eq:slow-direct-scale},
for every fixed $R>0$,
\begin{equation}
\sup_{0<z\le R}\left|
\frac{(1+t)z}{\r(t)}
\frac{\underline{\m}'(z\r(t))}{\underline{\m}(z\r(t))}
-z
\right|\longrightarrow0.
\end{equation}
Moreover, $\frac{\underline{\m}'}{\underline{\m}}$ is decreasing,
so for $z\ge1$,
\begin{equation}
\frac{(1+t)z}{\r(t)}
\frac{\underline{\m}'(z\r(t))}{\underline{\m}(z\r(t))}
-\frac{(1-\theta)z^2}{4\theta}
\le
(1+o(1))z-\frac{(1-\theta)z^2}{4\theta}.
\end{equation}
Hence sufficiently large $z$ do not contribute to the supremum.
Changing variables $y=z\r(t)$ and passing to the limit
therefore gives the claimed equivalent, since
\begin{equation}
\sup_{z>0}\left\{
z-\frac{(1-\theta)z^2}{4\theta}
\right\}
=\frac{\theta}{1-\theta}.
\end{equation}

Moreover, the assumptions on the delay imply
\begin{equation}
\dot h=(A+o(1))\frac{\r^2}{(1+t)^2},
\qquad
\dot h^2=o\!\left(\frac{\r^2}{(1+t)^2}\right),
\qquad
\ddot h\le0,
\end{equation}
where $h=0$ when $A=0$.
Since $\max\{c-A,0\}+A=\max\{c,A\}\ge c$, it follows
from \eqref{eq:slowres} that
\begin{equation}
\begin{aligned}
&\frac{1}{\underline v}
\left(
\underline v_t-\underline v_{yy}
-(2-\dot h)\underline v_y
-\g\,\underline v+\underline v^2
\right)
\\
&\quad\le
-e^{-\frac{y}{2}}
+\left(\frac{1}{1-\theta}-c+o(1)\right)
\frac{\r^2}{(1+t)^2}
+\underline v
\le -e^{-\frac{y}{2}}+\underline v,
\end{aligned}
\end{equation}
uniformly for $y>0$, for sufficiently large $t$.

It remains to absorb the nonlinear term. Since $\dot h\to0$
and the temporal integral in the definition of $\underline v$
is nonnegative, we have, for large times,
\begin{equation}
\underline v\le
\eps e^{-3\frac{y}{4}}\underline{\m},
\qquad
\sup_{y\ge0}e^{-\frac{y}{4}}\underline{\m}<\infty,
\end{equation}
the latter bound following from the subexponential growth of
$\underline{\m}$. Choosing $\eps>0$ sufficiently small therefore
ensures $\underline v\le \frac12e^{-\frac{y}{2}}$, and hence
\begin{equation}
\underline v_t-\underline v_{yy}
-(2-\dot h)\underline v_y
-\g\,\underline v+\underline v^2
\le -\frac{e^{-\frac{y}{2}}}{2}\underline v\le0.
\end{equation}
Since $\underline v=0$ at $y=0$, the comparison principle yields
\begin{equation}
\underline v\le v,
\qquad\text{for all }t\ge t_0,\quad y\ge0.
\end{equation}

\medskip
\noindent {\bf \# Step 2: the supersolution.}
\medskip

Fix $0<p<1$. Direct differentiation gives
\begin{align}
\overline v_t
&=\overline v\left[
\dot h-\frac{3}{2(1+t)}
-p(1-\g)(\r(t))
+\frac{y^2}{8(1+t)^2}
\right],\notag\\
\overline v_y
&=\overline v\left[
\frac{1}{y}-1-\frac{y}{4(1+t)}
\right],\notag\\
\overline v_{yy}
&=\overline v\left[
1-\frac{2}{y}-\frac{3}{4(1+t)}
+\frac{y}{2(1+t)}
+\frac{y^2}{16(1+t)^2}
\right].
\end{align}
Since $\dot h\ge0$, Young's inequality yields
\begin{align}\label{eq:slowsuperres}
&\frac{1}{\overline v}
\left(
\overline v_t-\overline v_{yy}
-(2-\dot h)\overline v_y-\g\overline v
\right)\notag\\
&\quad=
1-\g(y)-p(1-\g)(\r(t))
-\frac{3}{4(1+t)}
+\frac{y^2}{16(1+t)^2}
+\frac{\dot h}{y}
-\frac{\dot h\,y}{4(1+t)}
\notag\\
&\quad\ge
1-\g(y)+\frac{y^2}{32(1+t)^2}
-p(1-\g)(\r(t))
-\frac{3}{4(1+t)}
-\frac{\dot h^2}{2}.
\end{align}

For $0<y\le8\r(t)$, monotonicity and slow variation give
\begin{equation}
1-\g(y)\ge1-\g(8\r(t))
=(1+o(1))(1-\g)(\r(t)).
\end{equation}
For $y\ge8\r(t)$, \eqref{eq:slow-direct-scale} gives
\begin{equation}
\frac{y^2}{32(1+t)^2}
\ge\frac{2\r(t)^2}{(1+t)^2}
=(2+o(1))(1-\g)(\r(t)).
\end{equation}
Moreover, the delay estimates from Step 1 and
\eqref{eq:slow-direct-scale} imply
\begin{equation}
\dot h^2+\frac{1}{1+t}
=o\left((1-\g)(\r(t))\right).
\end{equation}
Consequently, uniformly for $y>0$,
\begin{equation}
\overline v_t-\overline v_{yy}
-(2-\dot h)\overline v_y-\g\overline v
\ge
(1-p+o(1))(1-\g)(\r(t))\overline v
\ge0
\end{equation}
for sufficiently large $t$.
Thus $\overline v$ is a supersolution of the linear equation,
and also of the nonlinear equation.

Choose $t_0>0$ large enough for these inequalities to hold.
Boundary regularity gives $v(t_0,y)=O(y)$ as $y\to0$.
Since the initial datum is compactly supported, comparison
with the heat equation with growth rate $1$ also gives
\begin{equation}
v(t_0,y)\le
\exp\left[-\frac{y^2}{4t_0}+O(y)\right]
\qquad (y\to\infty).
\end{equation}
Since $\frac{1}{8(1+t_0)}<\frac{1}{4t_0}$,
taking $C$ sufficiently large ensures
$v(t_0,\cdot)\le\overline v(t_0,\cdot)$.
Both functions vanish at $y=0$, so comparison yields
\begin{equation}
v(t,y)\le\overline v(t,y),
\qquad t\ge t_0,\quad y\ge0.
\end{equation}

\end{proof}

\begin{proof}[{\bf Proof of \Cref{thm:main-slow} for $\alpha=0$}]
Karamata's integration theorem \cite[Theorem~1.5.11]{BinghamGoldieTeugels1989} (see also \Cref{app:regular-variation}) gives
\begin{equation}\label{eq:slowintegral}
 \int_{t_0}^t\frac{\r(s)^2}{(1+s)^2}\dd s
 \sim\frac{\r(t)^2}{1+t}.
\end{equation}
At any fixed $y>0$, \eqref{eq:slowsub} consequently yields
\begin{equation}\label{eq:slowLB}
 \liminf_{t\to\infty}\frac{1+t}{\r(t)^2}\ln v(t,y)
 \ge-\max\{c-A,0\}.
\end{equation}

For the upper bound, \eqref{eq:slowsuper} gives
\begin{equation}
\|v(t)\|_\infty
\lesssim
\frac{1}{(1+t)^{\frac{3}{2}}}
\exp\left[
h(t)-p\int_{t_0}^t(1-\g)(\r(s))\dd s
\right].
\end{equation}
By \eqref{eq:slow-direct-scale} and Karamata's theorem (see \Cref{thm:app-karamata}),
\begin{equation}
\int_{t_0}^t(1-\g)(\r(s))\dd s
\sim\frac{\r(t)^2}{1+t}.
\end{equation}
Hence
\begin{equation}
\limsup_{t\to\infty}
\frac{1+t}{\r(t)^2}\ln\|v(t)\|_\infty
\le A-p.
\end{equation}
Letting $p\uparrow1$ gives the upper exponent $A-1$. Combining the upper estimate with $v\le1$ yields
\begin{equation}
\limsup_{t\to\infty}\frac{1+t}{\r(t)^2}\ln v(t,y)
\le\min\{0,A-1\}.
\end{equation}
Let $\theta\downarrow0$ and choose $c>(1-\theta)^{-1}$ with $c\to1$. Together with the lower
bound this proves the claim.
\end{proof}

\section{Supercritical speeds: proof of 
\texorpdfstring{\Cref{thm:main-super}}{thm:main-super} by reduction to speed \texorpdfstring{$2$}{2}}
\label{sec:supercriticalspeed}

\begin{proof}[{\bf Proof of \Cref{thm:main-super}}]
Let $w$ solve the linear problem
\begin{equation}
 w_t=w_{yy}+(2-\dot h)w_y+\g w,\qquad w(t,0)=0,\qquad
 w(0,y)=e^{(\s-2)\frac{y}{2}}u_0(y).
\end{equation}
The weighted initial datum is still nonnegative, nontrivial and compactly
supported. Define
\begin{equation}\label{eq:supercritical-reduction}
 W(t,y)=
 \exp\!\left[\left(1-\frac{\s^2}{4}\right)t
 +\frac{\s-2}{2}\left(h(t)-y\right)\right]w(t,y).
\end{equation}
Direct differentiation gives
\begin{equation}
W_t=W_{yy}+(\s-\dot h)W_y+\g W, \qquad W(t,0)=0, \qquad W(0,y)=u_0(y).    
\end{equation}
Since $\g\le1$, comparison with a multiple of 
$\exp[(1-\frac{\s^2}{4})t+\frac{\s}{2}(h(t)-y)]$ yields
\begin{equation}
 \|W(t)\|_\infty\lesssim
 e^{(1-\frac{\s^2}{4})t+\frac{\s}{2} h(t)},\qquad
 \int_0^\infty\|W(t)\|_\infty\dd t<\infty,
\end{equation}
because $h=o(t)$ and $\s>2$. Consequently, $\|W(t)\|_\infty$ is time integrable and
\begin{equation}\label{eq:supercritical-linear-comparison}
 e^{-\int_0^t\|W(s)\|_\infty\dd s}W(t,y)
 \le v(t,y)\le W(t,y),\qquad v\asymp W.
\end{equation}
Indeed, $W$ is a nonlinear supersolution, and the lower bound comes from removing a time-integrable factor. Both agree with $u_0$ initially, and the integral bound makes the comparison constants independent of time.

For this linear Dirichlet problem at speed $2$, recast the preceding constructions in the following way:
\begin{itemize}
    \item[$\to$] For $0<\alpha<2$, remove the constraint $\vartheta \leq \underline{p} \, \Theta_\alpha$, which was only used to absorb the nonlinear term, then let $\vartheta$ tend towards $A$ in the linear residual.
    \item[$\to$] For $\alpha=0$, replace $\max(c-A,0)$ with $c-A$ in the linear subsolution.
    \item[$\to$] For $\alpha=2$, remove the factor $M(t)$ from the subsolution. 
\end{itemize}
These modifications give
\begin{equation}
\ln w(t,1)=h(t)-\Theta_\alpha\frac{\r(t)^2}{1+t} +o\left(\frac{\r(t)^2}{1+t}\right),\qquad 0\le\alpha<2,
\end{equation}
and, under \eqref{hyp:inverse-square-equiv}, \eqref{hyp:inverse-square-BV} and the derivative bounds on $h$,
\begin{equation}
w(t,1)\asymp\frac{e^{h(t)}}{\r(t)\m(\r(t))^2}.
\end{equation}
This concludes the proof of \Cref{thm:main-super}. 
\end{proof}

\section{Proofs of Theorems \texorpdfstring{\ref{thm:BLW1}}{thm:BLW1}, \texorpdfstring{\ref{thm:BLW2}}{thm:BLW2}, \texorpdfstring{\ref{thm:BLW3}}{thm:BLW3}, \texorpdfstring{\ref{thm:cauchy-subcritical}}{thm:cauchy-subcritical} and \texorpdfstring{\ref{thm:cauchy-no-pulling}}{thm:cauchy-no-pulling}}\label{sec:proofshift}

In this section, we provide the proofs of our main results on the problem \eqref{eq:mainshift}. We first prove \Cref{thm:BLW1,thm:BLW2,thm:BLW3}. In each of these proofs we treat successively the cases $\s=2$, $2<\s<\s_{\mathrm c}$ and $\s=\s_{\mathrm c}$. Finally, \Cref{thm:cauchy-subcritical,thm:cauchy-no-pulling} are proved in \Cref{sec:proof-remaining}.

\subsection{A technical lemma}\label{sec:proof-prelim}

We first extend the comparison results in \cite[Lemmas~B.1--B.3]{BouinLamWu2026} to other weighted profiles used below.

\begin{lemma}\label{lem:comparison}
Let $0<\lambda<\sqrt{1-a}$ and $c=\lambda+\frac{1-a}{\lambda}$. Choose a positive, nonincreasing, locally Lipschitz datum $\psi_0\le1-a$, constant sufficiently far to the left, with $|\psi_0'|\le k\psi_0$ for some $\lambda<k<\sqrt{1-a}$ and right tail $\psi_0(x)=W(x)e^{-\lambda x}$. Let $\psi$ solve
$\psi_t=\psi_{xx}+\psi(1-a-\psi)$ with $\psi(0,\cdot) = \psi_0$.

\medskip
\noindent (i) If $W\in\mathsf{RV}_q$ is locally absolutely continuous and
$|W'|\lesssim\frac{W}{x}$ for large $x$, then 
\begin{equation}
\lim_{L\to\infty}\limsup_{t\to\infty}\left(\sup_{x\le\xi(t)- L}|\psi(t,x)-(1-a)|+ \sup_{x\ge\xi(t)+L}\psi(t,x)\right)=0,
\end{equation}
with $\xi(t) = ct+\frac{1}{\lambda}\ln W(t)$. Moreover, for any $c < \underline{c} < \overline{c}$,
\begin{equation}\label{eq:n-weight-ahead}
\psi(t,x)\sim e^{-\lambda(x-ct)}W(x-2\lambda t),
\end{equation}
uniformly on $\underline{c} t< x < \overline{c}t$.

\medskip
\noindent (ii) Let $R\in\mathsf{RV}_\beta$, $0<\beta\le1$, satisfy $R=o(t)$ and $\frac{tR'}{R}\to\beta$. If $W(x)=\exp[-dR(\frac{x}{2\sqrt a})]$, with $d\in\mathbb R$, then, for every $\eps >0$,
\begin{equation}
\lim_{t\to\infty}\left[\sup_{x\le\xi(t)-\varepsilon R(t)}|\psi(t,x)-(1-a)|+\sup_{x\ge\xi(t)+\varepsilon R(t)}\psi(t,x)\right]=0,
\end{equation}
with
\begin{equation}
\xi(t) = ct-\frac{d}{\lambda}R\left(\frac{c-2\lambda}{2\sqrt a}t\right).
\end{equation}    
\end{lemma}
\begin{proof}
[{\bf Proof of \Cref{lem:comparison}}]
Let $w_t=w_{xx}+(1-a)w$ with $w(0,\cdot)=\psi_0$; then $|w_x|\le kw$. Choose $0<\delta<1$ with $(1+\delta)k^2<1-a$. For large $C$, take $f(z)=z-Cz^{1+\delta}$ and truncate it at its maximum. Compute
\begin{align}
(f(w))_t-(f(w))_{xx}-(1-a)f(w)+f(w)^2 \le-C\delta\left(1-a-(1+\delta)k^2\right)w^{1+\delta}+w^2
\le0.
\end{align}
The truncation at the maximum ensures that $f(w)$ is of class $\mathscr{C}^1$. On the constant part the same inequality follows from $0<f\le1-a$. By the comparison principle,
\begin{equation}\label{eq:n-linear-sandwich}
f(w)\le\psi\le\min\{1-a,w\}.
\end{equation}
The solution $w$ is explicit:
\begin{equation}\label{eq:n-weight-heat}
w(t,x)=e^{-\lambda(x-ct)}\int_{\mathbb R}\frac{e^{-\frac{(z-x+2\lambda t)^2}{4t}}}{\sqrt{4\pi t}}\,e^{\lambda z}\psi_0(z)\dd z.
\end{equation}
For (i), \Cref{thm:app-uniform} and \Cref{thm:app-potter} make the integral asymptotic to $W(x-2\lambda t)$, uniformly for $\frac{x}{t}$ in compact subsets of $(2\lambda,\infty)$. At $x=ct+\frac{1}{\lambda}\ln W(t)+y$, this gives $w(t,x)\to(c-2\lambda)^q e^{-\lambda y}$.

For (ii), the same integral yields
\begin{equation}\label{eq:power-linear-tail}
\ln w(t,x)=-\lambda(x-ct)
-dR\left(\frac{x-2\lambda t}{2\sqrt a}\right)+o(R(t))
\end{equation}
uniformly on those compact sets by a weak Laplace-type argument.

Standard logistic comparison behind the front then gives convergence to $1-a$; together with \eqref{eq:n-linear-sandwich}, this proves the claims.
\end{proof}

\medskip

When $\s=2$, the exponent $\lambda_\star$ was not defined in \Cref{sec:intro-problem}. In \Cref{sec:proof-BLW1,sec:proof-BLW2,sec:proof-BLW3}, in the case $\s=2$, we set $\lambda_\star=1-\sqrt a$, and let $\Phi_{1-a}$ be the decreasing homogeneous wave of speed $2$,
\begin{equation}\label{TW0}
2 \Phi_{1-a}'+\Phi_{1-a}''+\Phi_{1-a}(1-a-\Phi_{1-a})=0 \quad \text{ with } \lim_{-\infty}\Phi_{1-a}= 1-a,\quad \lim_{+\infty}\Phi_{1-a} = 0.
\end{equation}
We normalise the wave with $\Phi_{1-a}(z)\sim e^{-\lambda_\star z}$ as $z\to\infty$.

\subsection{Proof of \texorpdfstring{\Cref{thm:BLW1}}{thm:BLW1}}\label{sec:proof-BLW1}

\begin{proof}[{\bf Proof of \Cref{thm:BLW1}}]

We first assume that $h\equiv0$ or that $A>0$ and $h$ is eventually nondecreasing and concave. We remove this restriction at the end of the proof. We consider successively the cases $\s=2$, $2<\s<\s_{\mathrm c}$ and $\s=\s_{\mathrm c}$.

\medskip
\noindent {\bf \# The case $\s=2$}.

\medskip
\#\# Step 1. Lower bound.

\medskip 
\#\#\# Suppose first that $A\le\Theta_\alpha$. Comparison from a sufficiently large time and \Cref{thm:main-slow} give, for every $\delta>0$,
\begin{equation}
n(t,s(t)+1)\gtrsim_\delta
e^{-(\Theta_\alpha-A+\delta)\frac{\r(t)^2}{1+t}}.
\end{equation}
Fix $\varepsilon>0$ and set momentarily
\begin{equation}X(t)=2t-\left(\mathcal{C}_\alpha(A)+\frac{\varepsilon}{2}\right)\frac{\r(t)^2}{1+t}-L.\end{equation}
For $0<\sigma<1$, the function
$w :(t,x) \mapsto \sigma\Phi_{1-a}(x-X(t))$ satisfies
\begin{equation}\label{eq:n-speed2-subwave}
w_t-w_{xx}-w(\g(x-s(t))-w) \le \sigma(2-X')\Phi_{1-a}'-\sigma(1-\sigma)\Phi_{1-a}^2 \le0.
\end{equation}
Choosing $\delta<\frac{\lambda_\star\varepsilon}{2}$ gives $w(t,s(t)+1)\le n(t,s(t)+1)$ for large $t$. For fixed $\sigma<1$, $n(t_0,x)>\sigma(1-a)$ sufficiently far to the left when $t_0$ is large. Increasing $L$ then gives the initial ordering on $x\le s(t_0)+1$. Comparison on $x\le s(t)+1$, followed by $\sigma\uparrow1$, proves the lower bound.

\medskip
\#\#\# We now consider the case $A>\Theta_\alpha$. Choose
\begin{equation}
\Theta_\alpha<B<
\min\left\{A,\Theta_\alpha+\frac{\varepsilon}{2}\right\},
\qquad
X(t)=2t-\frac{B}{A}h(t)+1.
\end{equation}
The subsolutions of \Cref{prop:phase-barriers,prop:slow-barriers}, applied with delay $\frac{B}{A}h$, give $n(t,X(t))\ge c>0$ by monotonicity of $\g$. Translate $\Phi_{1-a}$ so that $\Phi_{1-a}(0)=b<\min\{c,1-a\}$. On $x\le X(t)$, set $w(t,x)=k(t)\Phi_{1-a}(x-X(t))$, where $k'=bk(1-k)$ and $k(t_0)>0$ is small. Since $\Phi_{1-a}\ge b$ there and $X'\le2$,
\begin{equation}\label{eq:n-speed2-logistic}
w_t-w_{xx}-w(\g(x-s(t))-w)\le k(1-k)\Phi_{1-a}(b-\Phi_{1-a})+k(2-X')\Phi_{1-a}' \le0.
\end{equation}
The initial and boundary values lie below those of $n$.

Since $k\to1$ and $X(t)=2t-B\frac{\r(t)^2}{1+t}+o\left(\frac{\r(t)^2}{1+t}\right)$, this proves the lower bound.

\medskip
\#\# Step 1'. Upper bound.

Fix $\lambda_\star<k<1$ and $0<p<1$. Set
\begin{equation}
    Z(t,y):= 
    \begin{cases}
e^{h(t)-y}F(t,y)^p
\exp\left[\frac{p}{2(1-p)}\int_{t_0}^t \dot{h}(v)^2\dd v\right] &\mathrm{if } \quad0<\alpha<2,\\[10pt]
\frac{y}{(1+t)^{\frac{3}{2}}}\exp\left[h(t)-y-p\int_{t_0}^t(1-\g)(\r(v))\dd v-\frac{y^2}{8(1+t)}\right]       
&\mathrm{if } \quad \alpha = 0.
    \end{cases} 
\end{equation}
Here $F$ is defined in \Cref{prop:phase-barriers} and the Gaussian profile when $\alpha = 0$ comes from \Cref{prop:slow-barriers}. 

By \Cref{prop:phase-barriers} and \Cref{prop:slow-barriers}, 
\begin{equation}
Z_t-Z_{yy}-\dot{s}(t)Z_y-\g(y)Z\ge0,\qquad y>0.
\end{equation}
The explicit formulas also give immediately
\begin{align}
\partial_t\ln Z(t,1)&=o(1),\qquad\ln Z(t,1)=\left(A-p\Theta_\alpha+o(1)\right)\frac{\r(t)^2}{1+t},\notag\\
Z(t,y)&\lesssim Z(t,1)e^{-ky},\qquad y>0.
\end{align}
For fixed $y>0$, the quotient $\frac{Z(t,y)}{Z(t,1)}$ tends to $e^{1-y}\left(\frac{\m(y)}{\m(1)}\right)^p$ when $\alpha>0$, and to $ye^{1-y}$ when $\alpha=0$. Both limits decay faster than $e^{-ky}$.

Choose $Y<0$ such that $\g(Y)<2k-k^2$. Then choose $b>1-Y$ large enough that
\begin{equation}
\lim_{t\to\infty}\frac{Z(t,Y+b)}{Z(t,1)} <e^{-k(Y+b)}.
\end{equation}
Define, for any $K>0$,
\begin{equation}
    V(t,y):= 
    \begin{cases}
K Z(t,1)e^{-k(y+b)} &\mathrm{if } \quad y\leq 1-b,\\
K\min\{Z(t,1)e^{-k(y+b)},Z(t,y+b)\},& \mathrm{if } \quad 1-b \leq y \leq Y, \\
KZ(t,y+b),& \mathrm{if } \quad y\ge Y.
    \end{cases} 
\end{equation}
Let us show that this function is continuous and is a supersolution.

\#\#\# On the left-hand region, for large $t$ and $y\le Y$,
\begin{align}
V_t-V_{yy}-\dot{s}(t)V_y-\g(y)V
&=Ke^{-k(y+b)}
\left[Z_t(t,1)+
\left(k\dot{s}(t)-k^2-\g(y)\right)Z(t,1)\right]
\ge0.
\end{align}

\#\#\# On the right-hand region, the function $KZ(t,y+b)$ is also a supersolution, since
\begin{equation}
\left(\partial_t-\partial_{yy}-\dot{s}(t)\partial_y-\g(y)\right)
Z(t,y+b)
\ge
\left(\g(y+b)-\g(y)\right)Z(t,y+b)\ge0.
\end{equation}

\#\#\# At the two ends of the overlap, we have
\begin{equation}
V(t,1-b)=Ke^{-k}Z(t,1)<KZ(t,1),
\qquad
KZ(t,Y+b)<KZ(t,1)e^{-k(Y+b)}
\end{equation}
for large $t$.

Choose $K$ large enough to dominate $n$ at a fixed large time. This is possible because the left branch diverges at $-\infty$, the right Gaussian decays more slowly than the Gaussian bound for $n$, and both branches are positive on compact intervals.

Comparison gives, uniformly in $x$,
\begin{align}
n(t,x)
&\lesssim Z(t,1)e^{-k(x-s(t))} =\exp\left[
-k(x-2t)+
\left((1-k)A-p\Theta_\alpha+o(1)\right)
\frac{\r(t)^2}{1+t}
\right].
\end{align}
Let $p\uparrow1$ and then let $k\downarrow\lambda_\star$ if $A<\Theta_\alpha$ or $k\uparrow1$ if $A\ge\Theta_\alpha$. This gives the upper bound with coefficient $\mathcal{C}_\alpha(A)$, and completes the proof in the case $\s=2$.

\medskip
\noindent {\bf \# The case $2<\s<\s_{\mathrm c}$}.
\medskip

For $d\in\mathbb R$, let $\psi$ solve the homogeneous equation with growth rate $1-a$. Choose its initial datum as in \Cref{lem:comparison}, with
\begin{equation}
\psi(0,2 \sqrt{a}x)
=\exp\left[- 2 \lambda_\star \sqrt{a}\,x
-d\frac{\r(x)^2}{1+x}\right]
\qquad\text{for large }x,
\end{equation}
and with $\psi_x(0,\cdot)\ge-(\lambda_\star+\eta)\psi(0,\cdot)$, where $\eta<\frac{\sqrt a}{4}$ and $\lambda_\star+\eta<\sqrt{1-a}$. Part~(ii) of \Cref{lem:comparison} gives the centering
\begin{equation}\label{eq:n-power-homogeneous}
c_\star t-
\frac{d\vartheta_\s^{\frac{2-\alpha}{2+\alpha}}}
{\lambda_\star}
\frac{\r(t)^2}{1+t}
+o\left(\frac{\r(t)^2}{1+t}\right).
\end{equation}

\medskip
{\#\# Step 1}. The lower bound.
Fix $0<\varepsilon<4\Theta_\alpha$ and take $d=\Theta_\alpha-\sqrt a A+\varepsilon$. Let $w$ solve
\begin{equation}
w_t=w_{xx}+(1-a)w,\qquad
w(0,\cdot)=\psi(0,\cdot).
\end{equation}
Since $\psi_t=\psi_{xx}+(1-a)\psi-\psi^2$, comparison gives $\psi\le w$. Thus, to obtain $\psi(t,s(t)+1)\le n(t,s(t)+1)$, it suffices to prove $w(t,s(t)+1)\le n(t,s(t)+1)$. Comparison with a Dirichlet solution, \Cref{thm:main-super}(i), and \eqref{eq:power-linear-tail} with $\lambda = \lambda_\star$ give
\begin{equation}
\ln\frac{w(t,s(t)+1)}{n(t,s(t)+1)}
\le
-\varepsilon\frac{\r(t)^2}{1+t}
+o\left(\frac{\r(t)^2}{1+t}\right).
\end{equation}
Up to decreasing the initial datum by a fixed multiplicative factor, the parabolic comparison principle places the corresponding homogeneous solution below $n$ for $x \leq s(t) +1$. Thus, the centering \eqref{eq:n-power-homogeneous} gives the lower bound.

\medskip
{\#\# Step 2}. The upper bound. Now take $d=\Theta_\alpha-\sqrt a A-\varepsilon$. Choose $Y<0$ such that $\int_{-\infty}^Y(\g(z)-(1-a))\dd z<\frac{\sqrt a}{2}$. For $y\le Y$, define $\overline m$ by
\begin{equation}
\overline m(y)=1-\frac{1}{\sqrt a}\int_{-\infty}^y
\left(1-e^{-\sqrt a(y-z)}\right)(\g(z)-(1-a))\overline m(z)\dd z.
\end{equation}
The right-hand side is a contraction on the closed set of functions in $\mathsf L^\infty(-\infty,Y)$ taking values in $[\frac{1}{2},1]$. Differentiation gives $\overline m'\le0$ and $\overline m''+\sqrt a\,\overline m'=(1-a-\g)\overline m$.
    
The function $K\overline{m}(y)\psi(t,s(t)+y)$ is a supersolution on $y<Y$ for large $K$ and $t$.

Define
\begin{equation}\label{eq:n-moving-overlap}
b(t)=2-Y+
\frac{2\varepsilon(2-\alpha)}{\sqrt a(2+\alpha)}
\int_{t_0}^t\frac{\r(v)^2}{(1+v)^2}\dd v
\sim\frac{2\varepsilon}{\sqrt a}
\frac{\r(t)^2}{1+t}.
\end{equation}
By \Cref{thm:app-karamata}, $b'\to0$.
Also, $b$ is increasing and concave, since
$\frac{\r(t)}{1+t}$ is nonincreasing by
\eqref{eq:Rmain} and \Cref{lem:riccati}.

Let $\overline v$ be the linear supersolution used in Step~1' of the case $\s=2$ above, constructed with delay $h+b$ and $(1-p)\Theta_\alpha=\frac{\varepsilon}{4}$.

Set
\begin{equation}\label{eq:n-power-right}
Z(t,y)=
e^{-\left(\frac{\s^2}{4}-1\right)t
+\left(\frac{\s}{2}-1\right)(h(t)-y)}
\overline v(t,y+b(t)).
\end{equation}
Direct differentiation therefore gives
\begin{equation}
Z_t-Z_{yy}-\dot{s}Z_y-\g(y)Z
\ge\left(\g(y+b(t))-\g(y)\right)Z\ge0.
\end{equation}
Since $b=o(\r)$ and $\ln\m(b+|Y|+1)=o\left(\frac{\r(t)^2}{1+t}\right)$, the explicit formula for $\overline v$ and
\eqref{eq:n-linear-sandwich} yield
\begin{equation}
\ln\frac{Z(t,y)}
{\overline{m}(y)\psi(t,s(t)+y)}
=
-\sqrt a\,y-\frac{3\varepsilon}{4}
\frac{\r(t)^2}{1+t}
+o\left(\frac{\r(t)^2}{1+t}\right)
\end{equation}
uniformly for $1-b(t)\le y\le Y$. This logarithm tends to $+\infty$ at $y=1-b(t)$ and to $-\infty$ at $y=Y$.

Define, for any $K>0$,
\begin{equation}
    V(t,y):= 
    \begin{cases}
K\overline{m}(y)\psi(t,s(t)+y) &\mathrm{if } \quad y\leq 1-b(t),\\[5pt]
K\min\{\overline{m}(y)\psi(t,s(t)+y),Z(t,y)\},& \mathrm{on } \quad 1-b(t) \leq y \leq Y, \\[5pt]
KZ(t,y),& \mathrm{on } \quad y\ge Y.
    \end{cases} 
\end{equation}
This function is continuous and is a supersolution. Thus, since
\begin{equation}
\sup_{y\ge Y}Z(t,y)
\le
\exp\left[
-\left(\frac{\s^2}{4}-1\right)t
+O\left(\frac{\r(t)^2}{1+t}\right)
\right]\longrightarrow0,
\end{equation}
the comparison principle and \eqref{eq:n-power-homogeneous} give the desired upper bound. This completes the proof in the case $2<\s<\s_{\mathrm c}$.

\medskip
\noindent {\bf \# The case $\s=\s_{\mathrm c}$.}

\medskip

\#\# Step 0: preliminaries. Let us consider, for any $D>0$,
\begin{equation}
S_D(t):=\sup_{\tau\ge1}
\left\{D\frac{\r(\tau)^2}{1+\tau}-\frac{a\tau^2}{t}\right\}.
\end{equation}
Observe that $S_D = D S_1(D \, \cdot)$. The function $\tau \mapsto \frac{\r(\tau)^2}{1+\tau}$ is in $\mathsf{RV}_{\frac{2-\alpha}{2+\alpha}}$, and thus $S_1$ is of regular variation of index $\frac{2-\alpha}{2+3\alpha}$. Indeed, let $\tau_t$ be a maximiser defining $S_1(t)$. Then $\tau_t\to\infty$ as $t\to\infty$. The first-order condition gives 
\begin{equation}
    \frac{2 \r(\tau_t) \r'(\tau_t) (1+\tau_t) - \r(\tau_t)^2}{(1+\tau_t)^2} = \frac{2a}{t} \tau_t. 
\end{equation}
This, together with \eqref{eq:RD}, gives
\begin{equation}
\frac{\tau_t^2(1+\tau_t)}{\r(\tau_t)^2}
\sim \frac{2-\alpha}{2a(2+\alpha)}\,t.
\end{equation}
By \Cref{thm:app-inversion}, $\tau_t \in \mathsf{RV}_{\frac{2+\alpha}{2+3\alpha}}$. 
Thus, 
\begin{equation}
  S_1(t) = \frac{\r(\tau_t)^2}{1+\tau_t }-\frac{a\tau_t^2}{t} = \frac{a\tau_t^2}{t} \left(\frac{t \, \r(\tau_t)^2}{a\tau_t^2(1+\tau_t)} -1\right) \sim \frac{a\tau_t^2}{t} \left( \frac{2(2+\alpha)}{2-\alpha} - 1\right)  
\end{equation}
is an element of $\mathsf{RV}_{\frac{2-\alpha}{2+3\alpha}}$. Consequently, 
\begin{equation}\label{eq:n-critical-advance-scaling}
\frac{S_D(t)}{S_1(t)}
\longrightarrow D^{\frac{2(2+\alpha)}{2+3\alpha}},
\qquad
\ln t=o(S_D(t)),
\qquad
S_D(t)=o\left(\frac{\r(t)^2}{1+t}\right).
\end{equation}
The latter comes from the fact that
\begin{equation}
\frac{\tau_t}{t}\sim\frac{2-\alpha}{2a(2+\alpha)} \cdot \frac{1}{\tau_t}\frac{\r(\tau_t)^2}{1+\tau_t}\longrightarrow0,
\end{equation}
by \eqref{eq:Rasym} in \Cref{lem:scale}. Potter bounds imply $\frac{\r(\tau_t)^2}{1+\tau_t} =o\left(\frac{\r(t)^2}{1+t}\right)$. Together with $S_1(t)\sim \frac{2+3\alpha}{2(2+\alpha)}\frac{\r(\tau_t)^2}{1+\tau_t}$, this proves
$S_1(t)=o\left(\frac{\r(t)^2}{1+t}\right)$, including when $\alpha=0$.

For $D>0$, let $\psi_D$ solve the homogeneous equation with
growth rate $1-a$:
\begin{equation}\psi_t=\psi_{xx}+\psi(1-a-\psi).\end{equation} Choose its initial datum positive,
nonincreasing, below $1-a$, constant sufficiently far to the left,
and such that, for large $x$,
\begin{equation}\label{tail-1}
\psi_D(0,2 \sqrt{a}x)
=\exp\left[- 2\lambda_\star \sqrt{a}\,x
+D\frac{\r(x)^2}{1+x}\right].
\end{equation}
We may also impose
$\partial_x\psi_D(0,x)\ge-(\lambda_\star+\eta)\psi_D(0,x)$,
with $0<\eta<\frac{\sqrt a}{4}$.
This inequality is preserved by the equation.

Let us show that every level set of $\psi_D$ is located at
\begin{equation}
c_\star t+\frac{S_D(t)}{\lambda_\star}+o(S_D(t)).
\end{equation}

Write $\psi_{D,0}:=\psi_D(0,\cdot)$.
To apply \Cref{thm:app-bramson-infinite}, we define 
\begin{equation}
\mathcal{K}(t,z):=\int_0^\infty y e^{\lambda_\star y}\psi_{D,0}(y)
\exp\left(-\frac{(y-z)^2}{4t}\right)\dd y.
\end{equation}
We claim that for any $C>0$,
\begin{equation}\label{K-est}
\ln \mathcal{K}(t,z)=S_D(t)+o(S_D(t)),
\quad \text{ uniformly for } |z|\le C S_D(t).
\end{equation}

Fix $C>0$ and $D>0$. To ease reading, set
\begin{equation}
R(t):=\frac{\r(t)^2}{1+t},\quad \beta:=\frac{2-\alpha}{2+\alpha}\in(0,1],\quad \Lambda:=1-\frac{\beta}{2}>0.
\end{equation}
Recall that
\begin{equation}
R\in\mathsf{RV}_\beta,\quad R(t)=o(t), \quad \frac{tR'(t)}{R(t)}\to\beta.
\end{equation}
Let $\tau_t$ be a maximiser defining $S_D(t)$. Also, recall that
\begin{align}\label{asymp1029}
  \tau_t \to \infty, \quad \frac{\tau_t}{t}\to0,\quad \frac{a \tau_t^2}{t D R(\tau_t)}\to \frac{\beta}{2}.  
\end{align}
Moreover, since $\tau_t$ is a maximiser, we have
\begin{align}\label{asymp1029b}
\frac{S_D(t)}{D R(\tau_t)}=1-\frac{a\tau_t^2}{D R(\tau_t)t }
\to\Lambda,\quad 
\frac{D R(\tau_t)}{t}
\sim\frac{2a}{\beta}
\left(\frac{\tau_t}{t}\right)^2
\to0.
\end{align}

Choose $\delta\in(0,\min\{\beta, 2-\beta\})$ and fix $K>1$. By Potter's bound, we can choose $L_0\gg1$ such that
\begin{align}\label{potter-bd1}
  \frac{R(\tau_t \zeta)}{R(\tau_t)}\leq K\max\{\zeta^{\beta-\delta},\zeta^{\beta+\delta}\}\quad \text{ for all } \min\{\tau_t,\tau_t \zeta\}\geq L_0.  
\end{align}
Thanks to \eqref{tail-1}, we may assume that 
\begin{align}
e^{\lambda_\star y}\psi_{D,0}(y)=e^{DR\left(\frac{y}{2\sqrt{a}}\right)}\quad \text{ for all $y\geq Y_0:=2\sqrt{a} L_0$},
\end{align}
where we may increase $L_0$ if necessary.

Write $\mathcal{K}$ as 
\begin{align}\label{K-form}
\mathcal{K}(t,z)=\mathcal{K}_{{\rm bdd}}(t,z)+\int_{Y_0}^{\infty} y\exp\left[
DR\left(\frac{y}{2\sqrt a}\right)-\frac{(y-z)^2}{4t}
\right] \dd y,
\end{align}
where 
\begin{equation}
\mathcal{K}_{{\rm bdd}}:=\int_{0}^{Y_0} y
e^{\lambda_{\star} y}\psi_{D,0}(y)
e^{-\frac{(y-z)^2}{4t}} \dd y.
\end{equation}
Clearly, we have
\begin{equation}\label{K-C0bound}
 0\leq \mathcal{K}_{{\rm bdd}}\leq C_0:=\int_{0}^{Y_0} y
e^{\lambda_{\star} y}\psi_{D,0}(y) \dd y,   
\end{equation}
where $C_0$ is independent of $t>0$ and $z\in\R$.

We now estimate the second integral in \eqref{K-form}. For this, we introduce $\zeta:= \frac{y}{2\sqrt{a} \tau_t}$. Then \eqref{K-form} becomes 
\begin{align}\label{K-form2}
 \mathcal{K}(t,z)=\mathcal{K}_{{\rm bdd}}(t,z)+4a \tau_t^2
\int_{\frac{L_0}{\tau_t}}^{\infty} \zeta 
e^{D R(\tau_t) F_t(\zeta,z)}\dd \zeta,   
\end{align}
where 
\begin{equation}
F_t(\zeta,z):=\frac{R(\tau_t \zeta)}{R(\tau_t)}-\mathcal{A}_t \zeta^2 +\mathcal{B}_t(z) \zeta -\mathcal{C}_t(z)
\end{equation}
and 
\begin{equation}
\mathcal{A}_t:=\frac{a \tau_t^2}{t D R(\tau_t)},\quad \mathcal{B}_t(z):= \frac{\sqrt{a} z \tau_t}{t D R(\tau_t)},\quad \mathcal{C}_t(z):=\frac{z^2}{4t D R(\tau_t)}\geq 0.
\end{equation}
Using \eqref{asymp1029} and \eqref{asymp1029b}, we have
\begin{align}\label{asymp1029-2}
\mathcal{A}_t\to \frac{\beta}{2},\quad 
\sup_{|z|\leq CS_D(t)}|\mathcal{B}_t(z)|\lesssim  \frac{S_D(t)}{R(\tau_t)}\frac{\tau_t}{t}\to 0,\quad  \sup_{|z|\leq CS_D(t)}\mathcal{C}_t(z)\lesssim  \left(\frac{S_D(t)}{R(\tau_t)}\right)^2\frac{ R(\tau_t)}{t}\to 0.
\end{align}
Due to \eqref{asymp1029-2}, we obtain
\begin{equation}\label{K-local-unif}
\sup_{\substack{\eta_1\le \zeta\le \eta_2\\|z|\le CS_D(t)}}
|F_t(\zeta,z)-F_{\infty}(\zeta)|\to0
\quad \text{ for any fixed } 0<\eta_1< \eta_2<\infty,
\end{equation}
where 
\begin{align}\label{F-infty}
  F_{\infty}(\zeta)=\zeta^\beta-\frac{\beta}{2}\zeta^2\leq \Lambda.  
\end{align}
Note that $F_{\infty}$ attains its unique maximum at $\zeta=1$ with $F_{\infty}(1)=\Lambda$.

Next, we estimate the second term in \eqref{K-form2} by dividing $\zeta$ into three regimes.

\medskip
\noindent\textbf{1. Small $\zeta$.} Take $\eta_1\in(0,1)$ sufficiently small so that $K \eta_1^{\beta-\delta}\leq \frac{\Lambda}{4}$. Then, for sufficiently large $t$, we have $\frac{L_0}{\tau_t}<\eta_1$ and $\eta_1\sup_{|z|\leq CS_D(t)}|\mathcal{B}_t(z)|\leq \frac{\Lambda}{4}$. Therefore, for $\zeta\in\left[\frac{L_0}{\tau_t}, \eta_1\right]$, by Potter's bound and $-\mathcal{A}_t\zeta^2-\mathcal{C}_t(z)\leq 0$, we have 
\begin{equation}
F_t(\zeta,z)\leq K\zeta^{\beta-\delta}+|\mathcal{B}_t(z)|\zeta \leq \frac{\Lambda}{2}.
\end{equation}
It follows that
\begin{align}\label{K-small}
  \int_{\frac{L_0}{\tau_t}}^{\eta_1} \zeta 
e^{D R(\tau_t) F_t(\zeta,z)}\dd \zeta\leq   \frac{\eta_1^2}{2}e^{\Lambda D \frac{R(\tau_t)}{2}}\quad \text{ uniformly for } |z|\leq CS_D(t).
\end{align}

\medskip
\noindent\textbf{2. Large $\zeta$.} Thanks to \eqref{asymp1029-2}, for all large $t$, 
\begin{equation}
\mathcal{A}_t\geq \frac{\beta}{4},\quad \sup_{|z|\leq CS_D(t)}|\mathcal{B}_t(z)|\leq 1.
\end{equation} 
Therefore, for $\zeta\geq 1$, Potter's bound gives 
\begin{equation}
F_t(\zeta,z)\leq K\zeta^{\beta+\delta}
-\frac{\beta }{4}\zeta^2+\zeta.
\end{equation}
Since $\beta+\delta<2$, we may choose $\eta_2\gg1$ such that $K\zeta^{\beta+\delta}+\zeta\leq \beta \frac{\zeta^2}{8}$ for $\zeta\geq \eta_2$. Hence, we have
\begin{align}\label{K-large}
\int_{\eta_2}^{\infty} \zeta e^{D R(\tau_t) F_t(\zeta, z)} \dd \zeta \leq   \int_{\eta_2}^{\infty} \zeta e^{-\beta D R(\tau_t) \frac{\zeta^2}{8}} \dd \zeta =\frac{4}{\beta D R(\tau_t)}e^{-\beta D R(\tau_t) \frac{\eta_2^2}{8}}.  
\end{align}

\medskip
\noindent\textbf{3. Middle $\zeta$.} We fix any $\epsilon\in(0,\frac{\Lambda}{4})$ and fix the above $\eta_i$ $(i=1,2)$ independent of $t$ and $z$. Using \eqref{K-local-unif} and \eqref{F-infty}, for all large $t$, $F_t(\zeta,z)\leq \Lambda +\epsilon$ for $\zeta\in[\eta_1,\eta_2]$ and $|z|\leq CS_D(t)$. It follows that
\begin{align}\label{K-middle}
\int_{\eta_1}^{\eta_2} \zeta e^{D R(\tau_t) F_t(\zeta, z)} \dd \zeta \leq \frac{\eta_2^2-\eta_1^2}{2}e^{D R(\tau_t)(\Lambda+\epsilon)}.
\end{align}
On the other hand, to get a lower bound, we may choose $\rho>0$ sufficiently small such that for all sufficiently large $t$,
\begin{equation}
[1-\rho,1+\rho]\subset (\eta_1,\eta_2),\quad F_t(\zeta,z)\ge\Lambda-\epsilon
\quad\text{for }|\zeta-1|\le\rho
\text{ and }|z|\le CS_D(t),
\end{equation}
by \eqref{K-local-unif}. This implies that
\begin{align}\label{K-middle2}
\int_{\eta_1}^{\eta_2} \zeta e^{D R(\tau_t) F_t(\zeta, z)} \dd \zeta \geq \int_{1-\rho}^{1+\rho} \zeta e^{D R(\tau_t) F_t(\zeta, z)} \dd \zeta \geq \int_{1-\rho}^{1+\rho} \zeta e^{D R(\tau_t)(\Lambda-\epsilon)}\dd \zeta =2\rho e^{D R(\tau_t) (\Lambda-\epsilon)}.
\end{align}

Combining \eqref{K-C0bound}, \eqref{K-small}, \eqref{K-large}, \eqref{K-middle} and \eqref{K-middle2}, we obtain
\begin{equation}
\tau_t^2 e^{D R(\tau_t)(\Lambda-\epsilon)} \lesssim \mathcal{K}(t,z)\leq C_0 +4a \tau_t^2\left(\frac{\eta_1^2}{2}e^{\Lambda D \frac{R(\tau_t)}{2}}+\frac{\eta_2^2-\eta_1^2}{2} e^{D R(\tau_t)(\Lambda+\epsilon)} +\frac{4}{\beta D R(\tau_t)}e^{-\beta D R(\tau_t) \frac{\eta_2^2}{8}}\right).
\end{equation}
Since $D R(\tau_t)\to \infty$ and $\tau_t\to\infty$, there exist two constants $c_1^{\epsilon}>0$ and $c_2^{\epsilon}>0$, independent of $t$ and $z$, such that 
\begin{equation}
c_1^{\epsilon} \tau_t^2 e^{D R(\tau_t)(\Lambda-\epsilon)}\leq \mathcal{K}(t,z)\leq c_2^{\epsilon} \tau_t^2 e^{D R(\tau_t)(\Lambda+\epsilon)},\quad \text{ for } t\gg1,\quad |z|\leq CS_D(t).
\end{equation}
Using $\ln \tau_t= o(R(\tau_t))$, we obtain
\begin{equation}
\limsup_{t\to\infty}\sup_{|z|\le CS_D(t)} \left|\frac{\ln\mathcal{K}(t,z)}{D R(\tau_t)}-\Lambda \right|\leq\epsilon.
\end{equation}
Since $\epsilon\in(0,\frac{\Lambda}{4})$ is arbitrary, it follows that
\begin{equation}
\sup_{|z|\le CS_D(t)}\left|\frac{\ln\mathcal{K}(t,z)}{D R(\tau_t)}-\Lambda\right| \to0.
\end{equation}
Finally, since $\frac{S_D(t)}{D R(\tau_t)}\to\Lambda>0$, we further have
\begin{align}
\sup_{|z|\le CS_D(t)} \frac{|\ln\mathcal K(t,z)-S_D(t)|}{S_D(t)} \leq\frac{D R(\tau_t)}{S_D(t)}\left[\sup_{|z|\leq CS_D(t)}\left|\frac{\ln\mathcal K(t,z)}{D R(\tau_t)}-\Lambda\right| +\left|\frac{S_D(t)}{D R(\tau_t)}-\Lambda\right|\right]\to0.
\end{align}
This proves \eqref{K-est}.

We now apply \Cref{thm:app-bramson-infinite}. Clearly, its tail assumptions hold. Furthermore,
\begin{equation}
\int_0^\infty y e^{\lambda_\star y}\psi_{D,0}(y)\dd y=\infty.
\end{equation}
Set $\xi_D^0(t):= c_\star t+\frac{S_D(t)}{\lambda_\star}$. Since $S_D(t)=o(t)$, we have $\frac{\xi_D^0(t)}{t}\to c_\star$. Set $z_D^0(t):=\frac{S_D(t)}{\lambda_\star}$. Then we have 
\begin{equation}
\xi_D^1(t)-\xi_D^0(t)=\frac{1}{\lambda_\star} \left[-\lambda_\star z_D^0(t) -\frac32\ln t+\ln \mathcal{K}(t,z_D^0(t)) +O(1)\right].
\end{equation}
By \eqref{K-est} and $\ln t =o(S_D(t))$, we obtain $\xi_D^1(t)-\xi_D^0(t)=o(S_D(t))$. By  \Cref{thm:app-bramson-infinite}, 
\begin{equation}
|\xi_D(t)-\xi_D^0(t)| \le \frac{|\xi_D^1(t)-\xi_D^0(t)|}{1-\varepsilon(t)} =o(S_D(t)),
\end{equation}
where $\varepsilon(t)\to0$ and $\xi_D(t):=\lim_{j\to\infty}\xi^j_D(t)$. Consequently,
\begin{equation}
\xi_D(t)=c_\star t+\frac{S_D(t)}{\lambda_\star}
+o(S_D(t)).
\end{equation}
Moreover, the convergence result to the wave profile in \Cref{thm:app-bramson-infinite} gives 
\begin{equation}
\xi_{\kappa}^{\psi_D}(t)=\xi_D(t)+O(1)=
    c_\star t + \frac{S_D(t)}{\lambda_\star}+o(S_D(t)),\quad 0<\kappa<1-a,
\end{equation}
where we used $S_D(t)\to\infty$.

Let us show that, for every $C>0$, uniformly for $|y|\le C\frac{\r(t)^2}{1+t}$,
\begin{equation} \label{eq:n-critical-homogeneous-trace}
\ln\psi_D(t,s(t)+y) =-\left(\frac{\s_{\mathrm c}^2}{4}-1\right)t +\lambda_\star\left(h(t)-y\right) +D\frac{\r(t)^2}{1+t} +o\left(\frac{\r(t)^2}{1+t}\right).
\end{equation}

For this, let $w$ solve $w_t=w_{xx}+(1-a)w$ with the same initial datum as $\psi_D$. Fix $c_\star<c<\s_{\mathrm c}$, and let $z$ solve this linear equation on $x>ct$, with zero boundary value and initial datum equal to that of $w$ on $x>0$. Since the initial tail is bounded by $C_\delta e^{-(\lambda_\star-\delta)x}$, choosing $\delta>0$ small gives
\begin{equation}
\sup_{x\ge ct}w(t,x)\lesssim e^{-\eta t}
\end{equation}
for some $\eta>0$. Set
\begin{equation}
A(t)=\exp\left(-\int_0^t\sup_{x\ge cs}z(s,x)\dd s\right).
\end{equation}
Then $\inf_{t\ge0}A(t)>0$, and direct substitution and comparison give
\begin{equation}
A(t)z(t,x)\le\psi_D(t,x)\le w(t,x),\qquad x\ge ct.
\end{equation}
The moving Dirichlet heat kernel gives, for $x>ct$,
\begin{equation}
z(t,x)=\frac{e^{(1-a)t}}{\sqrt{4\pi t}} \int_0^\infty e^{-\frac{(x-y)^2}{4t}} \left(1-e^{-\frac{(x-ct)y}{t}}\right) \psi_D(0,y)\dd y.
\end{equation}
At the points under consideration, the Gaussian integral is concentrated at $\frac{y}{t}\to\s_{\mathrm c}-2\lambda_\star=2\sqrt a$, whereas $\frac{x-ct}{t}\to\s_{\mathrm c}-c>0$. The reflected term and the contribution of the negative half-line to $w$ are therefore exponentially smaller. Hence $\frac{z(t,x)}{w(t,x)}\to1$, uniformly in the stated range, and $\inf_{t\ge0}A(t)>0$ gives the claimed trace estimate.
\qquad
\medskip

\#\# Step 1: bounds on $n$. By \Cref{thm:main-super}(i) and the comparison principle with the
Dirichlet problem,
\begin{equation}
\ln\frac{\psi_D
(t,s(t)+1)}{n(t,s(t)+1)}
\le
\left(D-\sqrt a A+\Theta_\alpha+o(1)\right)
\frac{\r(t)^2}{1+t}.
\end{equation}
Consequently, if $0<D<\sqrt a A-\Theta_\alpha$, the previous estimates of $\psi_D$ resulting from \Cref{thm:app-bramson-infinite} give the correct lower bound for the level-set position. 

For the upper bound, choose $D>0$ such that $0<\varepsilon:=D-\sqrt a\,A+\Theta_\alpha<4\Theta_\alpha$. Observe that 
\begin{equation}
\frac{\dot{s}}{2}+\frac{\partial_x\psi_D}{\psi_D} \ge\sqrt a-\eta-\frac{\dot{h}}{2} >\frac{\sqrt a}{2},
\end{equation}
at least for large times. Reuse the supersolution $Z$ from \eqref{eq:n-moving-overlap} and \eqref{eq:n-power-right}, with this value of $\varepsilon$. Using \eqref{eq:n-critical-homogeneous-trace} in their proof gives
\begin{equation}
\ln\frac{Z(t,y)}{\overline{m}(y)\psi_D(t,s(t)+y)}=-\sqrt a\,y-\frac{3\varepsilon}{4}\frac{\r(t)^2}{1+t}+o\left(\frac{\r(t)^2}{1+t}\right)
\end{equation}
uniformly on $1-b(t)\le y\le Y$. Since $b(t)\sim\frac{2\varepsilon}{\sqrt a} \frac{\r(t)^2}{1+t}$, this logarithm tends to $+\infty$ at $y=1-b(t)$ and to $-\infty$ at $y=Y$. The same construction with the minimum as before therefore gives a global supersolution again. This provides the upper front estimate for $n$.

\medskip
{\#\# Step 2}. The three regimes.

\medskip

\quad\#\#\# If $\sqrt a A>\Theta_\alpha$, let $D\to\sqrt a A-\Theta_\alpha$ from below and above. The comparisons and \eqref{eq:n-critical-advance-scaling} give
\begin{equation}
\xi_\kappa(t) =c_\star t+\frac{S_{\sqrt a A-\Theta_\alpha}(t)}{\lambda_\star} +o\left(S_{\sqrt a A-\Theta_\alpha}(t)\right).
\end{equation}
The last term can be replaced by $o\left(S_{1}(t)\right)$ without changing the precision  by \eqref{eq:n-critical-advance-scaling}.

\medskip

\quad\#\#\# If $\sqrt a A<\Theta_\alpha$, use instead a homogeneous solution $\psi$ whose initial datum is chosen as that of $\psi_D$, but equal to $x^{-3}e^{-\lambda_\star x}$ for large $x$. Its trace satisfies \eqref{eq:n-critical-homogeneous-trace} with $D=0$. Indeed, at $x=s(t)+y$ the Gaussian is centred at $x-2\lambda_\star t\sim2\sqrt a\,t$ uniformly in the stated range. The weight $z^{-3}$ therefore contributes $(2\sqrt a\,t)^{-3}(1+o(1))$, whose logarithm is $o\left(\frac{\r(t)^2}{1+t}\right)$. The preceding upper construction applies with $\varepsilon=\Theta_\alpha-\sqrt a A$. Since $ye^{\lambda_\star y}\psi(0,y)=y^{-2}$ for large $y$, the weighted first moment is finite and \Cref{thm:app-bramson-finite} gives its front position $c_\star t-\frac{3}{2\lambda_\star}\ln(1+t)+O(1)$. The matching lower bound follows from $\g\ge1-a$. Hence
\begin{equation}
\xi_\kappa(t)=c_\star t-\frac{3}{2\lambda_\star}\ln(1+t)+O(1).
\end{equation}

\quad\#\#\# If $\sqrt a A=\Theta_\alpha$, fix $\eps>0$ and set $\theta:= \frac{2-\alpha}{2+3\alpha}>0$. Since $S_1\in\mathsf{RV}_{\theta}$, we have $\ln(1+t)=o(S_1(t))$. 

To apply the comparison principle from $t=0$, due to the eventual positivity of $h$, we may choose a smooth, nondecreasing function $\chi:[0,\infty)\to [0,1]$ such that $\chi=0$ near zero, $\chi=1$ for all sufficiently large $t$, and $\chi h\ge0$ for all $t\geq0$. For $0<\mu<1$, define 
\begin{equation}
h_{\pm}^{\mu}(t):=h(t)\pm \mu \chi(t) h(t).
\end{equation}
It follows that 
\begin{equation}
h_{-}^{\mu}(t)\leq h(t)\leq h_{+}^{\mu}(t),\quad h_{\pm}^{\mu}\sim (1\pm \mu )A\frac{\r(t)^2}{1+t}
\end{equation}

Let $n_{\pm}^{\mu}$ be the solution associated with $h_{\pm}^{\mu}$ with initial data $n_{\pm}^{\mu}(0,x)=n_0(x)$. By the monotonicity of $\g$ and the comparison principle, we have $n_{-}^{\mu}\leq n\leq n_{+}^{\mu}$.

On the other hand, since 
\begin{equation}
(1-\mu)A< \frac{\Theta_\alpha}{\sqrt{a}}< (1+\mu)A,
\end{equation}
the two preceding cases apply.

Since $\ln(1+t)=o(S_1(t))$, $n_{-}^{\mu}$ satisfies 
\begin{equation}\label{eq:cp1}
\limsup_{t\to\infty}\sup_{x\leq c_\star t-\eps S_1(t)} |n_{-}^{\mu}(t,x)-(1-a)|=0.
\end{equation}
On the other hand, for $n_{+}^{\mu}$, using $S_D(t)=D S_1(Dt)$ and regular variation, we obtain
\begin{equation}
\frac{S_{\mu\Theta_\alpha}(t)}{S_1(t)}\to (\mu\Theta_\alpha)^{1+\theta}.
\end{equation}
Choose $\mu>0$ small enough such that $\frac{(\mu\Theta_\alpha)^{1+\theta}}{\lambda_{\star}}<\frac{\varepsilon}{4}$. Then, for all large $t$, we have 
\begin{equation}
0\leq \left(c_\star t +\frac{1}{\lambda_\star}S_{\mu \Theta_\alpha}(t)\right) -c_\star t\leq \frac{\varepsilon}{2}S_1(t).
\end{equation}
In particular,
\begin{equation}
c_\star t-\eps S_1(t) \le \left(c_\star t +\frac{1}{\lambda_\star}S_{\mu \Theta_\alpha}(t)\right)-\frac{\eps}{4}S_1(t), \quad c_\star t+\eps S_1(t) \ge \left(c_\star t +\frac{1}{\lambda_\star}S_{\mu \Theta_\alpha}(t)\right)+\frac{\eps}{4}S_1(t).
\end{equation}
This implies that 
\begin{equation}\label{eq:cp2}
\limsup_{t\to\infty}\left( \sup_{x\leq c_{\star} t-\eps S_1(t)} |n_{+}^{\mu}(t,x)-(1-a)|+\sup_{x\geq c_\star t+\eps S_1(t)} n_{+}^{\mu}(t,x)\right)=0.
\end{equation}
Combining \eqref{eq:cp1}, \eqref{eq:cp2} and $n_{-}^{\mu}\leq n\leq n_{+}^{\mu}$, we obtain
\begin{equation}\label{eq:n-tightness2}
\limsup_{t\to\infty}\left( \sup_{x\leq c_{\star} t-\eps S_1(t)} |n(t,x)-(1-a)|+\sup_{x\geq c_\star t+\eps S_1(t)} n(t,x)\right)=0.
\end{equation} 
Since $\eps$ is arbitrary, we have, for any $\kappa\in(0,1-a)$, $\xi_{\kappa}=c_{\star} t+o(S_1(t))$. This completes the proof in the case $\s=\s_{\mathrm c}$.  

\medskip
\noindent{\bf \# General delays.}
\medskip

 We now remove the restriction on $h$ made at the start of the proof. As in \eqref{eq:n-moving-overlap},
\begin{equation}
\frac{2-\alpha}{2+\alpha}\int_0^t
\left(\frac{\r(\tau)}{1+\tau}\right)^2\dd\tau
\sim\frac{\r(t)^2}{1+t}.
\end{equation}
The left-hand side is increasing and concave. Its multiples by
$A-\eps$ and $A+\eps$ bound $h$ for large $t$. Joining them to $h$
by a smooth cutoff where this ordering holds gives ordered delays
for all $t$. Monotonicity of $\g$ orders the corresponding solutions.

If $A>0$, take $0<\eps<A$ and apply the preceding estimates to both delays. For $\s<\s_{\mathrm c}$, let $\eps\downarrow0$ by continuity of the coefficients in \eqref{eq:xi-asymptotics}. At $\s=\s_{\mathrm c}$, both bounds have the same Bramson centering below threshold for small $\eps$. Above threshold, let $\eps\downarrow0$ using
\eqref{eq:n-critical-advance-scaling}. At equality, the same limit
with $D=\sqrt a\,\eps$ and $\ln t=o(S_1(t))$ gives the conclusion.

If $A=0$, the upper comparison still applies. At $\s=\s_{\mathrm c}$, the homogeneous equation with growth rate $1-a$ gives the matching lower bound. For $2\le\s<\s_{\mathrm c}$, set $d=d(t)=1+\max_{0\le\tau\le t}|h(\tau)|$. By \eqref{eq:RD}, $d=o(\frac{\r(t)^2}{1+t})$ and hence $d=o(t)$. Let $v$ solve \eqref{eq:not} with zero delay and a fixed nonzero datum $0\le v_0\le\mathbf 1_{[1,2]}$. Since $n_t-n_{xx}\ge-an$ and $n_0$ is bounded below by a positive constant on a left half-line, the heat kernel gives $n(d,(\s+1)d+y)\ge e^{-Cd}$ for $1\le y\le2$. As $h(\tau)\ge-d$ for $d\le\tau\le t$, comparison with $e^{-Cd}v(\tau-d,x-\s\tau-d)$ on $x>\s\tau+d$ and \Cref{thm:main-slow,thm:main-super} give
\begin{align}
\ln n(t,\s t+d+1)
&\ge -Cd+\ln v(t-d,1)\\
&\ge \left(1-\frac{\s^2}{4}\right)t
-(\Theta_\alpha+o(1))\frac{\r(t)^2}{1+t}.
\end{align}
The logarithms of the zero-delay lower barriers at $\s t+1$ lie below
this bound by a positive multiple of $\eps\frac{\r(t)^2}{1+t}$.
Since the barriers decrease in $x$, they lie below $n$ at
$\s t+d(t)+1$. Their subsolution inequalities use only $\g\ge1-a$,
so comparison on $x\le\s t+d(t)+1$ completes the proof. The proof of \Cref{thm:BLW1} is completed.
\end{proof}

\subsection{Proof of \texorpdfstring{\Cref{thm:BLW2}}{thm:BLW2}}\label{sec:proof-BLW2}

\begin{proof}[{\bf Proof of \Cref{thm:BLW2}}] We claim that it is enough to consider the case it suffices to prove the case $h(t)=\ell\ln(1+t)$. Indeed, let $h(t) \sim \ell \ln(1+t)$, then  for every $\eps>0$ there is $C_\eps$ such that
\begin{equation}
(\ell-\eps)\ln(1+t)-C_\eps\le h(t)\le(\ell+\eps)\ln(1+t)+C_\eps .
\end{equation}
Monotonicity of $\g$ orders the corresponding Cauchy solutions. The additive constants amount to fixed spatial translations, with translated initial data. Since each logarithmic coefficient is continuous in $\ell$, letting $\eps\downarrow0$ gives both one-sided bounds and the stated level-set asymptotics.

We treat successively the cases $\s=2$, $2<\s<\s_{\mathrm c}$ and $\s=\s_{\mathrm c}$.

\medskip
\noindent {\bf \# The case $\s=2$.}

First, assume the more restrictive condition $1 - \g(y)=\frac{\a }{y^2}+O(y^{-2-\varepsilon_0})$. In this situation, $\m(y)\sim Cy^{\rho-\frac{1}{2}}$. Indeed, by \Cref{lem:scale}, $y\frac{\m'(y)}{\m(y)}\to p=\rho-\frac12$. Subtracting $p(p-1)=\a$ in \eqref{eq:dRiccati} gives
\begin{equation}
y\left(\frac{y\m'}{\m}-p\right)' +\left(\frac{y\m'}{\m}+p-1\right) \left(\frac{y\m'}{\m}-p\right)=O(y^{-\varepsilon_0}).
\end{equation}
The coefficient tends to $2p-1>0$. Variation of constants gives $\frac{y\m'}{\m}-p=O(y^{-\delta})$ for any $0<\delta<\min\{\varepsilon_0,2p-1\}$. Integrating the logarithmic derivative yields $\m(y)\sim Cy^p$ with $C>0$. Therefore $\r(t)\m(\r(t))^2\asymp(1+t)^\rho$.

For the lower bound, set
\begin{equation}
\widetilde s(t)=2t-\min\{\ell,\rho\}\ln(1+t).
\end{equation}
Since $\widetilde s\ge s$, we have $\g(x-\widetilde s(t))\le\g(x-s(t))$. Start the Dirichlet problem with interface $\widetilde s$ below $n$ at a positive time. Comparison and \Cref{thm:main-inverse} give
\begin{equation}
n(t,\widetilde s(t)+1) \gtrsim(1+t)^{\min\{\ell,\rho\}-\rho}.
\end{equation}
For $\varepsilon>0$, take
\begin{equation}
X(t)=2t-\left(\mathcal{C}_2(\ell)+\frac{\varepsilon}{2}\right) \ln(1+t)-K.
\end{equation}
Then $X'\le2$, and the normalisation $\Phi_{1-a}(z)\sim e^{-\lambda_\star z}$ gives
\begin{equation}
\Phi_{1-a}(\widetilde s(t)+1-X(t)) \asymp (1+t)^{\min\{\ell,\rho\}-\rho-\frac{\lambda_\star\varepsilon}{2}} =o\left((1+t)^{\min\{\ell,\rho\}-\rho}\right).
\end{equation}
Thus $\sigma\Phi_{1-a}(x-X(t))$ lies below $n$ at $x=\widetilde s(t)+1$ for large $t$. Increasing $K$ orders the initial data as in Step~1 of the proof of \Cref{thm:BLW1} for $\s=2$. Equation \eqref{eq:n-speed2-subwave} and comparison on $x\le\widetilde s(t)+1$, followed by $\sigma\uparrow1$, give the lower bound.

For the upper bound, take $\overline v$ from \Cref{prop:inverse-barriers}. Its explicit formula gives
\begin{equation}
\overline v(t,1)\asymp(1+t)^{\ell-\rho}, \qquad \partial_t\ln \overline v(t,1)=O\left(\frac{1}{1+t}\right).
\end{equation}
Moreover,
\begin{equation}
\frac{\overline v(t,y)}{\overline v(t,1)} \longrightarrow e^{1-y} \frac{\overline{\m}(y)}{\overline{\m}(1)}
\end{equation}
locally uniformly for $y>0$. The spatial estimates from Step~1' of the proof of \Cref{thm:BLW1} for $\s=2$ also apply because $\mathfrak m$ has polynomial growth. The same construction therefore gives, for $\lambda_\star<k<1$,
\begin{equation}
n(t,x)\lesssim (1+t)^{(1-k)\ell-\rho}e^{-k(x-2t)}.
\end{equation}
Let $k\downarrow\lambda_\star$ when $\ell<\rho$, and $k\uparrow1$ when $\ell\ge\rho$. This proves the upper bound.

We now return to the assumptions of \Cref{thm:BLW2}, namely we assume only $\lim_{y \to \infty} \, y^2(1-\g(y)) = \a$. Fix $\delta>0$ and choose $Y>0$ such that $\frac{\a+\delta}{Y^2}<a$. For $y<0$, set
\begin{equation}
\underline \g(y)=\min\left\{\g(y),1-\frac{\a+\delta}{Y^2}\right\}, \qquad \overline \g(y)=\g(y).
\end{equation}
For $y\ge0$, set
\begin{align}
\underline \g(y) =\min\left\{\g(y),1-\frac{\a+\delta}{(y+Y)^2}\right\},\qquad \overline \g(y) =\max\left\{\g(y),1-\frac{(\a-\delta)_+}{(y+Y)^2}\right\}.
\end{align}
These profiles are nondecreasing, have left limit $1-a$, and satisfy $\underline\g\le\g\le\overline\g$. Their right tails satisfy the improved assumption, with coefficients $\a+\delta$ and $(\a-\delta)_+$, respectively. Apply the preceding bounds and let $\delta\downarrow0$. Their coefficients converge to $\mathcal{C}_2(\ell)$, which proves \Cref{thm:BLW2} for $\s=2$.

\medskip
\noindent {\bf \# The case $2<\s<\s_{\mathrm c}$.}

As in the case $\s=2$, we first prove it under the auxiliary assumption
\begin{equation}\label{eq:n-pure-tail}
1-\g(y)=\frac{\a }{y^2}+O(y^{-2-\varepsilon_0}),
\qquad \varepsilon_0>0.
\end{equation}
We remove this additional assumption at the very end of the proof. 

\medskip
{\#\# Step 1}: The lower bound. \Cref{lem:scale}(b)(iii) and comparison with the Dirichlet solution in \Cref{thm:main-super}(ii) give
\begin{equation}
n(t,s(t)+1)\gtrsim (1+t)^{\sqrt a\,\ell-\rho} e^{-\left[\frac{\s^2}{4}-1\right]t+\lambda_\star h(t)}.
\end{equation}

Choose a homogeneous solution $\psi$ with growth rate $1-a$, whose initial datum is positive, nonincreasing, below $1-a$, constant sufficiently far to the left, and satisfies
\begin{equation}\label{eq:n-inverse-initial}
\psi(0,x)= \varepsilon \left(1+\frac{x}{2\sqrt a}\right)^{\ell \sqrt{a}-\rho}  e^{-\lambda_\star x}\quad\text{for large }x,
\end{equation}\begin{equation}\frac{\partial_x\psi(0,x)}{\psi(0,x)} \ge-\lambda_\star-\eta, \qquad 0<\eta<\min\left\{\frac{\sqrt a}{4},\sqrt{1-a}-\lambda_\star\right\}.
\end{equation}
Since $\s<\s_{\mathrm c}$, we have $\lambda_\star<\sqrt{1-a}$, and \Cref{lem:comparison}(i) applies with $\lambda=\lambda_\star$, $c=c_\star$, $k=\lambda_\star+\eta$ and $W(x)=\varepsilon(1+\frac{x}{2\sqrt a})^{\ell\sqrt a-\rho}$, which is in $\mathsf{RV}_{\ell\sqrt a-\rho}$ and satisfies $|W'|\lesssim\frac{W}{x}$. Since $\frac{s(t)}{t}\to\s>c_\star$, $\lambda_\star(\s-c_\star)=\frac{\s^2}{4}-1$ and $s(t)-2\lambda_\star t=2\sqrt a\,t-h(t)$ with $h(t)=O(\ln(1+t))$, \eqref{eq:n-weight-ahead} gives
\begin{equation}\label{eq:n-inverse-left-match}
\psi(t,s(t)+y)\sim \varepsilon e^{-\left(\frac{\s^2}{4}-1\right)t +\lambda_\star(h(t)-y)}(1+t)^{\sqrt a\,\ell-\rho}
\end{equation}
locally uniformly in $y$. By \eqref{eq:n-linear-sandwich}, the corresponding linear solution has the same asymptotic behaviour.

Taking the initial datum sufficiently small, the comparison principle gives the lower bound. The centering is thus
\begin{equation}
c_\star t+\frac{\sqrt a\,\ell-\rho}{\lambda_\star}\ln (1+t),
\end{equation}
as required. 

\medskip
{\#\# Step 2}. The upper bound.

Let $\overline v$ be the upper barrier of \Cref{prop:inverse-barriers}, and set
\begin{equation}
Z(t,y)= C e^{-\left(\frac{\s^2}{4}-1\right)t +\left(\frac{\s}{2}-1\right)(h(t)-y)} \overline v(t,y).
\end{equation}
This is a linear supersolution on $y>0$. For a suitable fixed $C>0$, its explicit formula gives
\begin{align}\label{eq:n-inverse-right}
\frac{Z(t,y)}{e^{-\left(\frac{\s^2}{4}-1\right)t+\lambda_\star h(t)}(1+t)^{\sqrt a\,\ell-\rho}}
&\longrightarrow \overline{\m}(y)e^{-\frac{\s}{2}y},\\
\sup_{y>0}Z(t,y)
&\lesssim e^{-\left(\frac{\s^2}{4}-1\right)t+\lambda_\star h(t)}(1+t)^{\sqrt a\,\ell-\rho}.
\end{align}

Take $Y$ and $\overline m$ as in the proof of \Cref{thm:BLW1} for $2<\s<\s_{\mathrm c}$. They satisfy
\begin{equation}
\overline{m}''+\sqrt a\,\overline{m}'=(1-a-\g)\overline{m}\quad\text{on }(-\infty,Y), \qquad 0<\inf\overline{m}\le\overline{m}\le1, \qquad \overline{m}'\le0.
\end{equation}
For a fixed $b$, define
$\overline V(t,y)=K\overline{m}(y)\psi(t,s(t)+y+b-1)$.
Then
\begin{align}
\overline V_t-\overline V_{yy}-\dot s\,\overline V_y-\overline V(\mathbf g-\overline V)=-K\overline m'\psi\left(\dot s+2\frac{\psi_x}{\psi}-\sqrt a\right)+K\overline m(K\overline m-1)\psi^2.
\end{align}
The residual is nonnegative provided $K\inf\overline m\ge1$ and $t$ is sufficiently large. Observe that 
\begin{equation}
\dot{s}+2\frac{\psi_x}{\psi}-\sqrt a \ge\sqrt a-2\eta-\dot{h}>0
\end{equation}
for large $t$.

By \eqref{eq:n-inverse-left-match} and \eqref{eq:n-inverse-right}, taking $\varepsilon$ small gives $\overline V(t,1-b)<KZ(t,1)$ for large $t$, since $\overline m\le1$. Then fix $b>1-Y$ large enough that $KZ(t,Y+b)<\overline V(t,Y)$ for large $t$. This is possible since $\overline{\m}(y)e^{-\sqrt a\,y}\to0$. Define, for all sufficiently large $K>0$,
\begin{equation}
  V(t,y):= 
    \begin{cases}
\overline{V} &\mathrm{when}\quad y\leq 1-b,\\[5pt]
\min\{\overline{V},KZ(t,y+b)\},& \mathrm{when} \quad 1-b \leq y\leq Y\\[5pt]
KZ(t,y+b),& \mathrm{when} \quad y\ge Y
    \end{cases} 
\end{equation}
This function is continuous and is a supersolution. The construction and initial comparison follow the same strategy as in Step~1' of the proof of \Cref{thm:BLW1} for $\s=2$; we omit the details. The upper bound is proved.

To remove the auxiliary assumption made at the beginning of the proof, use the comparison profiles constructed at the end of the case $\s=2$ above and finish the proof similarly. 

\medskip
\noindent {\bf \# The case $\s=\s_{\mathrm c}$.}

First assume \eqref{eq:n-pure-tail}. Choose the initial datum as for $\psi_D$ in the critical case of \Cref{thm:BLW1}, with right tail $\varepsilon x^{\sqrt a\,\ell-\rho}e^{-\lambda_\star x}$. At $x=s(t)+y$, the Gaussian in \eqref{eq:n-weight-heat} is centred at $x-2\lambda_\star t\sim2\sqrt a\,t$. The Dirichlet kernel comparison used to prove \eqref{eq:n-critical-homogeneous-trace} therefore gives
    \begin{equation}
    \psi(t,s(t)+y)\asymp
    e^{-\left(\frac{\s_{\mathrm c}^2}{4}-1\right)t+\lambda_\star(h(t)-y)}
    (1+t)^{\sqrt a\,\ell-\rho}
    \end{equation}
locally uniformly in $y$. For the centering, apply \Cref{thm:app-bramson-finite,thm:app-bramson-infinite} as in the derivation of \eqref{eq:n-critical-integral-center} below. Here the truncated moment is comparable to $1+\int_1^{\sqrt{1+t}}y^{1+\sqrt a\,\ell-\rho}\dd y$. Evaluating this integral gives the front position
\begin{equation}
c_\star t-
\frac{\min\{3,\rho+1-\sqrt a\,\ell\}}{2\lambda_\star}
\ln(1+t)
\end{equation}
up to a bounded error, except when $\sqrt a\,\ell=\rho-2$, where one must add $\frac{1}{\lambda_\star}\ln\ln(1+t)$. The comparison argument used in the case $2<\s<\s_{\mathrm c}$ then gives the conclusion.

To remove \eqref{eq:n-pure-tail}, use the lower and upper environmental profiles constructed at the end of the case $\s=2$, with tail amplitudes $\a+\delta$ and $(\a-\delta)_+$, respectively. Apply the preceding estimates to these two profiles and let $\delta\downarrow0$. Continuity of the logarithmic coefficient gives the claimed conclusion. This completes the proof of \Cref{thm:BLW2}.

\end{proof}

\subsection{Proof of \texorpdfstring{\Cref{thm:BLW3}}{thm:BLW3}}\label{sec:proof-BLW3}

\begin{proof}[{\bf Proof of \Cref{thm:BLW3}}]

\medskip

\noindent {\bf \# The case $\s=2$.}

By monotonicity of $\g$, we may bound the solution between those obtained by replacing the bounded remainder in $h$ by constant lower and upper bounds. It therefore suffices to prove the estimates when the $O(1)$ remainder in $h$ is a fixed constant. 

In such a case, by \Cref{lem:scale}(b)(iii), the quotient $\frac{e^{h(t)}}{\r(t)\m(\r(t))^2}$ tends to a positive constant. Comparison with the Dirichlet solution, as in the proof of \Cref{thm:BLW2} for $\s=2$, and \Cref{thm:main-inverse} therefore give
\begin{equation}
n(t,s(t)+1)\ge c>0,
\end{equation}
for all sufficiently large $t$.

For the upper bound, take $\overline v$ from \Cref{prop:inverse-barriers}. Its formula gives $\overline v(t,1)\asymp1$. Since $\g(y+1)\ge\g(y)$, the function $\overline v(t,y+1)$ is a linear supersolution on $y\ge0$.

Comparison yields
\begin{equation}
n(t,s(t)+y) \lesssim \overline v(t,y+1) \lesssim e^{-\frac{3}{4}y} \underline{\m}(y+1), \qquad y\ge0.
\end{equation}
Since $\underline{\m}$ grows polynomially, this proves the required decay ahead of $s(t)$.

For the lower bound, choose $b>0$ such that $\Phi_{1-a}(b)<c$, and set
\begin{equation}
w(t,x)=k(t)\Phi_{1-a}(x-s(t)-1+b),
\qquad k'=\Phi_{1-a}(b)k(1-k),
\end{equation}
with $0<k(t_0)<1$ sufficiently small. On $x\le s(t)+1$, we have $\Phi_{1-a}(x-s(t)-1+b)\ge\Phi_{1-a}(b)$. Moreover, $\dot{h}\ge0$. Thus, with $\Phi_{1-a}$ and $\Phi_{1-a}'$ evaluated at $x-s(t)-1+b$,
\begin{equation}
w_t-w_{xx}-w\left(\g(x-s(t))-w\right) \le k(1-k)\Phi_{1-a}\left(\Phi_{1-a}(b)-\Phi_{1-a}\right)+k\dot{h}\Phi_{1-a}' \le0.
\end{equation}

Taking $k(t_0)$ small orders the initial values, since $\inf_{x\le s(t_0)+1}n(t_0,x)>0$. Comparison gives
\begin{equation}
\inf_{x\le s(t)-L}n(t,x)\ge k(t)\Phi_{1-a}(b-1-L).
\end{equation}
Letting $t\to\infty$ and then $L\to\infty$ gives the lower bound $1-a$. The reverse inequality follows by comparison with the logistic equation of growth rate $1-a$ in the limit $x\to-\infty$.

\medskip
\noindent {\bf \# The case $2<\s<\s_{\mathrm c}$.}

Again, up to a bounded shift, we can assume that the $O(1)$ is a fixed constant. The proof is the same as that of \Cref{thm:BLW2} for $2<\s<\s_{\mathrm c}$, except that the prefactor $(1+t)^{\sqrt a\,\ell-\rho}$ is replaced by $e^{-(1-\sqrt a)h(t)}$. The definition of $h$ gives $e^{h(t)}=e^{C_0}\sqrt{1+t}\,\m(\sqrt{1+t})^2$ and
\begin{equation}\label{eq:n-critical-derivatives}
\dot{h}(t)= \frac{\frac{1}{2} +\frac{\sqrt{1+t}\m'(\sqrt{1+t})}{\m(\sqrt{1+t})}}{1+t}>0, \qquad \dot{h}(t)\sim\frac{\rho}{1+t}, \qquad |\ddot{h}(t)|\lesssim(1+t)^{-2}.
\end{equation}
Thus $t \mapsto e^{-(1-\sqrt a)h(t)}$ is also of regular variation. The comparison argument for $2<\s<\s_{\mathrm c}$ in the proof of \Cref{thm:BLW2} then applies.

\medskip
\noindent {\bf \# The case $\s=\s_{\mathrm c}$.}

By comparison with two fixed spatial translates of the environment, it suffices to consider a constant remainder in $h$. Then \eqref{eq:n-critical-derivatives} applies, and
\begin{equation}
e^{-(1-\sqrt a)h}\in\mathsf{RV}_{-(1-\sqrt a)\rho}.
\end{equation}

Let $\psi$ solve
\begin{equation}
\psi_t=\psi_{xx}+\psi(1-a-\psi),
\end{equation}
with a positive, nonincreasing initial datum below $1-a$, constant sufficiently far to the left, satisfying $\partial_x\psi(0,x)\ge-(\lambda_\star+\eta)\psi(0,x)$ for some $0<\eta<\frac{\sqrt a}{4}$, and with right tail
\begin{equation}
\psi(0,x)=\varepsilon \exp\left[ -\lambda_\star x -(1-\sqrt a)h\left(\frac{x}{2\sqrt a}\right) \right]
\end{equation}
for large $x$.

We first check the boundary estimate needed for comparison.
Let $w$ solve
\begin{equation}
w_t=w_{xx}+(1-a)w,
\qquad w(0,\cdot)=\psi(0,\cdot).
\end{equation}
The heat-kernel estimate gives, locally uniformly for fixed $y$,
\begin{equation}
w(t,s(t)+y)\sim \varepsilon e^{-\left[\tfrac{\s_{\mathrm c}^2}{4}-1\right]t +\lambda_\star(h(t)-y)} e^{-(1-\sqrt a)h(t)}.
\end{equation}
Moreover, $\psi\le w$.

Fix $c_\star<c<\s_{\mathrm c}$. Let $z$ solve
\begin{equation}
\begin{cases}
z_t=z_{xx}+(1-a)z, &\qquad x>ct,\\[5pt]
z(t,ct)=0, &\\[5pt]
z(0,\cdot)=\psi_0. &  
\end{cases}
\end{equation}
Since $0\le z\le w$ and $\int_0^\infty\sup_{x\ge ct}w(t,x)\dd t<\infty$, set
\begin{equation}
A(t)=\exp\left(-\int_0^t\sup_{x\ge cs}z(s,x)\dd s\right).
\end{equation}
Then $A(t)$ is bounded away from zero, and
\begin{equation}
(Az)_t-(Az)_{xx}-(1-a)Az+(Az)^2 =Az\left(-\sup_{x\ge ct}z(t,x)+Az\right)\le0.
\end{equation}
The initial and boundary values allow comparison with $\psi$, so
$A(t)z(t,x)\le\psi(t,x)\le w(t,x)$ for $x\ge ct$. 

The same moving Dirichlet kernel calculation as in the proof of \Cref{thm:BLW1} for $\s=\s_{\mathrm c}$ gives $\frac{z(t,s(t)+y)}{w(t,s(t)+y)}\to1$, locally uniformly in $y$. Hence
\begin{equation}
\psi(t,s(t)+y)\asymp \exp\left(-\left(\frac{\s_{\mathrm c}^2}{4}-1\right)t +\lambda_\star(h(t)-y)-(1-\sqrt a)h(t)\right)
\end{equation}
locally uniformly in $y$. Taking the initial datum sufficiently small, the linear upper bound for $\psi$ and \Cref{thm:main-super}(ii) order the boundary values at $x=s(t)+1$. The initial values can be ordered there and to the left at a fixed positive time. Since $\g\ge1-a$, comparison then gives the required lower bound for $n$. The upper bound follows from the same comparison argument as in the proof of \Cref{thm:BLW2} for $2<\s<\s_{\mathrm c}$.

It remains to locate the homogeneous front. We claim that, up to a bounded error, it is centred at
\begin{align}\label{eq:n-critical-integral-center}
\xi(t)= c_\star t -\frac{3}{2\lambda_\star}\ln(1+t) +\frac{1}{\lambda_\star} \ln\left( \int_1^{\sqrt{1+t}} y\,e^{-(1-\sqrt a)h(y)}\dd y\right).
\end{align}

We have $e^{-(1-\sqrt a)h}\in \mathsf{RV}_{-(1-\sqrt a)\rho}$. The tail of $e^{\sqrt{1-a} \cdot }\psi(0,\cdot)$ is comparable to $e^{-(1-\sqrt a)h}$, by regular variation.

\medskip
\noindent{\#\#} If the weighted first moment on the whole half-line is finite, then \Cref{thm:app-bramson-finite} applies and the integral in \eqref{eq:n-critical-integral-center} converges. In that case the logarithm of the integral remains bounded, and \eqref{eq:n-critical-integral-center} reduces to the classical Bramson centering.

\medskip
\noindent{\#\#} If not, the weighted first moment on the whole half-line is infinite. We thus start a Bramson-type iteration, see \Cref{thm:app-bramson-infinite}. Take as initial centre in \Cref{thm:app-bramson-infinite}
\begin{equation}
\xi^0(t)=c_\star t
-\frac{3}{2\lambda_\star}\ln(1+t)
 +\frac{1}{\lambda_\star}
\ln\left(
\int_1^{\sqrt{1+t}}
y\,e^{-(1-\sqrt a)h(y)}\dd y
\right).
\end{equation}
Karamata's theorem (\Cref{thm:app-karamata}) and \Cref{prop:app-critical-integral} give $\xi^0(t)-2\sqrt{1-a} t=O(\ln(1+t))$. Moreover
\begin{equation}
\int_0^\infty y e^{\sqrt{1-a} y}\psi_0(y)
\exp\left(-\frac{y^2}{4t}
+\frac{(\xi^0(t)-2\sqrt{1-a} t)y}{2t}\right)\dd y
\asymp \int_1^{\sqrt{1+t}}
y\,e^{-(1-\sqrt a)h(y)}\dd y.
\end{equation}
Substitution in the iteration of \Cref{thm:app-bramson-infinite} shows that $\xi^1(t)-\xi^0(t)=O(1)$. The contraction estimate then gives
\begin{equation}
|\xi(t)-\xi^0(t)|
\le\frac{|\xi^1(t)-\xi^0(t)|}{1-\varepsilon(t)}=O(1),
\end{equation}
and this proves the claimed formula for the shift. 

\medskip
\noindent{\#} If $(1-\sqrt a)\rho=2$, the integral formula gives the second case of \eqref{e.261125.3}, whether the integral converges or diverges.

\medskip
\noindent{\#} Finally, if $(1-\sqrt a)\rho<2$, Karamata's theorem (\Cref{thm:app-karamata}) yields
\begin{equation}
\int_1^{\sqrt{1+t}}
y\,e^{-(1-\sqrt a)h(y)}\dd y
\sim
\frac{1+t}{2-(1-\sqrt a)\rho}
e^{-(1-\sqrt a)h(\sqrt{1+t})}.
\end{equation}
The definition of $h$ and regular variation of $\m$ give
\begin{align}
h(\sqrt{1+t})
=  \frac{\rho}{2}\ln(1+t)
 +2\ln\left(
\frac{\m\left((1+t)^{\frac{1}{4}}\right)}
{(1+t)^{\frac{2\rho-1}{8}}}
\right)+C_0+o(1).
\end{align}
Substitution gives the last expression in \eqref{e.261125.3}, up to a bounded term. This completes the proof of \Cref{thm:BLW3}.

\end{proof}

\subsection{The remaining speeds: proofs of \texorpdfstring{\Cref{thm:cauchy-subcritical,thm:cauchy-no-pulling}}{thm:cauchy-subcritical and thm:cauchy-no-pulling}}\label{sec:proof-remaining}

We start with the case $0<\s<2$, where the front lies ahead of the shift.

\begin{proof}[{\bf Proof of \Cref{thm:cauchy-subcritical}}]

\medskip
\noindent \# Step 0. Preliminaries. We start with a technical lemma that will be used in a later step.

\begin{lemma}\label{lem:integrable-remainder}
    Assume that $0<\s<2$ and $\g$ satisfies \eqref{hyp:inverse-square-BVprime}. Let $b : \R^+ \to \R$ be measurable and suppose that there exists $T>0$ such that
    \begin{equation}
        b(t)=o(t), \qquad \int_T^\infty |b(t)| \frac{\dd t}{t^2} < + \infty.
    \end{equation}
    Then, for all $\eta \in (0,1)$,
\begin{equation}
\int_T^\infty\sup_{0\le y\le t^\eta}
\left\vert (1-\g)((2-\s)t+b(t)+y)-(1-\g)((2-\s)t)\right\vert \dd t<\infty.
\end{equation}
\end{lemma}
\begin{proof}[{\bf Proof of \Cref{lem:integrable-remainder}}]
    Define, for $y\ge Y$,
\begin{equation}
q(y)=\frac{1}{y^2}\int_y^{2y}\g_0(z)\dd z,
\qquad
e(y)=1-\g(y)-q(y).
\end{equation}
Since $\g_0$ is bounded, $q$ is locally Lipschitz and
\begin{align}
|q(y)|&\le\frac{\|\g_0\|_\infty}{y},\\
q'(y)&=-\frac{2}{y^3}\int_y^{2y}\g_0(z)\dd z
+\frac{2\g_0(2y)-\g_0(y)}{y^2}, \qquad |q'(y)|\le\frac{5\|\g_0\|_\infty}{y^2}
\qquad\text{a.e.}
\end{align}
Moreover,
\begin{equation}
\left|\frac{\g_0(y)}{y}-q(y)\right|
\le\frac{1}{y^2}\int_y^{2y}|\g_0(y)-\g_0(z)|\dd z
\le\frac{1}{y}\operatorname{Var}_{[y,2y]}\g_0.
\end{equation}
Fubini's theorem gives
\begin{equation}
\int_Y^\infty
\operatorname{Var}_{[y,2y]}\g_0\,\frac{\dd y}{y}
\le(\ln2)\operatorname{Var}_{[Y,\infty)}\g_0<\infty.
\end{equation}
Together with \eqref{hyp:inverse-square-BVprime}, this yields
\begin{equation}
\int_Y^\infty|e(y)|\dd y
\le\int_Y^\infty
|y(1-\g(y))-\g_0(y)|\,\frac{\dd y}{y}
+(\ln2)\operatorname{Var}_{[Y,\infty)}\g_0<\infty.
\end{equation}
Finally, monotonicity of $1-\g$ giving $\frac{y}{2}(1-\g(y)) \le \int_{\frac{y}{2}}^y(1-\g(z))\dd z$, \eqref{hyp:inverse-square-BVprime} and the bounds above imply
\begin{equation}
|e(y)|\le\frac{M}{y}, \qquad e'\le\frac{C_e}{y^2},
\end{equation}
where the second inequality holds in the sense of distributions. Extension of $e$ by $e(Y)$ on $(0,Y)$ provides the same bounds on the whole half-line.

Let us show that there exists $H \geq \vert e\vert$ such that
\begin{equation}
H\in \mathsf{L}^1((0,\infty))\cap \mathsf{W}^{1,\infty}_{\rm loc}((0,\infty)), \qquad |H'(y)|\lesssim\frac{1}{y^2} \quad\text{a.e.}
\end{equation}
For this, choose $K\ge2\max\{M,C_e\}$ with $K>0$, and define the sup-convolution envelope with variable slope as
\begin{equation}
H_\pm(y)=\sup_{z>0} \left(e_\pm(z)-K\frac{|y-z|}{z^2}\right)_+, \qquad H=H_++H_-,
\end{equation}
where $e_\pm=(\pm e)_+$. Taking $z=y$ gives $H\ge|e|$.

Whenever $H_\pm(y) > 0$ at some point $y > 0$, if $z$ is such that 
\begin{equation}
    e_\pm(z)-K\frac{|y-z|}{z^2} \geq 0, \qquad \textrm{ then } \qquad   |y-z| \leq \frac{z^2 \, e_\pm(z)}{K} \leq \frac{M}{K}  z \leq \frac{z}{2},
\end{equation}
and thus $\frac{2y}{3} \leq z \leq 2y$. In particular, $H_\pm(y)\le\frac{3M}{2y}$. The positive part is Lipschitz with constant one, so taking suprema gives
\begin{equation}
|H_\pm(x)-H_\pm(y)| \le\frac{9K}{4\min\{x,y\}^2}|x-y|.
\end{equation}
Thus $H_\pm\in W^{1,\infty}_{\mathrm{loc}}((0,\infty))$ and
\begin{equation}
|H_\pm'(y)|\le\frac{9K}{4y^2}, \qquad |H'(y)|\le\frac{9K}{2y^2} \quad\text{a.e.}
\end{equation} 
As a consequence, the slope of $H$ at $y$ is at most of order $\frac{1}{y^2}$.

Fix $\lambda >0$. To prove integrability, let us estimate $\left|\{H_\pm>\lambda\}\right|$. Observe that, if $H_\pm(y)>\lambda$, then there exists $z>0$ such that $e_\pm(z)>\lambda$ and
\begin{equation}
|y-z|<\frac{z^2(e_\pm(z)-\lambda)}{K} \le\frac{Mz}{K}\le\frac{z}{2}.
\end{equation}
For any $z$ with $e_+(z)>\lambda$, observe that, for any $u < z$,
\begin{align}
e_+(u) &\ge e_+(z)-C_e\left(\frac{1}{u}-\frac{1}{z}\right)\ge e_+(z)-\frac{C_e(z-u)}{zu} \geq e_+(z)-\frac{K(z-u)}{z^2} >\lambda,
\end{align}
whenever $u > z - \frac{z^2(e_+(z)-\lambda)}{K}$. Thus, $\left( z - \frac{z^2(e_+(z)-\lambda)}{K} , z\right] \subset \{e_+>\lambda\}$. Similarly, for any $z$ with $e_-(z)>\lambda$, observe that, for any $z < u < z + \frac{z^2(e_-(z)-\lambda)}{K}$,
\begin{align}
e_-(u) &\ge e_-(z)-C_e\left(\frac{1}{z}-\frac{1}{u}\right)\ge e_-(z)-\frac{C_e(u-z)}{zu} \geq e_-(z)-\frac{K(u-z)}{z^2} >\lambda.
\end{align}
Thus, $\left[ z , z + \frac{z^2(e_-(z)-\lambda)}{K} \right) \subset \{e_->\lambda\}$. Let $a,b$ be the endpoints of the connected component of $\{e_\pm>\lambda\}$ containing $z$. Thus, 
\begin{equation}
    z - \frac{z^2(e_+(z)-\lambda)}{K} \geq a, \qquad z + \frac{z^2(e_-(z)-\lambda)}{K} \leq b,
\end{equation}
respectively. Since $|y-z|<\frac{z^2(e_\pm(z)-\lambda)}{K} $, we obtain, respectively,
\begin{align}
a<y<z+\frac{z^2(e_+(z)-\lambda)}{K}\le2z-a \leq 2b-a,& \textrm{ that is} \qquad y\in(a,2b-a), \\[10pt]
2a-b \leq z-\frac{z^2(e_-(z)-\lambda)}{K}<y<z+\frac{z^2(e_-(z)-\lambda)}{K} \leq b,& \textrm{ that is} \qquad  y\in(2a-b,b)\cap(0,\infty).
\end{align}
Both intervals have length at most $2(b-a)$. Summing over the disjoint connected components, we have thus shown that
\begin{equation}
\left|\{H_\pm>\lambda\}\right|\leq 2 \left|\{e_\pm>\lambda\}\right|.
\end{equation}
Integration in $\lambda$ yields
\begin{equation}
\int_0^\infty H(y)\dd y \le2\int_0^\infty|e(y)|\dd y<\infty,
\end{equation}
and thus $H$ is integrable.

Since $b(t) = o(t)$ and $y \leq t^\eta$, with $\eta < 1$, then $(2-\s)t+b(t)+y \in [\frac12(2- \s)t, 2(2-\s)t]$ for $t$ large enough. Hence, 
\begin{align}
&\left\vert (1-\g)((2-\s)t+b(t)+y)-(1-\g)((2- \s)t) \right\vert \\
&\leq |q((2-\s)t+b(t)+y)-q((2-\s)t)|+|e((2-\s)t+b(t)+y)|+|e((2-\s)t)|\\
&\le |q((2-\s)t+b(t)+y)-q((2-\s)t)|+H((2-\s)t+b(t)+y)+H((2-\s)t)\\
&\lesssim H((2-\s)t) + \frac{|b(t)+y|}{t^2} \lesssim  H((2-\s)t) + \frac{|b(t)|}{t^2} + \frac{1}{t^{2-\eta}} .
\end{align}
Since $H$ and $t \mapsto \frac{|b(t)|}{t^2}$ are integrable, and $\eta < 1$, the lemma is proved. 
\end{proof} 

We prove the three items separately. 

\medskip
\noindent \# Step 1. Start with the proof of (i). 

Assume $1-\g\in\mathsf{RV}_{-\alpha}$, with $0\le\alpha<1$, and fix $0<\varepsilon<\frac{1}{2}$. Regular variation gives
\begin{equation}
t\left(1-\g((2-\s)t)\right)\longrightarrow\infty, \qquad \ln t=o\left(\int_0^t(1-\g(y))\dd y\right).
\end{equation}

\#\# Upper bound.
Set
\begin{align}
&X(t)=2t-(1-\varepsilon)\int_0^t\left(1-\g((2-\s+\varepsilon)\tau)\right)\dd \tau,\notag\\
&\overline n(t,X(t)+y)=C\exp\left(-y-\frac{y^2}{8t}\right),\qquad 0\le y\le\frac{\varepsilon t}{2}.
\end{align}
Since $X(t)\le2t$ and $h(t)\le\frac{\varepsilon t}{2}$ for large $t$, monotonicity gives $\g(X(t)+y-s(t))\le\g((2-\s+\varepsilon)t)$ throughout this interval. Using $2-X'(t)=(1-\varepsilon)(1-\g((2-\s+\varepsilon)t))$, differentiation yields
\begin{equation}
\overline n_t-\overline n_{xx} -\g(x-s(t))\overline n \ge\frac{\varepsilon}{2} \left(1-\g((2-\s+\varepsilon)t)\right)\overline n\ge0.
\end{equation}
Thus $\overline n$ is a supersolution of the nonlinear equation.

At $y=0$, choose $C\ge1$. At $y=\frac{\varepsilon t}{2}$, the Gaussian upper bound obtained from $n_t-n_{xx}\le n$ is dominated by $\overline n$ for large $t$: indeed, $X(t)=2t+o(t)$ and the Gaussian in $\overline n$ has denominator $8t$ instead of $4t$. Increasing $C$ also orders the initial data at a fixed large time. Comparison on the moving interval, and the Gaussian bound beyond it, therefore give $\xi_\kappa(t)\le X(t)+O(1)$, since $\overline n(t,X(t)+y)\le Ce^{-y}$.

\#\# Lower bound.
Now set
\begin{align}
&X(t)=2t-(1+\varepsilon) \int_0^t\left(1-\g((2-\s)\tau)\right)\dd \tau,\notag\\
&\underline n(t,X(t)+y) =\frac{Cy}{t} \exp\left(-\frac{X'(t)y}{2}-\frac{y^2}{2t}\right), \qquad y>0,
\end{align}
with $C>0$ small. Here $X'$ is nondecreasing and tends to $2$. Moreover, $X(t)-s(t)\sim(2-\s)t$. Regular variation, monotonicity and $\g(y)\to1$ consequently give, for large $t$ and all $y\ge0$,
\begin{equation}
\frac{X'(t)^2}{4}-\g(X(t)+y-s(t)) \le-\frac{\varepsilon}{2}\left(1-\g((2-\s)t)\right).
\end{equation}
Since $\underline n\lesssim \frac{1}{t}$ for large $t$, differentiation gives
\begin{align}
\underline n_t-\underline n_{xx} -\underline n(\g(x-s(t))-\underline n) \le \underline n\left(\frac{2+C}{t} -\frac{\varepsilon}{2}\left(1-\g((2-\s)t)\right)\right)\le0.
\end{align}
The term containing $X''$ is nonpositive because $X'$ is nondecreasing; the calculation holds in distributions when $\g$ is not smooth. The last inequality follows from $t(1-\g((2-\s)t))\to\infty$.

Extend $\underline n$ by zero to the left of $X(t)$. The Gaussian lower bound obtained from $n_t-n_{xx}\ge-an$ allows the initial ordering at a fixed large time after decreasing $C$, because the Gaussian in $\underline n$ decays faster. Comparison then gives $n(t,X(t)+y)\gtrsim t^{-1}$ on $1\le y\le2$. Since $\g\ge1-a>0$, logistic comparison on a sufficiently large fixed interval raises this bound to any $\kappa\in(0,1-a)$ within $O(\ln t)$. Indeed, choose $L$ so large that $1-a-\frac{\pi^2}{4L^2}>\kappa$. Since $n_t-n_{xx}\ge-an$, the heat kernel gives $n(t+1,x)\ge \frac{c_L}{t}$ for $|x-X(t)|\le L$. On this fixed interval, compare with $k(\tau)\cos(\frac{\pi(x-X(t))}{2L})$, where $k(0)=\frac{c_L}{t}$ and $k'=k(1-a-\frac{\pi^2}{4L^2}-k)$. At the centre this subsolution reaches $\kappa$ within $O(\ln t)$. Since $X'$ is bounded, this gives $\xi_\kappa(t)\ge X(t)-O(\ln t)$.

Applying Karamata's theorem to the two bounds for $2t-\xi_\kappa(t)$, using the negligibility of $\ln t$, and letting $\varepsilon\downarrow0$, we conclude that
\begin{equation}
\xi_\kappa(t) =2t-\frac{1}{2-\s}\int_0^{(2-\s)t}(1-\g(y))\dd y +o\left(\int_0^t(1-\g(y))\dd y\right).
\end{equation}

\medskip
\noindent \# Step 2. Proof of (ii). Fix $0<\varepsilon<\frac{1}{4}$. Since $h=o(t)$ and $y(1-\g)(y)\to\a$, for every $X(t)=2t+O(\ln t)$ we have
\begin{equation}
\sup_{0\le y\le t^{\frac{3}{4}}} \left|t(1-\g)(X(t)+y-s(t))-\frac{\a}{2-\s}\right| \longrightarrow0.
\end{equation}
Indeed, the argument of $(1-\g)$, divided by $t$, converges uniformly to $2-\s>0$ on this interval.

\medskip

\#\# Upper bound. For $t\ge T$, with $T$ large, set, for some $C > 0$ to be chosen later,
\begin{align}
X(t)&=2t-\left(\frac{3}{2} +\frac{\a}{2-\s}-\varepsilon\right)\ln t,\notag\\ 
\overline n(t,X(t)+y) &=C(1+y)\exp\left(-y-\frac{y^2}{(4+\varepsilon)t}\right), \qquad 0\le y\le t^{\frac{3}{4}}.
\end{align}
Differentiation, using the preceding limit, gives
\begin{equation}
\frac{\overline n_t-\overline n_{xx} -\g(x-s(t))\overline n}{\overline n} \ge \frac{\varepsilon}{4t}-\frac{C}{t^2}\ge0
\end{equation}
for $T$ sufficiently large. Thus $\overline n$ is also a supersolution of the nonlinear equation.

At $y=0$, choose $C\ge1$. At $y=t^{\frac{3}{4}}$, the Gaussian upper bound obtained from $n_t-n_{xx}\le n$ is dominated by $\overline n$: the denominator $4+\varepsilon$ makes its Gaussian decay slower. Increasing $C$ also orders the initial data at $t=T$. Comparison on this moving interval, together with the Gaussian bound beyond it, therefore gives $\xi_\kappa(t)\le X(t)+O(1)$, since $\overline n(t,X(t)+y)\lesssim (1+y)e^{-y}$.

\#\# Lower bound. Now set
\begin{equation}
X(t)=2t-\left(\frac{3}{2} +\frac{\a}{2-\s}+\varepsilon\right)\ln t.
\end{equation}
Monotonicity of $1-\g$ and \eqref{hyp:inverse-square-equiv-prime} imply, for large $t$,
\begin{equation}
(1-\g)(X(t)+y-s(t)) \le \frac{1}{t}\left(\frac{\a}{2-\s} +\frac{\varepsilon}{4}\right), \qquad y\ge0.
\end{equation}
For $0<\sigma<\frac{1}{2}$, to be chosen small, define
\begin{equation}
\underline n(t,X(t)+y) =\sigma^2 y\left(1-\frac{\sigma}{1+y}\right) \exp\left(-\frac{X'(t)y}{2} -\frac{y^2}{(4-\varepsilon)t}\right), \qquad y>0.
\end{equation}
We verify that the latter is a subsolution. Indeed, at $x=X(t)+y$, differentiation gives
\begin{align}
&\frac{\underline n_t-\underline n_{xx} -\underline n(\g(x-s(t))-\underline n)} {\underline n}\notag\\
&\qquad\le -\frac{\varepsilon}{4t}+\frac{\sigma}{t}+\frac{C}{t^2} -\frac{2\sigma}{y(1+y)^2(1+y-\sigma)} +\underline n.
\end{align}
Since $\underline n\lesssim\sigma^2ye^{-y}$ and $y^2(1+y)^3e^{-y}$ is bounded, the last two terms are nonpositive when $\sigma$ is sufficiently small. Taking $\sigma<\frac{\varepsilon}{8}$ and then $T$ large makes the right-hand side of the last inequality nonpositive. Extending $\underline n$ by zero to the left of $X(t)$ therefore gives a subsolution on the whole line.

The Gaussian lower bound obtained from $n_t-n_{xx}\ge-an$ allows the initial ordering $\underline n(T,\cdot)\le n(T,\cdot)$ after decreasing $\sigma$: the Gaussian in $\underline n(T,\cdot)$ is narrower because $4-\varepsilon<4$. Comparison then gives a positive lower bound for $n(t,X(t)+y)$ on $1\le y\le2$, independent of $t$. Since $\g\ge1-a$, logistic comparison on a sufficiently large fixed interval reaches every $\kappa\in(0,1-a)$ in a fixed time. As $X'$ is bounded, this yields $\xi_\kappa(t)\ge X(t)-O(1)$. Combining the two bounds and letting $\varepsilon\downarrow0$ gives
\begin{equation}
\xi_\kappa(t) =2t-\left(\frac{3}{2}+\frac{\a}{2-\s}\right)\ln t +o(\ln t),
\end{equation}
which completes the proof of (ii).

\medskip
\noindent \# Step 3. Proof of (iii). Set
\begin{equation}
X(t)=2t-\frac{3}{2}\ln t -\frac{1}{2-\s}\int_1^{(2-\s)t}(1-\g)(y)\dd y.
\end{equation}
Observe that
\begin{equation}
b(t):=h(t)-\frac{3}{2}\,\ln(t)-\frac{1}{2-\s}\int_1^{(2-\s)t}(1-\g)(z)\dd z = h(t) + O(\ln(t)),
\end{equation}
under \eqref{hyp:inverse-square-equiv-prime}. Thus, $b(t) = o(t)$ and $\int_{T}^\infty |b(t)| \frac{\dd t}{t^{2}} < + \infty$. Moreover, $X(t)+y-s(t)=(2-\s)t+b(t)+y$. Set
\begin{equation}
\varepsilon(t)=\sup_{0\le y\le t^{\frac{3}{4}}}
\left|(1-\g)(X(t)+y-s(t))-(1-\g)((2-\s)t)\right|.
\end{equation}
\Cref{lem:integrable-remainder} applies with $\eta = \frac{3}{4}$ and gives, for $T$ large,
\begin{equation}\label{eq:subcritical-error}
\int_T^\infty \sup_{0\le y\le t^{\frac{3}{4}}} \left|(1-\g)(X(t)+y-s(t))-(1-\g)((2-\s)t)\right|\dd t<\infty.
\end{equation}

With $v(t,y)=e^y n(t,X(t)+y)$, the equation for $n$ becomes
\begin{align}
v_t-v_{yy}+(2-X')v_y-\frac{3}{2t}v ={}&\left[(1-\g)((2-\s)t)-(1-\g)(X(t)+y-s(t))\right]v-e^{-y}v^2.
\end{align}
Set $\tau_\pm(t)=t\pm t^{\frac{3}{4}}$ and, for $t\ge T$, define
\begin{align}
\overline v(t,y) &=C_0 \left(\frac{t}{\tau_+(t)}\right)^{\frac{3}{2}} (1+y)e^{-\frac{y^2}{4\tau_+(t)}+\int_T^t \left(\varepsilon(r)+Kr^{-\frac{5}{4}}\right)\dd r},\\
\underline v(t,y) &=\sigma \left(\frac{t}{\tau_-(t)}\right)^{\frac{3}{2}} y\left(1-\frac{1}{2(1+y)}\right) e^{-\frac{y^2}{4\tau_-(t)} -\int_T^t \left(\varepsilon(r)+Kr^{-\frac{5}{4}}\right)\dd r}.
\end{align}

\#\# The upper bound. Let us show that $\overline v$ is a supersolution. We first verify the supersolution inequality on $0<y<t^{\frac{3}{4}}$. Direct differentiation gives
\begin{align}
\frac{\overline v_t-\overline v_{yy}+(2-X')\overline v_y} {\overline v}-\frac{3}{2t} ={}&\varepsilon(t)+\frac{K}{t^{\frac{5}{4}}} +(\tau_+'-1)\left(\frac{y^2}{4\tau_+^2} -\frac{3}{2\tau_+}\right)+\frac{2-X'-\frac{1}{\tau_+}}{1+y} -\frac{(2-X')y}{2\tau_+}.
\end{align}
Since $2-X'-\frac{1}{\tau_+}\ge0$, the negative terms are bounded below by $-Ct^{-\frac{5}{4}}$ on this strip. Taking $K$ large makes the right-hand side at least $\varepsilon(t)$, so $\overline v$ is a supersolution, also in the presence of the nonlinear term. Since $X(t)=2t+O(\ln t)$, the Gaussian upper bound gives
\begin{equation}
e^y n(t,X(t)+y) \le Ct^C\exp\left(-\frac{y^2}{4t} +\frac{Cy\ln t}{t}\right), \qquad y\ge t^{\frac{3}{4}}.
\end{equation}
At $y=t^{\frac{3}{4}}$, this is dominated by $\overline v$ for all sufficiently large $t$, since
\begin{equation}
\frac{t^{\frac{3}{2}}}{4t}-\frac{t^{\frac{3}{2}}}{4\tau_+(t)} \sim\frac{1}{4}t^{\frac{1}{4}}.
\end{equation}
Increase $C_0$ to order the values at $t=T$ and at $y=0$. Comparison yields $n(t,X(t)+y)\le C(1+y)e^{-y}$ on the strip. Hence $\xi_\kappa(t)\le X(t)+O(1)$.

\medskip
\#\# The lower bound. Let us show that $\underline v$ is a subsolution. Set $\underline n(t,X(t)+y)=e^{-y}\underline v(t,y)$ for $y>0$. Monotonicity of $1-\g$ gives
\begin{equation}
(1-\g)(X(t)+y-s(t)) \le (1-\g)((2-\s)t)+\varepsilon(t), \qquad y\ge0.
\end{equation}
Using $0<2-X'(t)\lesssim \frac{1}{t}$, $\tau_-(t)\sim t$ and $\tau_-'(t)-1=-\frac34t^{-\frac14}$, differentiation at $x=X(t)+y$ gives, for sufficiently large $T$,
\begin{align}
\frac{\underline n_t-\underline n_{xx} -\underline n(\g(x-s(t))-\underline n)}{\underline n}
&\le \frac{C-K}{t^{\frac54}}+\frac{C}{ty} -\frac{2}{y(1+y)^2(1+2y)}+\underline n \notag\\
&\le \frac{2C-K}{t^{\frac54}} -\frac{1}{y(1+y)^2(1+2y)}+\underline n.
\end{align}
Here $C$ is independent of $K$ and $\sigma$. The second inequality follows by distinguishing $y\le t^{\frac14}$, where $\frac{1}{ty}$ is absorbed by the negative spatial term for large $T$, and $y\ge t^{\frac14}$, where $\frac{1}{ty}\lesssim t^{-\frac54}$.

Since $\underline n\le C\sigma ye^{-y}$ and $y^2(1+y)^2(1+2y)e^{-y}$ is bounded, taking $K>2C$ and then $\sigma$ sufficiently small makes the last right-hand side nonpositive. Extending $\underline n$ by zero to the left of $X(t)$ therefore gives a subsolution on the whole line. Since $\tau_-(T)<T$, the Gaussian lower bound obtained from $n_t-n_{xx}\ge-an$ allows us to decrease $\sigma$ so that $\underline n(T,\cdot)\le n(T,\cdot)$. Comparison and the integrability of $\varepsilon(t)+Kt^{-\frac{5}{4}}$ then give
\begin{equation}
\inf_{t\ge T}\inf_{1\le y\le2}n(t,X(t)+y)>0.
\end{equation}
Comparison with the homogeneous Fisher--KPP equation of growth rate $1-a$ then reaches every $\kappa\in(0,1-a)$ in a fixed time. As $X'$ is bounded, this yields $\xi_\kappa(t)\ge X(t)-O(1)$.

Together with the upper bound, this proves (iii).
\end{proof}

\begin{proof}[{\bf Proof of \Cref{thm:cauchy-no-pulling}}]
This case follows directly from \cite{BouinLamWu2026}. Define $\widetilde\g=\g$ on $(-\infty,0]$ and $\widetilde\g=1$ on $(0,\infty)$. It satisfies (G1)--(G2) of \cite{BouinLamWu2026}. Choose $\eta<-\frac{1}{2\sqrt a}$. Since $\s>\s_{\mathrm c}$ and $h=o(t)$, a constant $C$ gives, for all $t\ge0$,
\begin{equation}
1-a\le\g(x-s(t))
\le\widetilde\g\left(x-\s_{\mathrm c} t+\eta\ln(1+t)+C\right).
\end{equation}
The comparison principle, together with the homogeneous Bramson estimate \cite{Bramson1983,HamelNolenRoquejoffreRyzhik2013} and \cite[Theorem~1.5, first case]{BouinLamWu2026}, gives the result for $n$.     
\end{proof}

\section{Convergence to a forced wave: proof of \texorpdfstring{\Cref{thm:forcedwave2}}{forcedwave}}\label{sec:forcedwave}

We adapt the proof of \cite[Section~6]{BouinLamWu2026}, using the spectral result of \cite[Lemma~3.5]{BouinHenderson2021}.

\begin{proof}[{\bf Proof of \Cref{thm:forcedwave2}}]

By \Cref{lem:scale},
\begin{equation}
 \m\in \mathsf{RV}_p,
 \qquad
 \frac{y\m'(y)}{\m(y)}\longrightarrow p.
\end{equation}
The critical  delay therefore satisfies
\begin{equation}
 \dot{h}(t)>0,
 \qquad
 (1+t)\dot{h}(t)\longrightarrow p+\frac12.
\end{equation}
The barriers of \Cref{prop:inverse-barriers} give, for all sufficiently large $t$
and all $y\ge0$,
\begin{equation}
 \m(y)e^{-\frac{y^2}{2(1+t)}}
 \lesssim e^y n(t,s(t)+y)
 \lesssim\,\m(y+1)e^{-\frac{y^2}{6(1+t)}}.
\end{equation}
Indeed, the perturbed correctors are comparable to $\m$, and the time prefactors remain bounded above and below. For the upper bound, shift the supersolution by $1$ and use the monotonicity of $\mathbf g$. Initialisation and comparison are as in \cite[Section~6, Step~1]{BouinLamWu2026}.

We first establish convergence of the weighted moment. Integration by parts, using the equation for $n$ and
$\m''=(1-\mathbf g)\m$, gives
\begin{equation}
\begin{aligned}
 &\frac{\dd}{\dd t}\left[
 e^{-h(t)}\int_0^\infty
 \m(y)e^y n(t,s(t)+y)\dd y\right]\\
 &\quad=
 e^{-h(t)}n(t,s(t))
 +\dot{h}(t)e^{-h(t)}\int_0^\infty
 \m'(y)e^y n(t,s(t)+y)\dd y\\
 &\qquad\quad
 -e^{-h(t)}\int_0^\infty
 \m(y)e^y n(t,s(t)+y)^2\dd y.
\end{aligned}
\end{equation}
The boundary term follows from
$\m(0)=0$ and $\m'(0)=1$.
The Gaussian bounds and regular variation imply
\begin{equation}
 \int_0^\infty \m'(y)e^y n(t,s(t)+y)\dd y
 \lesssim\,\m(\sqrt{1+t})^2,
 \qquad
 \int_0^\infty \m(y)e^y n(t,s(t)+y)^2\dd y
 \lesssim 1.
\end{equation}
Since $\m(y)\ge y$, the absolute value of the moment derivative is bounded by a constant times $(1+t)^{-\frac{3}{2}}$. The same Gaussian bounds show that the moment stays between two positive constants. It consequently has a finite positive limit.

We now apply the compactness argument of
\cite[Section~6, Steps~2--4]{BouinLamWu2026} to
\begin{equation}
 \frac{
 e^{z\sqrt{1+t}}n(t,s(t)+z\sqrt{1+t})
 }{\m(\sqrt{1+t})},
 \qquad z>0,
\end{equation}
using time translates in logarithmic time. The environmental term converges to $\frac{\a}{z^2}$, while the nonlinear term vanishes locally for $z>0$. After multiplication by $e^{\frac{z^2}{8}}$, the limiting operator is
\begin{equation}
 -\partial_{zz}+\frac{z^2}{16}+\frac{\a }{z^2}-\frac{2p+1}{4}.
\end{equation}
The Gaussian bounds select the regular behaviour $O(z^p)$ at zero and give uniform $\mathsf{L}^2(0,\infty)$ bounds on the conjugated entire limits. By \cite[Lemma~3.5]{BouinHenderson2021}, for $\a>0$ the kernel is spanned by $z^p e^{-\frac{z^2}{8}}$ and the orthogonal complement has a positive spectral gap. For $\a=0$ and $p=1$, this is the Dirichlet harmonic oscillator $-\partial_{zz}+\frac{z^2}{16}-\frac{3}{4}$ on $(0,\infty)$. Its kernel is spanned by $ze^{-\frac{z^2}{8}}$, and its next eigenvalue is $1$. Boundedness for all logarithmic times therefore eliminates every component orthogonal to the kernel. Thus every entire limit before conjugation is a constant multiple of $z^p e^{-\frac{z^2}{4}}$. Regular variation and dominated convergence in the weighted moment show that this constant is positive and independent of the subsequence. 

We now identify the forced profile corresponding to this constant. The ordering and continuation results of \cite[Theorems 1.1, 1.2 and 1.4]{BerestyckiFang2018} give an ordered continuum of positive bounded profiles for smooth $\g$. Its lower endpoint is zero, and its maximal element tends to $1$ at $+\infty$; all the other profiles tend to zero there. Indeed, the conjugated linear operator is $-\partial_{yy}+1-\g$, whose generalised principal eigenvalue is zero: its potential is nonnegative and tends to zero, and test functions supported in long intervals far to the right give the matching upper bound. These one-dimensional proofs use comparison and continuous dependence for the scalar ODE, which also hold for bounded measurable $\g$: the initial-value problem is unique, solutions belong to $\mathsf{W}^{2,\infty}_{\mathrm{loc}}$, and bounded families are compact in $\mathscr{C}^1_{\mathrm{loc}}$.

Fix a profile $U$ tending to zero at $+\infty$. We have
\begin{equation}
(e^yU)''=(1-\g+U)e^yU>0,
\qquad (e^yU)'(-\infty)=0.
\end{equation}
In particular $(e^yU)'>0$. Since $1-\g+U\to0$, comparison with
$Ce^{\eta y}$ on a sufficiently far right half-line gives
$e^y(U+|U'|)\lesssim_\eta e^{\eta y}$ for every $\eta>0$.

As $\m$ has polynomial growth, it follows that
$e^y\m(y)U(y)^2$ is integrable. The identity
\begin{equation}
\left[\m(e^yU)'-\m'e^yU\right]'
=e^y\m U^2
\end{equation}
therefore tells us that $\m(e^yU)'(y)-\m'e^yU(y)$ is bounded. Since
$\m(y)\ge y$, the derivative of
$\frac{e^yU}{\m}$ is integrable on $(1,\infty)$, so the
limit
\begin{equation}
A(U):=\lim_{y\to\infty}\frac{e^yU(y)}{\m(y)}
\end{equation}
exists and is finite. The existence of $A(U)$ gives $e^yU=O(\m)$. Since the Wronskian is bounded and $\frac{\m'}{\m}=O(\frac{1}{y})$, we also have $(e^yU)'=O(\frac{\m}{y}+\frac{1}{\m})$ as $y\to\infty$. This proves the following bound.
\begin{equation}
 e^y\left(U(y)+|U'(y)|\right)
 \lesssim\,\m(y+1)
 \qquad(y\ge0).
\end{equation}
If $U_2>U_1$, then
\begin{equation}
\left(e^y(U_2-U_1)\right)''
=(1-\g+U_1+U_2)e^y(U_2-U_1).
\end{equation}
Its first derivative is positive, by integration from $-\infty$.
Comparison with $\m$ at $y=0$ consequently gives
\begin{equation}
A(U_2)-A(U_1)
\ge (U_2-U_1)(0)+(U_2'-U_1')(0)>0.
\end{equation}
Moreover, $A(U)\to\infty$ as $U$ approaches the maximal profile. To see this, convexity gives
\begin{equation}
(e^yU)'(y)\ge\frac{e^yU(y)-U(0)}y.
\end{equation}
Since $\m(y)\le y\m'(y)$, comparison at $y$ with
a multiple of $\m$, followed by passage to $+\infty$,
gives
\begin{equation}
e^yU(y)\le U(0)+A(U)y\m'(y)
\le1+CA(U)\m(y),\qquad y\ge1.
\end{equation}
If $A$ stayed bounded up to the maximal profile, this estimate would
force that profile to tend to zero at $+\infty$, a contradiction. For profiles below any fixed decaying profile, the identity
\begin{equation}
\m(y)(e^yU(y))'-\m'(y)e^yU(y)
=-U(0)+\int_0^y e^z \m(z)U(z)^2\dd z
\end{equation}
and the integrability already proved give the uniform bound
\begin{equation}
\left|\left(\frac{e^yU(y)}{\m(y)}\right)'\right|
\le\frac{C}{\m(y)^2},\qquad y\ge1.
\end{equation}
Since $\m(y)\ge y$, convergence in $\mathscr{C}^1_{\mathrm{loc}}$ passes to the limit in
\begin{equation}
A(U)=\frac{eU(1)}{\m(1)}
+\int_1^\infty\left(\frac{e^yU(y)}{\m(y)}\right)'\dd y.
\end{equation}
Thus $A$ is continuous and tends to zero at the lower endpoint of the
family. Together with strict monotonicity and divergence at the maximal
profile, this proves that $A$ parametrises the decaying profiles
continuously and strictly increasingly over $(0,\infty)$.

There is consequently a unique profile $U$ such that
\begin{equation}
A(U)=
\frac{\displaystyle\lim_{t\to\infty}e^{-h(t)}
\int_0^\infty\m(y)e^y n(t,s(t)+y)\dd y}
{\displaystyle\int_0^\infty z^{2p}e^{-\frac{z^2}{4}}\dd z}.
\end{equation}
The preceding moment calculation identifies this coefficient
for every subsequential limit. Therefore
\begin{equation}
\frac{e^{z\sqrt{1+t}}n(t,s(t)+z\sqrt{1+t})}
{\m(\sqrt{1+t})}
\longrightarrow A(U)z^p e^{-\frac{z^2}{4}}
\end{equation}
locally uniformly for $z>0$.

It remains to transfer this convergence to bounded spatial intervals. Fix $L>1$ and a small $\varepsilon>0$, and apply the
comparison argument of
\cite[Section~6, Steps~5--6]{BouinLamWu2026} to
\begin{equation}
 \frac{e^y\left(n(t,s(t)+y)-U(y)\right)}
 {\m(y+L)}
 \qquad\text{on}\qquad
 1-L\le y\le\varepsilon\sqrt{1+t}.
\end{equation}
The zeroth-order coefficient on the left is
    \begin{equation}
    \g(y+L)-\g(y)+n(t,s(t)+y)+U(y)+\dot h(t)\left(\frac{\m'(y+L)}{\m(y+L)}-1\right).
    \end{equation}
On $\frac{T}{2}\le t\le T$, multiply the quotient by $\exp(h(\frac{T}{2})-h(t))$. This adds $\dot h$ to the coefficient, which is now nonnegative. The factor and its reciprocal are uniformly bounded since $\dot h=O((1+t)^{-1})$. The drift is nonnegative for large $T$ since $\frac{\m'(y+L)}{\m(y+L)}\ge\frac{1}{y+L}$. The absolute value of the forcing is bounded by $\frac{C}{1+t}$ independently of $L$, by the bound on $e^y|U'|$ for $y\ge0$ and by $\m(y+L)\ge\m(1)$ for $1-L\le y\le0$.

The normalised difference is uniformly bounded. At the left
boundary its absolute value is at most of order $e^{-L}$; at the right
boundary its limiting absolute value is $O(\varepsilon^2)$ by the
preceding convergence and regular variation.
The cosine supersolution used in \cite{BouinLamWu2026}, now on
\begin{equation}
 \frac{T}{2}\le t\le T,
 \qquad
 1-L\le y\le\varepsilon\sqrt{1+t},
\end{equation}
therefore yields, for every $K<L-1$,
\begin{equation}
 \limsup_{t\to\infty}\sup_{|y|\le K}
 \frac{e^y|n(t,s(t)+y)-U(y)|}{\m(y+L)}
 \le C\left(e^{-L}+\varepsilon^2+e^{-\frac{c}{\varepsilon^2}}\right),
\end{equation}
with constants independent of $L$ and $\varepsilon$.
Letting $\varepsilon\to0$ gives
\begin{equation}
 \limsup_{t\to\infty}\sup_{|y|\le K}
 |n(t,s(t)+y)-U(y)|
 \le C e^K\m(L+K)e^{-L}.
\end{equation}
The right-hand side tends to zero as $L\to\infty$, since
$\m\in \mathsf{RV}_p$. This proves the conclusion.
\end{proof}

\section{The case of the critical delay: formal calculations}\label{sec:formal}

We return to $\s=2$, $0<\alpha<2$, and $A=\Theta_\alpha$. The leading phase $\Phi$ is still the one taken from \cite[Section~4.1]{BouinHenderson2021}. We compute the formal corrections to the boundary trace at this critical delay.

To illustrate the critical leading coefficient, we assume that
the deficit is an exact power outside a fixed compact interval:
\begin{equation}
1-\g(y)=y^{-\alpha}
\qquad\text{for all sufficiently large }y,
\qquad 0<\alpha<2.
\end{equation}

Write $w=e^{y-h}v$. Its equation is
\begin{equation}\label{eq:wformal}
w_t-w_{yy}+\dot{h}w_y+(1-\g)w=-e^{h-y}w^2.
\end{equation}
Consider an approximate solution of the form
\begin{equation}
w_{\rm app}(t,y)=(1+t)^{-d}B(z)e^{-(1+t)^\beta\Phi(z)},\qquad
z=\frac{y}{(1+t)^\gamma}.
\end{equation}
For sufficiently large $y$, direct differentiation gives
\begin{equation}\label{eq:outerres}
\begin{split}
&\frac{(w_{\rm app})_t-(w_{\rm app})_{yy}
+\dot{h}(w_{\rm app})_y+(1-\g)w_{\rm app}}{w_{\rm app}}\\
&=\frac1{1+t}\left[-d+\left(2\Phi'(z)-\gamma z \right)\frac{B'}B+\Phi''\right]
-\frac1{(1+t)^{2\gamma}}\frac{B''}B \\
& \qquad \qquad \qquad \qquad +\frac{\dot{h}}{(1+t)^{\gamma}}\frac{B'}B
-\frac{\dot{h}}{(1+t)^{\gamma-\beta}}\Phi'+1-\g(y)-y^{-\alpha}\\
&=\frac1{1+t}\left[-d+\left(2\Phi'(z)-\gamma z \right)\frac{B'}B+\Phi''\right]
-\frac1{(1+t)^{2\gamma}}\frac{B''}B +\frac{\dot{h}}{(1+t)^{\gamma}}\frac{B'}B
-\frac{\dot{h}}{(1+t)^{\gamma-\beta}}\Phi'.
\end{split}
\end{equation}
If $h\sim\Theta_\alpha(1+t)^\beta$ and $\dot{h}\sim\Theta_\alpha\beta (1+t)^{\beta-1}$, the last explicit transport term is
\begin{equation}
-\Theta_\alpha\beta (1+t)^{\eta-1}\Phi',\qquad
\eta=\frac{2(1-\alpha)}{2+\alpha}.
\end{equation}
It is of lower order than $(1+t)^{-1}$ if $\alpha>1$, of the same order if $\alpha=1$, and dominant over $(1+t)^{-1}$ if $\alpha<1$. It must therefore be retained when $\alpha\le1$.  

\subsection{Logarithmic prediction for \texorpdfstring{$1<\alpha<2$}{1<alpha<2}}\label{subsec:1alpha2}

In this situation, the transport term is of lower order. At order $(1+t)^{-1}$, cancellation in \eqref{eq:outerres} thus requires
\begin{equation}\label{eq:amplitude}
(2\Phi'(z)-\gamma z)B'(z)=(d-\Phi''(z))B(z).
\end{equation}
At the matching point $z_\star$, $2\Phi'(z_\star)-\gamma z_\star=0$. A regular, nonzero amplitude therefore requires $d=\Phi''(z_\star)$. Formally expanding \eqref{eq:HJ} to second order at $z_\star$ gives the following equation for $\Phi''(z_\star)$.
\begin{equation}
2\Phi''(z_\star)^2-\Phi''(z_\star)-\frac{\alpha(\alpha+1)}{(2+\alpha)^2}=0.
\end{equation}
The positive root, selected by convexity, is $d=\frac{\alpha+1}{\alpha+2}$. 

As $z\downarrow0$, $2\Phi'(z)-\gamma z\sim-2 \,z^{-\frac{\alpha}{2}}$ and $\Phi''(z)\sim \frac{\alpha}{2} z^{-1-\frac{\alpha}{2}}$; hence
\begin{equation}
\frac{B'(z)}{B(z)}
=\frac{\alpha}{4z}+O(z^{\alpha-1}),\qquad z\downarrow0 \text{ and thus } \qquad B(z)\sim B_0z^{\frac{\alpha}{4}}.
\end{equation}
Indeed, $\Phi'=-z^{-\frac{\alpha}{2}}+\Psi'$, where $\Psi'=O(z^{\frac{\alpha}{2}})$ and $\Psi''=O(z^{\frac{\alpha}{2}-1})$. Substitution in \eqref{eq:amplitude} gives the stated integrable remainder. The corrector actually satisfies (see \cite{BouinHenderson2021} and \cite{TangWangWu2026})
\begin{equation}\label{eq:WKBm}
\m(y)\sim c_{\m} y^{\frac{\alpha}{4}}\exp\!\left(\frac{2 }{2-\alpha}y^{1-\frac{\alpha}{2}}\right).
\end{equation}
We formally match $(1+t)^{-d}B(\tfrac{y}{(1+t)^\gamma})$ with \eqref{eq:WKBm} in an overlap region where $y\to\infty$ and $z=\frac{y}{(1+t)^\gamma}\to0$, for instance along $y=2\ln(1+t)$. In this zone, $(1+t)^\beta\Psi(z)=O(y^{1+\frac{\alpha}{2}}(1+t)^{-\frac{2\alpha}{2+\alpha}})\to0$, which justifies matching both phases and amplitudes. Finally, this introduces the additional time factor $(1+t)^{-\gamma\frac{\alpha}{4}}$. The candidate logarithmic coefficient is therefore
\begin{equation}\label{eq:rhocandidate}
\frac{\alpha+1}{\alpha+2}+\frac{\gamma\alpha}{4}
=\frac{2+3\alpha}{2(2+\alpha)}.
\end{equation}
One may thus expect
\begin{equation}\label{eq:critgt1}
h_\mathrm{crit}(t)=\Theta_\alpha(1+t)^\beta+\frac{2+3\alpha}{2(2+\alpha)}\ln(1+t)+O(1).
\end{equation}

\subsection{Prediction at the threshold \texorpdfstring{$\alpha=1$}{alpha=1}}
Here $\beta=\frac{1}{3}$, $\gamma=\frac{2}{3}$. The relation from leading-order terms gives
\begin{equation}
(2\Phi'(z)-\gamma z)B'(z)=(d-\Phi''(z)+\Theta_1\beta\Phi'(z))B(z),
\end{equation}
since the last leading transport term is of equal order ($\eta = 0$). The matching condition requires
\begin{equation}
d=\Phi''(z_\star)-\Theta_\alpha\beta\Phi'(z_\star),
\quad \Phi''(z_\star)=\frac23,\quad\Phi'(z_\star)=\frac{z_\star}3,
\quad z_\star=9^{\frac{1}{3}},
\end{equation}
which gives
\begin{equation}
    d = \frac23-  \frac{\Theta_1}{9^{\frac23}}.
\end{equation}
Matching at zero again adds $\gamma\frac{\alpha}{4}= \frac{1}{6}$ in that case. This gives the candidate coefficient
\begin{equation}\label{eq:critical1}
d + \frac{1}{6} = \frac56 -  \frac{\Theta_1}{9^{\frac23}},
\end{equation}
leading to 
\begin{equation}\label{eq:crit1}
h_\mathrm{crit}(t)=\Theta_1(1+t)^\beta+ \left(\frac56 -  \frac{\Theta_1}{9^{\frac23}}\right)\ln(1+t)+O(1).
\end{equation}
By \Cref{prop:theta}, $\Theta_1$ is explicit: $\Theta_1 = 3 \left(\frac{\pi}{2}\right)^{\frac23}$.

\subsection{Polynomial corrections for \texorpdfstring{$0<\alpha<1$}{0<alpha<1}}

For $0<\alpha<1$, a second phase is needed. Starting from \eqref{eq:outerres}, we seek an approximation of the form 
\begin{equation}\label{eq:two-phase-ansatz}
w_{\rm app}
=
(1+t)^{-d}B(z)
\exp\!\left[
-(1+t)^\beta\Phi(z)-(1+t)^\eta\chi(z)
\right],
\qquad
z=\frac{y}{(1+t)^\gamma}.
\end{equation}
Let us describe the beginning of the reasoning. 

\medskip
\noindent \# \textit{The correction $\chi$}. The transport still contributes
$-\beta\Theta_\alpha(1+t)^{\eta-1}\Phi'$.
Cancellation at this order gives
\begin{equation}\label{eq:chi}
(2\Phi'-\gamma z)\chi'+\eta\chi
=
-\beta\Theta_\alpha\Phi'.
\end{equation}
The correction is selected by boundedness of $\chi'$ at the matching
point $z_\star$, where $2\Phi'(z_\star)=\gamma z_\star$. In particular,
\begin{equation}
\chi(z_\star)
=
-\frac{\beta\Theta_\alpha}{\eta}\Phi'(z_\star).
\end{equation}
Moreover, $\chi'(z)\to-\beta \frac{\Theta_\alpha}{2}$ as $z\downarrow0$, so $\chi(0)$ is finite. Thus $\chi(0)$ is determined by the equation. The first correction to the delay
is therefore $\chi(0)(1+t)^\eta$.

\medskip
\noindent \# \textit{The next term in the delay and the residual after correcting the delay}.
To determine the next order, one must insert this correction
into $h$ before computing the amplitude. For the following
exact calculation, take
\begin{equation}\label{eq:first-corrected-delay}
h(t)=
\Theta_\alpha (1+t)^\beta 
+\chi(0) (1+t)^\eta .
\end{equation}
Using the equations for $\Phi$ and $\chi$, direct substitution
of \eqref{eq:two-phase-ansatz} gives
\begin{align}\label{eq:two-phase-residual}
&\frac{
(w_{\rm app})_t-(w_{\rm app})_{yy}
+\dot h(w_{\rm app})_y+(1-\g)w_{\rm app}
}{w_{\rm app}}
\\
&=
\frac1{1+t}
\left[
-d+(2\Phi'-\gamma z)\frac{B'}B+\Phi''
\right] -(1+t)^{2\beta-2}
\left[
(\chi')^2+\beta\Theta_\alpha\chi'
+\eta\chi(0)\Phi'
\right]
\\
&
+(1+t)^{\gamma-2}
\left[
\chi''+(2\chi'+\beta\Theta_\alpha)\frac{B'}B
\right]
-\frac{B''}{(1+t)^{2\gamma}B}
+\eta\chi(0)
\left[
(1+t)^{\beta-2}\frac{B'}B
-(1+t)^{2\eta-\gamma-1}\chi'
\right].
\end{align}
The last three terms of \eqref{eq:two-phase-residual} are locally
\begin{equation}
o\left((1+t)^{-1}+(1+t)^{2\beta-2}\right).
\end{equation}
The next balance therefore depends on whether $2\beta - 2$ is less than, equal to or greater than $-1$. The value of the threshold is such that, recalling that $\beta=\frac{2-\alpha}{2+\alpha}$,
\begin{equation}
0 = 2\beta-1=\frac{2-3\alpha}{2+\alpha}.
\end{equation}
This produces three distinct regimes: $0 < \alpha < \frac{2}{3}$, $\alpha = \frac{2}{3}$ and $\frac{2}{3} < \alpha < 1$. We shall now sketch the continuation of the procedure. 

\medskip 
\#\# \textit{The case $\frac{2}{3} < \alpha < 1$: reaching the logarithmic correction}. This regime is analogous to $1<\alpha<2$. Here $(1+t)^{2\beta-2}=o((1+t)^{-1})$, so the equation for the amplitude $B$ is
\begin{equation}
(2\Phi'-\gamma z)B'=(d-\Phi'')B.
\end{equation}
By computations similar to those in \Cref{subsec:1alpha2},
\begin{equation}\label{eq:critical-between-resonances}
h_{\mathrm{crit}}(t) = \Theta_\alpha (1+t)^\beta 
+\chi(0) (1+t)^\eta +\frac{2+3\alpha}{2(2+\alpha)}\ln(1+t)+O(1).    
\end{equation}
The bounded error is thus reached, at least formally. 

\medskip 
\#\# \textit{The first resonance case $\alpha = \frac{2}{3}$: the logarithmic correction is modified}. Now $\beta=\frac{1}{2}$, $\gamma=\frac{3}{4}$, and $\eta=\frac{1}{4}$. The first two terms of the first line of \eqref{eq:two-phase-residual} contribute at the same order, giving
\begin{equation}\label{eq:amplitude-resonance}
(2\Phi'-\gamma z)B' = \left[d-\Phi''+(\chi')^2+\beta\Theta_\alpha\chi' +\eta\chi(0)\Phi' \right]B.
\end{equation}
Hence regularity at $z_\star$ selects
\begin{equation}
d=\Phi''(z_\star)-(\chi'(z_\star))^2 -\beta\Theta_\alpha\chi'(z_\star)-\eta\chi(0)\Phi'(z_\star).
\end{equation}
The added terms in \eqref{eq:amplitude-resonance} are less singular than $\Phi''$ at zero, so $B(z)\sim B_0 z^{\frac{\alpha}4}$ still holds. The formal delay is consequently
\begin{equation}
h_{\mathrm{crit}}
=\Theta_\alpha (1+t)^{\frac12} 
+\chi(0) (1+t)^{\frac14} +\left(d+\frac18\right)\ln(1+t)+O(1).
\end{equation}
The bounded error is thus reached, at least formally, with a modified logarithmic correction.

\medskip 
\#\# \textit{The case $0 < \alpha < \frac{2}{3}$: further polynomial corrections and resonances}. Since $2\beta-1>0$, the amplitude $B$ cannot absorb the next term. The ansatz must again first be multiplied by
\begin{equation}
\exp\;\left[-(1+t)^{2\beta-1}\chi_2(z)\right],
\end{equation}
where
\begin{equation}\label{eq:second-phase}
(2\Phi'-\gamma z)\chi_2'
+(2\beta-1)\chi_2=-(\chi')^2-\beta\Theta_\alpha\chi'
-\eta\chi(0)\Phi'.
\end{equation}
Again, behaviour at $z_\star$ selects the solution. Its value $\chi_2(0)$ determines the next delay correction,
$\chi_2(0)(1+t)^{2\beta-1}$, which must be inserted into $h$
before proceeding to the following order.

The process may continue recursively. The successive phase exponents are
\begin{equation}\label{eq:recursiveresonances}
\eta_n = \beta-n(1-\gamma) = \frac{2-(n+1)\alpha}{2+\alpha}, \qquad n \in \llbracket 0 , N \rrbracket,
\end{equation}
until $\eta_N$ reaches a nonpositive value ($N=\min\{n\ge1:\eta_n\le0\}$). Every positive exponent requires a phase correction. When $\eta_N <0$, the logarithmic correction is reached. When $\eta_N=0$, the corresponding terms enter the amplitude equation and modify the logarithmic coefficient. Thus the resonances are exactly the sequence $\left(\alpha_n=\frac{2}{n+1}\right)_{n \in \mathbb{N}^\star}$.

For example, when $\alpha=\frac12$, we have $\beta = \frac{3}{5}$. The successive powers are $\frac{3-n}{5}$, giving $(1+t)^{\frac{3}{5}}$, $(1+t)^{\frac{2}{5}}$, and $(1+t)^{\frac{1}{5}}$ before the logarithmic order is reached (at $n=3$).

\section*{Acknowledgements} 
KYL is supported in part by a grant from the Simons Foundation (SFI-MPS-TSM-00025569) and the National Science Foundation (DMS-2602291).
CHW is partly supported by the Taiwan National Science and Technology Council (NSTC 113-2628-M-A49-004-MY4, 113-2918-I-A49-002) and the National Centre for Theoretical Sciences. CHW also thanks the Mathematical Research Institute (MRI) at Ohio State University for hospitality during his sabbatical
visit in $2024$--$2025$.
EB and KYL are grateful to the Banff International Research Station for its warm welcome during an event in November 2025, at which this work was initiated. 

\appendix

\section{Regular variation: statements used in the paper}
\label{app:regular-variation}

We collect the results on regular variation used in the paper, in the forms needed below. The references are to Bingham--Goldie--Teugels~\cite{BinghamGoldieTeugels1989}. All asymptotic relations in this appendix are understood as the argument tends to infinity. 

\begin{theorem}[Uniform convergence {\cite[Theorems~1.2.1 and~1.5.2]{BinghamGoldieTeugels1989}}] \label{thm:app-uniform}
Let $f\in\mathsf{RV}_\rho$. Then, for every $0<c<d<\infty$,
\begin{equation}
\lim_{t\to\infty} \sup_{\lambda\in[c,d]} \left| \frac{f(\lambda t)}{f(t)}-\lambda^\rho \right|=0.
\end{equation}
Moreover:
\begin{enumerate}
\item[\textup{(i)}]
If $\rho<0$, then, for every $c>0$,
\begin{equation}
\lim_{x\to\infty}
\sup_{\lambda\ge c}
\left|
\frac{f(\lambda x)}{f(x)}-\lambda^\rho
\right|=0.
\end{equation}

\item[\textup{(ii)}]
If $\rho>0$ and $f$ is defined on $(0,\infty)$
and bounded on every interval $(0,M]$, then,
for every $d>0$,
\begin{equation}
\lim_{x\to\infty}
\sup_{0<\lambda\le d}
\left|
\frac{f(\lambda x)}{f(x)}-\lambda^\rho
\right|=0.
\end{equation}
\end{enumerate}
\end{theorem}

\begin{corollary}[Asymptotically proportional arguments]
\label{cor:app-proportional}
Let $f\in\mathsf{RV}_\rho$, and let $x(t),y(t)\to\infty$.
If $\frac{x(t)}{y(t)}\longrightarrow c\in(0,\infty)$,
then $\frac{f(x(t))}{f(y(t))}\longrightarrow c^\rho$. In particular, $x(t)\sim y(t)$ implies
$f(x(t))\sim f(y(t))$.
\end{corollary}

\begin{theorem}[Potter bounds
{\cite[Theorem~1.5.6]{BinghamGoldieTeugels1989}}]
\label{thm:app-potter}
Let $f\in\mathsf{RV}_\rho$. For every $\varepsilon>0$,
there exists $x_1  > 0$ such that,
for all $x,y\ge x_1$,
\begin{equation}
\min\left\{
\left(\frac yx\right)^{\rho-\varepsilon},
\left(\frac yx\right)^{\rho+\varepsilon}
\right\}
 \lesssim \frac{f(y)}{f(x)} \lesssim\max\left\{
\left(\frac yx\right)^{\rho-\varepsilon},
\left(\frac yx\right)^{\rho+\varepsilon}
\right\}.
\end{equation}
In particular, for $y\ge x\ge x_1$,
\begin{equation}
\left(\frac yx\right)^{\rho-\varepsilon}
\lesssim \frac{f(y)}{f(x)}
\lesssim \left(\frac yx\right)^{\rho+\varepsilon}.
\end{equation}
\end{theorem}

\begin{corollary}[Comparison with powers]
\label{cor:app-powers}
If $f\in\mathsf{RV}_\rho$, then, for every
$\varepsilon>0$,
\begin{equation}
\frac{f(x)}{x^{\rho+\varepsilon}}\longrightarrow0,
\qquad
\frac{f(x)}{x^{\rho-\varepsilon}}\longrightarrow\infty.
\end{equation}
Consequently,
\begin{equation}
\frac{\ln f(x)}{\ln x}\longrightarrow\rho.
\end{equation}
In particular, $f(x)\to\infty$ if $\rho>0$, whereas
$f(x)\to0$ if $\rho<0$.
\end{corollary}

Both arguments must be sufficiently large in
\Cref{thm:app-potter}. For example, if
$f\in\mathsf{RV}_{-\alpha}$ and $0<z\le1$, then
\begin{equation}
z^{-\alpha+\varepsilon}
\lesssim \frac{f(xz)}{f(x)}
\lesssim z^{-\alpha-\varepsilon},
\end{equation}
provided $x\ge x_1$ and $xz\ge x_1$.
The region where $xz$ remains bounded must be treated
separately.

\begin{theorem}[Karamata's integration theorem
{\cite[Theorem~1.5.11]{BinghamGoldieTeugels1989}}]
\label{thm:app-karamata}

Let $x_0>0$, $\sigma\in\mathbb R$ and $f:[x_0,\infty)\to(0,\infty)$ be measurable, locally integrable, and of regular variation with index $\rho\in\mathbb R$.

\begin{enumerate}
\item[\textup{(i)}]
If $\rho+\sigma>-1$, then $x \mapsto \int_{x_0}^x s^\sigma f(s)\dd s$ belongs to
$\mathsf{RV}_{\rho+\sigma+1}$,
\begin{equation}
\int_{x_0}^\infty s^\sigma f(s)\dd s=\infty \quad \text{
and
} \quad \int_{x_0}^x s^\sigma f(s)\dd s
\sim
\frac{x^{\sigma+1}f(x)}{\rho+\sigma+1}.
\end{equation}
\item[\textup{(ii)}]
If $\rho+\sigma<-1$, then $x \mapsto \int_x^\infty s^\sigma f(s)\dd s$ belongs to
$\mathsf{RV}_{\rho+\sigma+1}$,
\begin{equation}
\int_{x_0}^\infty s^\sigma f(s)\dd s<\infty \quad \text{and} \quad \int_x^\infty s^\sigma f(s)\dd s
\sim
- \frac{x^{\sigma+1}f(x)}{\rho+\sigma+1}.
\end{equation}
\end{enumerate}
\end{theorem}

\begin{proposition}[Integration at the critical index
{\cite[Propositions~1.5.9a--b]{BinghamGoldieTeugels1989}}]
\label{prop:app-critical-integral}
Let $x_0 >0$ be given. Let $f:[x_0,\infty)\to(0,\infty)$ be measurable,
locally integrable and of regular variation with index $-1$.

\begin{enumerate}
\item[\textup{(i)}]
The primitive $x\longmapsto\int_{x_0}^x f(s)\dd s$ is slowly varying, and
\begin{equation}
\lim_{x\to\infty}
\frac{x f(x)}
{\displaystyle\int_{x_0}^x f(s)\dd s}=0.
\end{equation}
The primitive may converge to a finite positive limit
or diverge to infinity.

\item[\textup{(ii)}]
If $\int_{x_0}^\infty f(s)\dd s<\infty$, then the tail integral $x\longmapsto\int_x^\infty f(s)\dd s$
is slowly varying, tends to zero, and satisfies
\begin{equation}
\lim_{x\to\infty}
\frac{x f(x)}
{\displaystyle\int_x^\infty f(s)\dd s}=0.
\end{equation}
\end{enumerate}
\end{proposition}

When $\rho+\sigma=-1$, apply \Cref{prop:app-critical-integral} to $x\mapsto x^\sigma f(x)$. The corresponding quotient limits are zero. The asymptotic equivalents in \Cref{thm:app-karamata}, which have a vanishing denominator at this index, do not apply.

\begin{theorem}[Asymptotic inversion
{\cite[Theorem~1.5.12]{BinghamGoldieTeugels1989}}]
\label{thm:app-inversion}
Let $f\in\mathsf{RV}_\rho$, with $\rho>0$.
There exists a function $j\in\mathsf{RV}_{\frac{1}{\rho}}$
such that
\begin{equation}
f(j(x))\sim x,
\qquad
j(f(x))\sim x.
\end{equation}
Such a function is called an \emph{asymptotic inverse}
of $f$ and is unique up to asymptotic equivalence.

If $f$ is continuous and strictly increasing on a
neighbourhood of infinity, its ordinary inverse
is an asymptotic inverse. More generally, after restricting
to a sufficiently large initial point $x_1$, one may take
the generalised inverse
\begin{equation}
f^{\leftarrow}(x)
=
\inf\{y\ge x_1:f(y)>x\}.
\end{equation}
\end{theorem}

\begin{corollary}[Inversion of equivalent functions]
\label{cor:app-equivalent-inverses}
Let $f_1,f_2\in\mathsf{RV}_\rho$, with $\rho>0$,
and suppose that $f_1(x)\sim f_2(x)$.
If $j_1,j_2$ are asymptotic inverses of $f_1,f_2$,
respectively, then
\begin{equation}
j_1(x)\sim j_2(x).
\end{equation}
\end{corollary}

\begin{proposition}[Powers, products, sums, and composition
{\cite[Proposition~1.5.7]{BinghamGoldieTeugels1989}}]
\label{prop:app-calculus}
Let $f\in\mathsf{RV}_\rho$ and
$k\in\mathsf{RV}_\sigma$. Then
\begin{equation}
f^c\in\mathsf{RV}_{c\rho}
\quad(c\in\mathbb R),
\qquad
fk\in\mathsf{RV}_{\rho+\sigma},
\qquad
\frac fk\in\mathsf{RV}_{\rho-\sigma} \quad \text{and} \quad f+k\in\mathsf{RV}_{\max(\rho,\sigma)}.
\end{equation}
If, in addition, $k(x)\to\infty$ and $f\circ k$
is measurable, then $f\circ k\in\mathsf{RV}_{\rho\sigma}$. Finally, if $\widetilde f$ is measurable, eventually
positive, and $\widetilde f(x)\sim f(x)$, then
$\widetilde f\in\mathsf{RV}_\rho$.
\end{proposition}

\begin{theorem}[Monotone density theorem
{\cite[Theorem~1.7.2]{BinghamGoldieTeugels1989}}]
\label{thm:app-monotone-density}
Let $f:[x_0,\infty)\to[0,\infty)$ be locally integrable
and eventually monotone.

\begin{enumerate}
\item[\textup{(i)}]
Suppose that $H(x)=\int_{x_0}^x f(s)\dd s$ is eventually positive and belongs to
$\mathsf{RV}_\rho$, with $\rho\ge0$.
Then $\lim_{x\to\infty}\frac{x f(x)}{H(x)}=\rho$. In particular, if $\rho>0$, then
\begin{equation}
f(x)\sim\rho\,\frac{H(x)}x,
\qquad
f\in\mathsf{RV}_{\rho-1}.
\end{equation}

\item[\textup{(ii)}]
Suppose that $H(x)=\int_x^\infty f(s)\dd s$ is finite, eventually positive, and belongs to
$\mathsf{RV}_\rho$, with $\rho\le0$.
Then $\lim_{x\to\infty}\frac{x f(x)}{H(x)}=-\rho$. In particular, if $\rho<0$, then
\begin{equation}
f(x)\sim-\rho\,\frac{H(x)}x,
\qquad
f\in\mathsf{RV}_{\rho-1}.
\end{equation}
\end{enumerate}
\end{theorem}

\begin{corollary}[Derivative of a concave function of regular variation]
\label{cor:app-concave-derivative}
Let $h$ be of class $\mathscr{C}^1$, eventually positive, 
nondecreasing, and concave. If
$h\in\mathsf{RV}_\rho$ with $\rho>0$, then
\begin{equation}
\dot{h}(t)\sim\rho\,\frac{h(t)}t,
\qquad
\frac{t \dot{h}(t)}{h(t)}\longrightarrow\rho.
\end{equation}
\end{corollary}

The monotonicity assumption on the density is essential
to the differentiation statements.
Regular variation and $\mathscr{C}^1$ or $\mathscr{C}^2$ regularity alone
do not justify differentiating an asymptotic equivalent.
In contrast, Theorems \ref{thm:app-karamata} and \ref{thm:app-inversion} require no such
derivative assumption.

\section{Results from Bramson \texorpdfstring{\cite{Bramson1986}}{Bramson1986}}\label{app:bramson}

We recall the following centering results of Bramson. Throughout this appendix, set
\begin{equation}
\lambda_\star=\sqrt{1-a},\qquad c_\star=2\lambda_\star.
\end{equation}
A critical travelling-wave profile satisfies
\begin{equation}
\Phi''+c_\star\Phi'+\Phi(1-a-\Phi)=0,
\qquad \Phi(-\infty)=1-a,\quad\Phi(+\infty)=0,\quad\Phi'<0.
\end{equation}
Consider
\begin{equation}\label{eq:app-bramson-equation}
\psi_t=\psi_{xx}+ \psi (1-a - \psi),
\qquad
\psi(0,\cdot)=\psi_0.
\end{equation}
The function $\psi_0$ is measurable, takes values in $[0,1-a]$,
and satisfies $\int_{\mathbb R}\psi_0>0$.

We use the following two conditions:
\begin{equation}\label{eq:app-bramson-right}
\limsup_{r\to\infty}\frac{1}{r}
\ln\left(\int_r^{(1+\delta)r}\psi_0(y)\dd y\right)
\le-\lambda_\star
\quad\text{for some (equivalently, every) }\delta>0,
\end{equation}
and
\begin{equation}\label{eq:app-bramson-left}
\int_x^{x+N}\psi_0(y)\dd y>\eta
\quad\text{for all }x\le-M,
\quad\text{for some }\eta,M,N>0.
\end{equation}

\begin{theorem}[Bramson {\cite[Theorem~2]{Bramson1986}}]
\label{thm:app-bramson-infinite}
Assume \eqref{eq:app-bramson-right},
\eqref{eq:app-bramson-left}, and
\begin{equation}
\int_0^\infty y e^{\lambda_\star y}\psi_0(y)\dd y=\infty.
\end{equation}
Choose $\xi^0(t)$ such that
$\frac{\xi^0(t)}{t}\to c_\star$, and define recursively
\begin{equation}\label{eq:app-bramson-iteration}
\xi^{j+1}(t)
=
\xi^j(t)+\frac{1}{\lambda_\star}
\ln\left[
\frac{e^{(1-a)t}}{\sqrt{2}\lambda_\star^3t}
\int_0^\infty
y\psi_0(y)
\frac{e^{-\frac{(\xi^j(t)-y)^2}{4t}}}{\sqrt{4\pi t}}\dd y
\right].
\end{equation}
There exists $\varepsilon(t)\to0$ such that, for all sufficiently
large $t$ and every $j\ge1$,
\begin{equation}
|\xi^{j+1}(t)-\xi^j(t)|
\le
\varepsilon(t)|\xi^j(t)-\xi^{j-1}(t)|.
\end{equation}
For all sufficiently large $t$, the limit
\begin{equation}
\xi(t):=\lim_{j\to\infty}\xi^j(t)
\end{equation}
exists and is the unique positive fixed point of
\eqref{eq:app-bramson-iteration}. Moreover, for a suitable
translate $\Phi$ of the critical travelling wave,
\begin{equation}
\lim_{t\to\infty}
\sup_{x\in\mathbb R}
|\psi(t,x+\xi(t))-\Phi(x)|=0.
\end{equation}
\end{theorem}

The finite-moment result below is recalled in
\cite[(1.17)--(1.18)]{Bramson1986}.

\begin{theorem}[{Bramson \cite{Bramson1983} and \cite[(1.17)--(1.18)]{Bramson1986}}]
\label{thm:app-bramson-finite}
Assume \eqref{eq:app-bramson-left} and
\begin{equation}
\int_0^\infty y e^{\lambda_\star y}\psi_0(y)\dd y<\infty. 
\end{equation}
Then, for a suitable translate $\Phi$ of the critical travelling wave,
\begin{equation}
\lim_{t\to\infty}
\sup_{x\in\mathbb R}
\left|
\psi\left(
t,x+c_\star t-\frac{3}{2\lambda_\star}\ln(1+t)
\right)-\Phi(x)
\right|=0.
\end{equation}
\end{theorem}

\bibliographystyle{siam}
\bibliography{references}
\end{document}